\documentclass[11pt,reqno]{amsart}

\usepackage[T1]{fontenc}
\usepackage{algorithm} 
\usepackage{algpseudocode} 
\usepackage{float}
\usepackage{enumerate}

\usepackage{subcaption}% for subfigure environment
\usepackage{caption} % better captions
\usepackage{graphicx} % Required for inserting images
\newtheorem{theorem}{Theorem}[section]
\newtheorem{lemma}[theorem]{Lemma}
\newtheorem{corollary}[theorem]{Corollary}
\newtheorem{proposition}[theorem]{Proposition}

\theoremstyle{remark}
\newtheorem{remark}{Remark}[section]

\usepackage[svgnames]{xcolor}
\usepackage{color}
\usepackage{amssymb, amsmath, amsfonts, latexsym}

\usepackage{amsthm}

\usepackage{enumerate}
\usepackage{bm}
\usepackage{bbm} 
\usepackage{enumitem} 
\usepackage{hyperref}
\hypersetup{colorlinks=true, citecolor = teal, linkcolor=blue!80!black}

\usepackage[initials,alphabetic]{amsrefs}

\newcommand{\dd}{\mathrm{d}}
\newcommand{\ii}{\mathrm{i}}
\newcommand{\supp}{\operatorname{supp}}
\newcommand{\argmin}{\operatorname{argmin}}
\newcommand{\blambda}{\boldsymbol{\lambda}}

\newcommand{\bz}{\boldsymbol{z}}
\newcommand{\pv}{\operatorname{p.v.}}
\newcommand{\cE}{\mathcal E}
\newcommand{\PP}{\mathbb P}
\newcommand{\EE}{\mathbb E}
\newcommand{\R}{\mathbb R}
\newcommand{\C}{\mathbb C}

\newcommand{\dist}{\operatorname{dist}}

\newcommand{\erfc}{{\rm erfc}}

\allowdisplaybreaks[4]
\newcommand{\8}{\infty}

\newcommand{\ex}{\mathcal{E}}

\newcommand{\ix}{\mathcal{I}}

\newcommand{\mx}{\mathcal{M}}

\newcommand{\rz}{\mathbb{R}}
\newcommand{\cz}{\mathbb{C}}

\newcommand{\pz}{\mathbb{P}}

\newcommand{\al}{\alpha}

\newcommand{\si}{\sigma}

\newcommand{\la}{\lambda}
\newcommand{\bt}{\beta}
\newcommand{\ta}{\theta}

\newcommand{\eps}{\varepsilon}

\newcommand{\nc}{\normalcolor}

\numberwithin{equation}{section}
\numberwithin{figure}{section}

\begin{document}

\title[Strip confinement of elliptic Ginibre ensembles]{Strip confinement probabilities and equilibrium measures for elliptic Ginibre ensembles}

\author{Siyu Wang}  
\address{Academy of Mathematics and Systems Science, Chinese Academy of Sciences, 100190 Beijing, China.}
\email{wang\_siyu@mail.bnu.edu.cn}
\author{Qiang Zeng}
\address{Academy of Mathematics and Systems Science, Chinese Academy of Sciences, 100190 Beijing, China.}
\email{qzeng.math@gmail.com}


\begin{abstract}
We determine the planar equilibrium measure of the elliptic Ginibre potential confined in a strip with two arbitrary walls, allowing either wall to be infinite. For the Ginibre case with one hard wall, Armstrong, Serfaty and Zeitouni in 2014 characterized the regime when all eigenvalues are confined in this wall, leaving the equilibrium measure outside this regime undetermined. Our single wall Ginibre result settles this problem. We show that the bulk region and the line densities on the walls can be reconstructed from a one dimensional equilibrium measure. We compute the constrained planar logarithmic energy from this measure and obtain large deviation rate functions at speed $n^2$ for the real, complex, and quaternion elliptic Ginibre ensembles. Moreover, we prove that the next order in asymptotic expansion is $n\log n$ with coefficient given by the mass of equilibrium measure on the walls. The single wall case of real elliptic Ginibre ensemble resolves several open problems raised by Ben Arous, Fyodorov and Khoruzhenko in 2021.
\end{abstract}
\maketitle
\tableofcontents

\section{Introduction}
The rightmost eigenvalue of a non-Hermitian random matrix determines the stability of large randomly coupled systems \cites{May72,FK16}. The large deviation probability of rightmost eigenvalue of the real Ginibre ensemble is a necessary input to compute the landscape complexity of certain spin glass models \cites{Gar17, BFK21,Kiv24}, following the more classic works \cites{BDG01,Fy04,ABC13}; see also \cites{AZ20,AZ22,XZ22} for the models of interest to us. With this connection in mind, Xu and the second named author derived the large deviation principle (LDP) of the extreme eigenvalue of real and complex Ginibre ensembles in \cite{XZ25}, which was later extended to cover the elliptic and quaternion ensembles in \cite{byu26}. On the other hand, the LDP of the rightmost eigenvalue does not provide a rate function for the lower tail, let alone the equilibrium measure. These are known challenging problems. For instance, in computing the mean number of stable equilibria, Ben Arous, Fyodorov and Khoruzhenko \cite{BFK21} considered the probability that all eigenvalues of a real elliptic Ginibre matrix lie in a half-plane. They expressed the corresponding rate function in terms of a constrained variational problem and wrote ``Determining the minimizer $\mu_x$ of the large deviations rate functional in closed form is a highly nontrivial exercise in potential theory, which, at present, is only solved in the special case $\tau = 1$ \cites{BDG01,DM08}, and is partly characterized for $\tau = 0$ in \cite{ASZ14}''. Here the probability measure $\mu_x$ is associated to the event that all eigenvalues of real elliptic Ginibre ensemble lie in the half-plane $\Re z\le x$, the case $\tau=1$ corresponds to the Gaussian orthogonal ensemble and $\tau=0$ to the real Ginibre ensemble. In \cites{WZbeta,WZschatten}, we studied the large deviation confined probability for the $\beta$-ensembles and its application to asymptotic geometric analysis, which in particular provided a unified mathematical treatment to some results that have appeared in the physics literature, including \cite{DM08}.  In this paper, we determine explicitly the planar minimizing measure for the elliptic Ginibre potential with the half-plane replaced by an arbitrary strip, and derive the large deviation rate function of the strip confined probability for the real, complex and quaternion elliptic Ginibre ensembles.

Let us introduce the model precisely. Let $G$ be an $n\times n$ Ginibre matrix with independent standard Gaussian entries. We write GinOE, GinUE, and GinSE for the real, complex, and quaternion cases, respectively. In the quaternion case, we use the standard $2\times2$ complex matrix representation \cite{BF25}.   For $\tau\in(-1,1)$, we define
\begin{align}\label{eq:defxtau}
\mathcal{X}_\tau
=\frac{\sqrt{1+\tau}}{2\sqrt{n}}\bigl({G}+{G}^{*}\bigr)
+\frac{\sqrt{1-\tau}}{2\sqrt{n}}\bigl({G}-{G}^{*}\bigr),
\end{align}
and write eGinOE, eGinUE, and eGinSE for the corresponding elliptic ensembles.  
Let us recall the joint eigenvalue densities of the elliptic Ginibre ensembles defined in \eqref{eq:defxtau} in the real, complex, and quaternion cases.
For $z=x+\ii y$ and $\bz=(z_1,\ldots,z_n)$, we write
$\dd^2z=\dd x\,\dd y$ and $\dd^{2n}\bz=\prod_{j=1}^n\dd^2z_j$
for Lebesgue measure on $\C$ and $\C^n$, respectively.
In the complex case eGinUE, the density of eigenvalues is
\begin{align}\label{eq:defpc}
 p_{{\C},n}^{(\tau)}(z_1,\dots,z_n)
=
\frac{1}{Z_{n,\tau}}
\prod_{1\le i<j\le n}|z_i-z_j|^2
\exp\left\{-2n\sum_{\ell=1}^n V_\tau(z_\ell)\right\},
\end{align}
with the elliptic Ginibre external potential
\begin{align}\label{eq:Vtau}
    V_\tau(z)
=
\frac12
\left(
\frac{(\Re z)^2}{1+\tau}
+
\frac{(\Im z)^2}{1-\tau}
\right),
\end{align}
where $Z_{n,\tau}$ is the partition function. 
For the  eGinSE, the eigenvalues occur in conjugate pairs, and the density of the representatives in $\C_+ = \{z \in \C:\Im z>0\}$ is given by \eqref{pdfsymp}.
The eGinOE is more involved as it has real eigenvalues; the eigenvalue density is given in Lemma \ref{le:RGEEd}. The limiting empirical spectral distribution of $\mathcal X_\tau$ (including both members of each quaternion conjugate pair) is the uniform probability distribution on the ellipse $E_\tau$ with density
\begin{align} \label{eq:mutau}
  \mu_\tau(\dd z) = \frac{1}{\pi\left(1-\tau^2\right)} \mathbf{1}_{\{z \in E_\tau \}}\dd^2z,
\end{align}
where $E_\tau=\Bigl\{z=x+\ii y: \frac{x^{2}}{(1+\tau)^{2}}+\frac{y^{2}}{(1-\tau)^{2}}\le 1\Bigr\}$. See \cites{SCSS88, BF25} for the literature on the elliptic law.
%We use the energy $\mathcal E_V$, its minimum $C_{V,D}$ on $\mathcal M_1(D)$ and the normalized functional $I_{V,D}$ from \eqref{defiv}. 
In the complex case, by \cite{PH98} the empirical measure
satisfies an LDP on $\mathcal M_1(\C)$ with speed $2n^2$ and good rate function
\begin{equation}\label{eq:IV-E}
I_{V_\tau,\C}(\mu)
%=\mathcal E_{V_\tau}(\mu)-C_{V_\tau,\C}
=\int_{\C} V_\tau\,\dd\mu
-\frac12\iint_{\C^2}\log|z-w|\,\mu(\dd z)\mu(\dd w)-\frac38.
\end{equation}
Here and throughout, for a closed subset $D\subset\cz$ we denote by $\mathcal M_1(D)$ the space of Borel probability measures on $D$ equipped with the weak topology.
In \cite{BAZ98} and Remark~\ref{rem:ldpege}, it is shown that the real and quaternion ensembles satisfy LDPs with the same rate function \eqref{eq:IV-E} on conjugation-invariant measures (and $+\infty$
otherwise) with speeds $n^2$ and $4n^2$, respectively.
%We first recall the known results. The LDP for the empirical spectral measure of (elliptic) Ginibre ensembles was proved in \cites{BAZ98,PH98}, while
As mentioned above, the LDPs for the extreme eigenvalues of Ginibre ensembles have appeared only recently; see \cites{Gar17, BFK21, XZ25, byu26}. 
For the fluctuations of the rightmost eigenvalue, see \cites{Ben10,CESX22,CESX23}.

\begin{figure}[ht]
\centering
\begin{subfigure}[t]{0.23\textwidth}
 \centering
 \includegraphics[width=\linewidth]{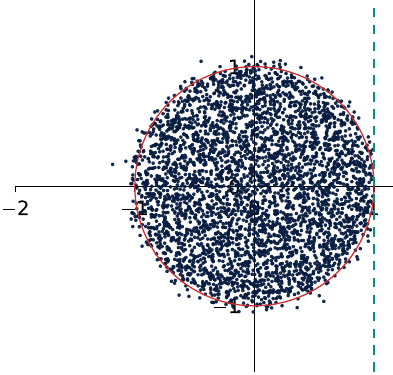}
 \caption{$\zeta=1$}
\end{subfigure}
\begin{subfigure}[t]{0.23\textwidth}
 \centering
 \includegraphics[width=\linewidth]{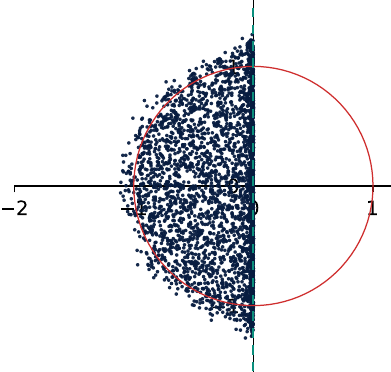}
 \caption{$\zeta=0$}
\end{subfigure}
\begin{subfigure}[t]{0.23\textwidth}
 \centering
 \includegraphics[width=\linewidth]{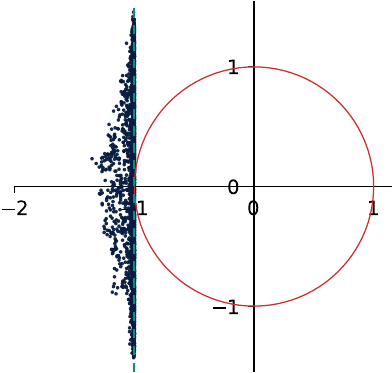}
 \caption{$\zeta=-1$}
\end{subfigure}
\begin{subfigure}[t]{0.23\textwidth}
 \centering
 \includegraphics[width=\linewidth]{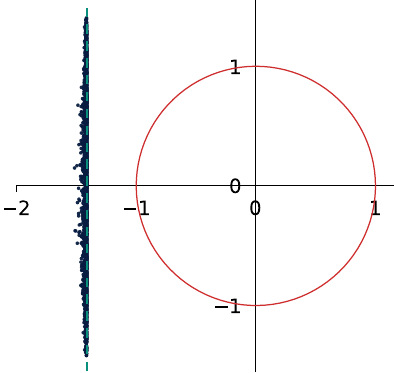}
 \caption{$\zeta=-\sqrt{2}$}
\end{subfigure}
\caption{Conditional eigenvalue distributions of the complex Ginibre ensemble. Each panel is obtained by Metropolis--Hastings sampling \cite{MH70} of the Coulomb gas under the hard constraint $\max_j \Re \lambda_j\le \zeta$, for $\zeta\in\{1,0,-1,-\sqrt2\}$, using $40$ samples with $n=100$. The red curve is the unit circle, and the green dashed line is the wall $\Re z=\zeta$.}
\label{fig:wall}
\end{figure}

The results for the lower tail large deviation probability of the rightmost eigenvalue in the non-Hermitian setting are quite limited. 
In the  Ginibre case $(\tau=0)$,  Armstrong, Serfaty and Zeitouni in 2014 \cite{ASZ14} studied the minimizer when a given portion of the eigenvalues is confined to a subset.  In particular, on the event $\{\max_i\Re\lambda_i\leq\zeta\}$, they proved that the minimizer is the semicircle law on the line $\Re z=\zeta$ if and only if $\zeta\le-\sqrt2$. 
Karakhanyan \cite{Kar17} considered a related problem with a prescribed portion of eigenvalues on a given curve. The analogous transition for Coulomb and Riesz gases in higher dimensions was determined in \cites{FIT26,BLY26}.  For $-\sqrt2<\zeta<1$, the minimizer has both a bulk part and a singular part on the wall \cite{ASZ14}; see Figure~\ref{fig:wall} where one can see that the comparison between $\zeta=-\sqrt2$ and $\zeta=-1$ already indicates the greater complexity outside the far-left regime. As we were finishing this paper, we noted that the concurrent preprint \cite{Byun26} computed the minimizer and the rate function for the one sided constrained  Ginibre ensemble (corresponding to the lower tail large deviation of the rightmost eigenvalue) using a regularization of the external potential. For related constrained problems, we refer to \cite{CFS21} for Coulomb gases and to \cites{AR17,Cha23} for hole probabilities.
%where explicit formulas were obtained in the far-left regime $\zeta\le -\sqrt2$ (besides the trivial exterior regime $\zeta\ge 1$)  
% The main concern of this work is to characterize the minimizer of a more general constrained optimization problem that confines a portion of the eigenvalues in a subset. In particular, when the rightmost eigenvalue is less than $\zeta$ in the far-left regime $\zeta\le -\sqrt2$, the authors showed that the minimizer is  a semicircle law supported on the vertical line $\Re z= \zeta$, leaving the bulk regime $-\sqrt2<\zeta<1$ open since then. As we were finishing this paper, we noticed that the preprints \cites{FIT26,BLY26} revisited the problem in higher dimensions, which focused on when the minimizer is supported on the hard wall and the above open problem remains untouched. 

%The main difficulty is that in the bulk regime the constrained minimizer has both a bulk part and a singular boundary part on $\{\Re z=\zeta\}$; see Figure \ref{fig:wall} for an illustration. The comparison between $\zeta=-\sqrt2$ and $\zeta=-1$ already indicates the greater complexity outside the far-left regime. 
%In the current work, since our concern is the large deviation rate function instead of the minimizer, we manage to find the minimum value of the half-space constrained optimization problem without knowing the two dimensional minimizing measure.

\subsection{Main results}

In this paper, we consider the elliptic Ginibre ensembles with $\tau\in(-1,1)$ and the strip 
\begin{equation}\label{eq:strip}
    D_{\zeta_1,\zeta_2}:=\{z\in\cz: \zeta_1\leq\Re z\leq\zeta_2\}
\end{equation}
for $-\infty\leq\zeta_1<\zeta_2\leq\infty$. 
%Theorem~\ref{le:sMu} gives the minimizer for all such $(\tau,\zeta_1,\zeta_2)$, and Theorem~\ref{thm:eGe} together with Proposition~\ref{le:sRate} gives the rate function for the real, complex, and quaternion ensembles. 
Before stating our main results, let us introduce some notation. 
For a measurable map $T:\cz\to\cz$ and a probability measure $\mu$, we write $T_\#\mu =\mu\circ T^{-1}$ for the push-forward measure of $\mu$ under $T$. Define the noncommutative (or free) entropy
\begin{align}
\Sigma(\mu)= \begin{cases}\iint \log |x-y|\mu( \dd x) \mu(\dd y), & \text { if } \int \log (|x|+1) \mu( \dd x)<\infty, \\ -\infty, & \text { otherwise. }
\end{cases}
\end{align}
The quantity $-\Sigma(\mu)$ is also known as the logarithmic energy of $\mu$. %; see \cite{ST97}.
For a lower semicontinuous potential $V:D\to\R\cup\{+\infty\}$ bounded
from below, set
$$
\mathcal E_V(\mu)=
\begin{cases}
\displaystyle\int_D V\,\dd\mu-\frac12\Sigma(\mu),
&\displaystyle\int_D V\,\dd\mu<\infty,\\
+\infty,&\text{otherwise}.
\end{cases}
$$
We write
\begin{equation}\label{defiv}
C_{V,D}=\inf_{\mu\in\mathcal M_1(D)}\mathcal E_V(\mu),
\qquad
I_{V,D}(\mu)=\mathcal E_V(\mu)-C_{V,D},
\end{equation}
where the second definition applies when $C_{V,D}$ is finite. In particular, by \eqref{eq:IV-E} $C_{V_\tau,\cz}=\frac38$.

\begin{figure}[H]
\centering
\includegraphics[width=0.94\linewidth]{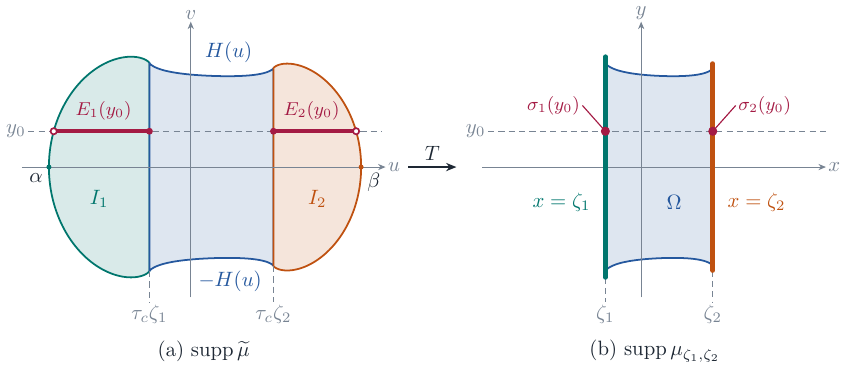}
\caption{Two active walls for $\tau=1/2$, $\zeta_1=-1/4$ and $\zeta_2=1/2$. The map $T$ rescales the middle region horizontally and sends the two outer regions to the corresponding walls. The red intervals at $y_0=1/4$ map to the two red points.}
\label{fig:both}
\end{figure}

To describe the minimizer of $I_{V_\tau,\C}(\mu)$ in $\mathcal M_1( D_{\zeta_1,\zeta_2})$, let $\tau_c=\sqrt{2/(1+\tau)}$ and introduce the potential on $\R$
\begin{equation}\label{def:qz12}
Q_{\zeta_1,\zeta_2}^{(\tau)}(x)
=\frac{x^2}{2(1+\tau)}
+\frac{(\tau_c\zeta_1-x)_+^2+(x-\tau_c\zeta_2)_+^2}
      {2(1-\tau)},
\end{equation}
where $x_+=\max\{x,0\}$ and $(-\infty)_+=0$. This potential will be of fundamental importance when we reduce the planar problem to one dimension as in Lemma \ref{le:ediff}. Let
\[
\nu_{\zeta_1,\zeta_2}
=\underset{\mu\in\mathcal M_1(\R)}{\arg\min}\,
\mathcal E_{Q_{\zeta_1,\zeta_2}^{(\tau)}}(\mu).
\]
From logarithmic potential theory, this measure has a continuous density $\eta_{\zeta_1,\zeta_2}$ supported on an interval $[\alpha,\beta]$; see Lemma~\ref{le:qStr}. To motivate the following construction, we consider the case $\zeta_1=-\8$ and $\zeta_2=+\8$ so that the planar minimizer is the uniform distribution $\mu_\tau$ as in \eqref{eq:mutau}. The marginal distribution of the horizontal variable is a semicircle law, which is the unique minimizer of $I_{Q_{-\8,\8}^{(\tau)},\rz}$ with density $\eta_{-\8,\8}$ after scaling. Conversely, it is straightforward to check that the upper half of the ellipse $\partial E_\tau$ is given by $x\mapsto \pi (1-\tau) \eta_{-\8,\8}(\tau_c x)/\tau_c$. By symmetry, the whole ellipse is recovered by flipping down the graph of the function. This leads us to define
\begin{equation}\label{eq:sH}
H(u)=\frac{\pi(1-\tau)}{\tau_c} 
\eta_{\zeta_1,\zeta_2}(u),\qquad u \in \R.
\end{equation}
In general, the minimizer of $I_{V_\tau,\C}$ over $\mathcal M_1(D_{\zeta_1,\zeta_2})$ consists of a bulk part and at most two line measures on the walls determined by $H$, and the region obtained by reflecting $H$ could spread out of $D_{\zeta_1,\zeta_2}$. One may naively press the outside part onto the two hard walls by taking the length of line segment as the value of density at the point. It turns out that this intuition gives the correct planar minimizer. More precisely, the bulk of the minimizer is defined on
\begin{align}\label{eq:Ome}
   \Omega=\{x+\ii y:\zeta_1<x<\zeta_2,\ |y|<H(\tau_c x)\}.
\end{align}
% $$
% \Omega=\{x+\ii y:
% \max\{\zeta_1,\alpha/\tau_c\}
% <x<\min\{\zeta_2,\beta/\tau_c\},
% \ |y|<H(\tau_c x)\}.
% $$
Thanks to the domain of $H$, the condition $\zeta_1<x<\zeta_2$ in the definition of $\Omega$ is equivalent to $\max\{\zeta_1,\alpha/\tau_c\}
<x<\min\{\zeta_2,\beta/\tau_c\}$. 
For the line measures on the walls, let
$
I_1=[\alpha,\beta]\cap(-\infty,\tau_c\zeta_1]$ and $
I_2=[\alpha,\beta]\cap[\tau_c\zeta_2,\infty).
$
The density on the $j$th wall for $j=1,2$ is given by
\begin{equation}\label{eq:sWall}
\sigma_j(y)=\frac{\tau_c}{2\pi(1-\tau)}|E_j(y)|,
\qquad
E_j(y)=\{u\in I_j:H(u)>|y|\},
\qquad y\in\R,
\end{equation}
where $|E|$ denotes the Lebesgue measure of the set $E$.
The above intuition can be formulated as the following geometric construction.
Define
\begin{align}\label{eq:Tuv}
	\widetilde\mu(\dd u\dd v)
=\frac{\tau_c \mathbf1_{\{ |v|<H(u)\}}}
{2\pi(1-\tau)}\dd u\dd v, \qquad
T(u,v)=\max\{\zeta_1,\min\{u/\tau_c,\zeta_2\}\}+\ii v.
\end{align}
In Figure~\ref{fig:both}, we illustrate the case
$\alpha<\tau_c\zeta_1<\tau_c\zeta_2<\beta$.
At height $y$, $T$ maps each nonempty set $E_j(y)\times\{y\}$ to the point $\zeta_j+\ii y$.

\begin{theorem}\label{le:sMu}
Recall $V_\tau$ in \eqref{eq:Vtau} and
$D_{\zeta_1,\zeta_2}$ in \eqref{eq:strip}. Let $\mu_{\zeta_1,\zeta_2}$ denote the unique minimizer of $I_{V_\tau,D_{\zeta_1,\zeta_2}}(\mu)$ over $\mu\in\mathcal M_1(D_{\zeta_1,\zeta_2})$.
Then, for $z=x+\ii y$,
\begin{equation}\label{eq:sMu}
\mu_{\zeta_1,\zeta_2}(\dd z)
=\frac{\mathbf1_\Omega(z)}{\pi(1-\tau^2)}
\dd^2z
+\sum_{\substack{j=1,2\\|\zeta_j|<\infty}}
\delta_{\zeta_j}(\dd x)\sigma_j(y)\dd y.
\end{equation}
Moreover, 
\begin{equation}\label{eq:sPush}
\mu_{\zeta_1,\zeta_2}=T_\#\widetilde\mu.
\end{equation}

\end{theorem}

We next turn to the lower tail large deviation probability, which can be regarded as applications of the empirical measure LDPs. 
\begin{theorem}\label{thm:eGe} Let $\mathcal X_\tau$ be given by \eqref{eq:defxtau} with $\tau\in(-1,1)$ and $\beta=1,2,4$ for the real, complex, and quaternion cases, respectively.
Let $\lambda_1,\dots,\lambda_n$ denote its eigenvalues for the real and complex cases; in the quaternion case,  $\lambda_1,\dots,\lambda_n\in\C_+$ are the upper half-plane representatives. Then for $-\8\le\zeta_1<\zeta_2\le\8,$
\begin{align}\label{eq:lamre}
\lim_{n\to\infty}
\frac{1}{\beta n^2}
\log
\mathbb P\bigl( \zeta_1 \leq  \Re \lambda_i \leq \zeta_2,  1\leq i\leq n \bigr)
= -I_{V_\tau,\C}(\mu_{\zeta_1,\zeta_2}) =:
-\mathcal I_\tau(\zeta_1,\zeta_2).
\end{align}
In the complex case, \nc
\begin{align}\label{eq:lamim}
\lim_{n\to\infty}
\frac{1}{2n^2}
\log
\mathbb P\left(
\zeta_1\leq\Im\lambda_i\leq\zeta_2,\
1\leq i\leq n
\right)
=
-\mathcal I_{-\tau}(\zeta_1,\zeta_2).
\end{align}
For the real and quaternion ensembles, suppose that
$-\infty\leq\zeta_1<0<\zeta_2\leq\infty$. Then
\begin{align}\label{eq:ege4}
\lim_{n\to\infty}
\frac{1}{\beta n^2}
\log
\mathbb P\left(
\{\Im\lambda_i,\Im\bar\lambda_i\}\subseteq[\zeta_1,\zeta_2],
 1\leq i\leq n
\right)
=
-\mathcal I_{-\tau}(-(|\zeta_1|\wedge \zeta_2), |\zeta_1|\wedge \zeta_2 ).
\end{align}
For the real ensemble, 
\begin{align}\label{eq:eGereal}
    \lim_{n\to\infty}
\frac{1}{n^2}
\log
\mathbb P\left(
  \Im \lambda_i = 0, 1\le i\le n
\right)=-\frac14\log\frac{2}{1+\tau}.
\end{align}
\end{theorem}
The all real probability in \eqref{eq:eGereal} is computed separately in the proof without interchanging the limits in $n$ and the strip width. In the complex and quaternion cases, the all real event has probability zero.
The limit in \eqref{eq:eGereal} agrees with \cites{Ede97,FPN08}.

Moreover, we can go one step further to the next order in asymptotic confined probability, which turns out to be $n\log n$. The total mass on the walls determines the coefficient.

\begin{theorem}\label{pr:real}
Let $\lambda_1,\ldots,\lambda_n$ be as in Theorem~\ref{thm:eGe} with $\beta=1$.
Then, as $n\to\infty$,
$$
-\log\PP\bigl(\lambda_i\in D_{\zeta_1,\zeta_2},\ 1\leq i\leq n\bigr)
=n^2\mathcal I_\tau(\zeta_1,\zeta_2)
+\frac{\mu_{\zeta_1,\zeta_2}(\partial D_{\zeta_1,\zeta_2})}{4}\,n\log n+O(n).
$$
\end{theorem}

\begin{remark}
For $\beta\in\{2,4\}$ in Theorem~\ref{thm:eGe}, a similar argument actually gives
$$
-\log\PP\bigl(\lambda_i\in D_{\zeta_1,\zeta_2},\ 1\leq i\leq n\bigr)
=\beta n^2\mathcal I_\tau(\zeta_1,\zeta_2)
+\frac{\mu_{\zeta_1,\zeta_2}(\partial D_{\zeta_1,\zeta_2})}{2}\,n\log n+O(n),
\quad n\to\infty.
$$
As finer results are contained in our forthcoming paper, and these cases lack direct applications compared to the real ensemble, we omit the proof here.
\end{remark}

\begin{remark}\label{rem:mass}
By \eqref{eq:sPush}, $\mu_{\zeta_1,\zeta_2}(\partial D_{\zeta_1,\zeta_2})
=\nu_{\zeta_1,\zeta_2}(I_1)+\nu_{\zeta_1,\zeta_2}(I_2)$. For a single wall,
integrating \eqref{eq:qden} as in \eqref{eq:sKR}, we get
$$
\mu_{-\infty,\zeta}(\partial D_{-\infty,\zeta})
=\begin{cases}
1,&\zeta\leq-\zeta_c,\\
\dfrac{[\pi(1-\tau)+(1+\tau)\theta](\theta-\sin\theta\cos\theta)
+(1+\tau)A(\theta)\sin\theta}{\pi D_\tau(\theta)},&-\zeta_c<\zeta<1+\tau,\\
0,&\zeta\geq1+\tau,
\end{cases}
$$
where $A,D_\tau$ and $\theta=\theta(\zeta)$ are as in Proposition~\ref{le:sRate}(i).
\end{remark}

We now give the rate function $\mathcal I_\tau(\zeta_1,\zeta_2)$ for a general strip. For a single right wall, the two critical positions are $-\zeta_c$ and $1+\tau$, where
\begin{equation}\label{eq:zetac}
    \zeta_c=(1+\tau)\sqrt{\frac{2}{1-\tau}}.
\end{equation}

\begin{proposition}\label{le:sRate}
With the notation of Lemma \ref{le:qStr}, let
\begin{align*}
D_L=(\tau_c \zeta_1-m)(\pi-\theta_1)+d\sin\theta_1, \qquad
D_R=(m-\tau_c \zeta_2)\theta_2+d\sin\theta_2,\\
K_L=\int_\alpha^\beta(\tau_c \zeta_1-x)_+
\nu_{\zeta_1,\zeta_2}(\dd x), \qquad
K_R=\int_\alpha^\beta(x-\tau_c \zeta_2)_+
\nu_{\zeta_1,\zeta_2}(\dd x).
\end{align*}
Then
\begin{equation}\label{eq:sRate}
\mathcal I_\tau(\zeta_1,\zeta_2)
=\frac14\log\frac{2(1+\tau)}{d^2}
+\frac{\tau_c\bigl[\zeta_1(D_L+\pi K_L)-\zeta_2(D_R+\pi K_R)\bigr]}
{4\pi(1-\tau)}.
\end{equation}
All terms associated with an infinite wall are omitted.
In particular, the following hold:
\begin{itemize}
\item[(i)] For $\zeta\leq1+\tau$, we have
\begin{equation}\label{eq:singleRate}
\mathcal I_\tau(-\infty,\zeta) = \begin{cases}
\frac14\log\frac{D_\tau(\theta)}{\pi(1-\tau)}
-\frac{\zeta\bigl(6A(\theta)D_\tau(\theta)-\pi(1-\tau)\sin^3\theta\bigr)}
{6\sqrt{\pi(1-\tau)} D_\tau(\theta)^{3/2}},
&-\zeta_c<\zeta\leq 1+\tau,\\
\frac{\zeta^2}{2(1+\tau)}
+\frac14\log\frac{2}{1-\tau},
&\zeta\leq-\zeta_c,
\end{cases}
\end{equation}
where
$A(\theta)=\sin\theta-\theta\cos\theta,$
$D_\tau(\theta)
=
\pi(1-\tau)+(1+\tau)(\theta-\sin\theta\cos\theta),$
and in the first branch $\theta=\theta(\zeta)\in[0,\pi)$ is the unique solution to
\begin{align}\label{eq:egezt}
    \zeta
=
\frac{1+\tau}{\sqrt{\pi(1-\tau)}}
\frac{\bigl(\pi(1-\tau)+(1+\tau)\theta\bigr)\cos\theta-(1+\tau)\sin\theta}
{\sqrt{D_\tau(\theta)}}.
\end{align}
\item[(ii)] For $0<\zeta \leq 1+\tau,$ we have
$$\mathcal I_\tau(-\zeta,\zeta)
=
\frac14
\log
\frac{\widehat D_\tau(\theta)}{\pi(1-\tau)}
-
\frac{\zeta \widehat A_\tau(\theta)}
{3\sqrt{\pi(1-\tau)} \widehat D_\tau(\theta)^{3/2}},$$
where 
$E(\theta)
=
-\sin^2\theta\cos\theta
+
3\theta\sin\theta\cos^2\theta
+
4\cos^3\theta\log(\cos\theta)$, 
\begin{align*}
& \widehat D_\tau(\theta)
=
\pi(1-\tau)
+
2(1+\tau)(\theta-\sin\theta\cos\theta),\\
& \widehat A_\tau(\theta) 
=
3\widehat D_\tau(\theta)A(\theta)
+
\bigl[\pi(1-\tau)+2(1+\tau)\theta\bigr](3A(\theta)
-
\sin^3\theta)
+
2(1+\tau)E(\theta),
\end{align*}
and $\theta=\theta(\zeta)\in [0,\pi/2)$ is the unique solution to
\begin{equation}\label{eq:thjtau}
\zeta
=
(1+\tau)\cos\theta
\sqrt{
\frac{\pi(1-\tau)}
{\widehat D_\tau(\theta)}
}.
\end{equation}
\item[(iii)] For the degenerate strip $D_{0,0}=\ii\R$, the energy difference is
$$
\mathcal I_{-\tau}(0,0)
:=C_{V_{-\tau},\ii\R}-C_{V_{-\tau},\C}
=\frac14\log\frac{2}{1+\tau}.
$$
\end{itemize}

\end{proposition}
For $\tau=0$, part (i) recovers the rate function of
\cite{ASZ14} for $\zeta\leq-\sqrt2$.
We next describe some regularity properties of the rate functions. 

\begin{corollary}\label{co:crit}
Let $-1<\tau<1$. Then
\begin{itemize}
\item[(i)] On $\{(\zeta_1,\zeta_2)\in\R^2:\zeta_1<\zeta_2\}$,
$\mathcal I_\tau$ is $C^2$ and jointly convex, with Hessian
\begin{equation}\label{eq:hess}
\nabla^2\mathcal I_\tau
=\frac{\tau_c^2}{\pi(1-\tau^2)}
\operatorname{diag}_{j=1,2}\left(\int_{I_j}\sqrt{(x-\alpha)(\beta-x)}\,\dd x\right)
-\partial_{\zeta_1}\partial_{\zeta_2}\mathcal I_\tau
\begin{pmatrix}1&-1\\-1&1\end{pmatrix}.
\end{equation}
Moreover, $\partial_{\zeta_1}\partial_{\zeta_2}\mathcal I_\tau\leq0$,
with strict inequality precisely when $\alpha<\tau_c\zeta_1<\tau_c\zeta_2<\beta$,
and
$$
\operatorname{rank}(\nabla^2\mathcal I_\tau)
=\mathbf1_{\{\tau_c\zeta_1>\alpha\}}+\mathbf1_{\{\tau_c\zeta_2<\beta\}}.
$$
\item[(ii)] The function $\zeta\mapsto\mathcal I_\tau(-\infty,\zeta)$
is $C^3$ on $\R$ and real analytic on $\R\setminus\{-\zeta_c,1+\tau\}$.
It fails to be $C^4$ at both critical points.
As $\delta\downarrow0$,
\begin{align}\label{eq:crit}
\mathcal I_\tau(-\infty,-\zeta_c+\delta)
={}&\frac{(\zeta_c-\delta)^2}{2(1+\tau)}
+\frac14\log\frac{2}{1-\tau}
-\frac{16\sqrt2(1+\tau)}{105\pi}
 \left(\frac{\delta}{\zeta_c}\right)^{7/2}
+O(\delta^4),\\
\mathcal I_\tau(-\infty,1+\tau-\delta)\label{eq:critR}
={}&\frac{32\sqrt2 \delta^{7/2}}{105\pi(1-\tau)(1+\tau)^{5/2}}
   +O(\delta^4).
\end{align}
\end{itemize}
\end{corollary}

Note that at the right edge the critical exponent in \eqref{eq:critR} is $7/2$, compared with $3$ for Gaussian Hermitian ensembles in the physics literature \cite{MS14}.

\begin{remark}
The expression for $\mathcal I_\tau(-\infty, 0)$ simplifies to
$$
\mathcal I_\tau(-\infty, 0)
=
\frac14
\log\left(
\frac{1+\tau}{\pi(1-\tau)}
\frac{\sin^3\theta_0}{\cos\theta_0}
\right)
$$
where
$\theta_0=\theta_0(\tau)\in(0,\pi/2)$ is the unique solution to
$\tan\theta_0
=
\theta_0+\pi(1-\tau)/(1+\tau).$
In particular, for the standard Ginibre case $\tau=0$, $\mathcal I_0(-\8,0)\approx 0.0774.$
\end{remark}
\begin{figure}[ht]
 \centering
 \includegraphics[width=0.6\linewidth]{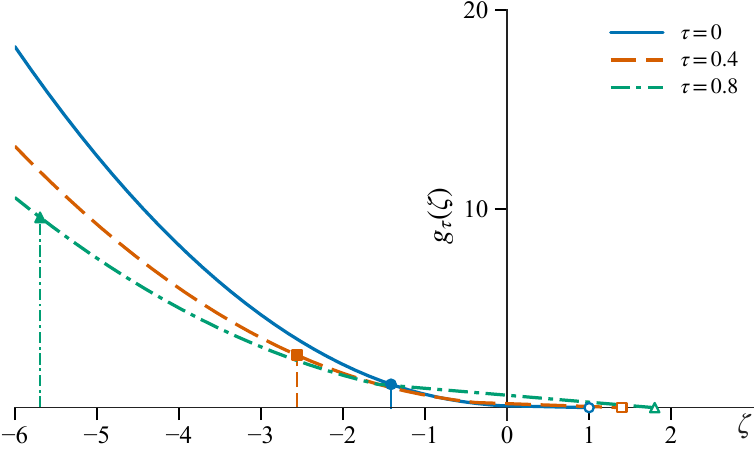}
 \caption{Graphs of $\mathcal I_\tau(-\infty, \zeta)$ for $\tau=0,0.4,0.8$. The filled markers indicate the transition point $\zeta=-\zeta_c$ to the left of which the constrained equilibrium measure is supported on the vertical line $\Re z=\zeta$, while the open markers indicate the right edge $\zeta=1+\tau$, where the rate function vanishes.}
\end{figure}

We establish a useful identity for the one sided logarithmic potential.  For $z\in \cz$, define
\begin{align*}
    \Phi(z;\mu)= \int_\cz \log |z-w| \mu(\dd w).
\end{align*}
Following \cite{BFK21}, for $x\in\rz$ we write $\mu_x=\mu_{-\8,x}$ for the one sided planar equilibrium measure and $K_\tau(x)=\ix_\tau(-\8,x)$ for the lower tail rate function. 

\begin{corollary}\label{co:cont}
    For $x< 1+\tau$, we have
    \begin{align}\label{eq:PhiKK}
        \Phi(x;\mu_x)=\frac{x^2}{2(1+\tau)}-2 K_\tau(x)+\frac{x}{2}K_\tau' (x)-\frac12.
    \end{align}
    Consequently, 
    \begin{equation}\label{eq:bfk23}
        \lim_{x\uparrow 1+\tau} \Phi(x;\mu_x) =\lim_{x\downarrow 1+\tau} \Phi(x;\mu_{\tau}),
    \end{equation}
    where $\mu_{\tau}$ is the unconstrained equilibrium measure \eqref{eq:mutau}.
\end{corollary}

\begin{remark}
Our results have also resolved some open questions besides settling the planar equilibrium problem initialized in \cite{ASZ14}. Indeed, Ben Arous, Fyodorov and Khoruzhenko \cite{BFK21} considered lower tail large deviations of the rightmost eigenvalue of the real elliptic Ginibre ensemble in their investigation of the stable equilibria of complex systems. Our one sided results have the following implications:
\begin{enumerate}
    \item[(i)] In \cite[Eq.~(23)]{BFK21}, they assumed the continuity property \eqref{eq:bfk23} of the logarithmic potential, which is now verified in Corollary \ref{co:cont}.
    \item[(ii)] In \cite[Eq.~(24)]{BFK21}, they conjectured that 
    \[
    \pz\big(\max_{i=1,\dots,n} \Re \la_i <x\big) =\exp[-n^2 K_\tau(x)- n T_\tau(x)+o(n)], \quad x<1+\tau.
    \]
 Theorem \ref{pr:real} shows that the next order in asymptotic expansion is actually $n\log n$ with coefficient $\frac14\mu_x(\partial D_{-\8,x})$. In particular, $\mu_x(\partial D_{-\8,x})=0$ if and only if $x\ge 1+\tau$ by the definition \eqref{eq:sWall} and Lemma \ref{le:sMap}(iii).
    \item[(iii)] In \cite{BFK21}*{Supplementary Information Eq.~(86)}, it was predicted using a scaling argument that asymptotically 
    \[
    K_\tau(x)\sim a_K(1+\tau -x)^{p_K}, \quad x\uparrow 1+\tau,
    \]
    and the critical exponent is $p_K=4$. Corollary \ref{co:crit}(ii) shows that such an asymptotic relation holds for $p_K=7/2$ with coefficient $a_K=\frac{32\sqrt2}{105\pi(1-\tau)(1+\tau)^{5/2}}$.
\end{enumerate}
\end{remark}

\subsection{Organization}
In Section~\ref{sec:pot}, we solve the one dimensional equilibrium problem after recalling some preliminaries from logarithmic potential theory. Then Theorem~\ref{le:sMu} is established in Section~\ref{sec:strp}. In Section~\ref{sec:ldp},
we prove Theorems~\ref{thm:eGe} and \ref{pr:real}, Proposition~\ref{le:sRate}, and Corollaries~\ref{co:crit} and \ref{co:cont}. In the appendices, we derive the empirical measure LDPs for the eGinSE and eGinOE. 

\subsection*{Acknowledgments and statement on AI use}
The main results Theorem \ref{thm:eGe} and Proposition \ref{le:sRate} had been obtained during spring 2026 along with \cites{WZbeta, WZschatten}, and had been presented in several conferences and seminars starting from the 21st Workshop on Markov Processes and Related Topics at Beijing in July 2026. These results were derived mostly by us, with occasional assistance from large language models (ChatGPT and DeepSeek) and Mathematica for evaluating complicated integrals. For a long time, we did not know how to find the planar minimizer. After many-round interactions with LLMs, finally ChatGPT Pro 6.2 proposed a strategy in November 2026 based on the one dimensional equilibrium measure. We worked out the details, rewrote the proofs and formulated the result as Theorem \ref{le:sMu}. In addition, we also used LLMs to check grammar, generate figures and review the proofs. We take full responsibility for all the content in this paper.

As we were finalizing this paper, we noticed the concurrent work \cite{Byun26} on arXiv, which derived the single wall constrained equilibrium measure of Ginibre potential and obtained the one sided large deviation rate function for the complex Ginibre ensemble together with its regularity. These results overlap with the one sided and $\tau=0$ case in Theorem \ref{le:sMu}, the $\bt=2,\tau=0$ and one sided case in Theorem \ref{thm:eGe}, Proposition \ref{le:sRate} and Corollary \ref{co:crit}. The method in that paper seems different from here.

\section{The one dimensional equilibrium problem}\label{sec:pot}

\subsection{Logarithmic potential theory}
Recall the definitions in \eqref{defiv}.
Following \cite{ST97}, $e^{-V}$ is an admissible weight on $D$ if $V$ is lower
semicontinuous, finite on a set of positive logarithmic capacity and,
when $D$ is unbounded, satisfies
$$
\lim_{\substack{|z|\to\infty\\z\in D}}(V(z)-\log|z|)=+\infty.
$$
In this case, $C_{V,D}\in\R$ and $I_{V,D}$ has a unique minimizer
with compact support by \cite{ST97}*{Theorem~I.1.3}.
The following description of the one-dimensional equilibrium measure
follows from Theorems IV.1.10, IV.1.11 and IV.2.4 and Corollary IV.1.12
in \cite{ST97}.

\begin{lemma}\label{remr}
Let $D=[u_1,u_2]$, where $u_1=-\infty$ and $u_2=\infty$ are allowed, and let $\mu_D=\argmin_{\nu\in\mathcal M_1(D)} I_{V,D}(\nu).$ Assume that $w=e^{-V}$ is an admissible weight on $D$, and write $\mathcal S_D=\supp(\mu_D).$ 
Suppose that $\mathcal S_D=[v_1,v_2]\subset D$, that $w>0$ is absolutely continuous on $[v_1,v_2]$, and that $ w'\in L^p([v_1,v_2])$ for some $p>1.$ Then $\mu_D$ is locally absolutely continuous on $(v_1,v_2)$, and its density is given by
\begin{align}\label{eq:densd}
\sigma_D(x)
=
\frac{\pi-\ell(x)}{\pi^2\sqrt{(v_2-x)(x-v_1)}},
\quad
\ell(x):=\pv\int_{v_1}^{v_2}
\sqrt{(v_2-y)(y-v_1)} \frac{V'(y)}{x-y} \dd y.
\end{align}

Assume in addition that either $V$ is convex on $(u_1, u_2)$, or $x V^{\prime}(x)$ increases on $(u_1, u_2)$ when $\left[u_1, u_2\right) \subset[0, \infty)$. Then $\mathcal S_D$ is a compact interval, say $\mathcal S_D=[a,b]\subset [u_1,u_2].$
The support endpoints satisfy
\begin{align}
\frac1\pi\int_a^b V'(x)\sqrt{\frac{x-a}{b-x}}\dd x
&\begin{cases}=1,&b<u_2,\\ \leq1,&b=u_2,\end{cases}\label{eqb}\\
\frac1\pi\int_a^b V'(x)\sqrt{\frac{b-x}{x-a}}\dd x
&\begin{cases}=-1,&a>u_1,\\ \geq-1,&a=u_1.\end{cases}\label{eqa}
\end{align}
If $V$ is convex, these conditions characterize the support $[a,b]$. The candidate measure can also be verified using \eqref{eq:densd} and the equilibrium criterion in
Lemma \ref{lemr}.

Finally, if $D=\mathbb R$, $V$ is even, $V'$ exists on $(0,\infty)$, and $xV'(x)$ is positive and increasing on $(0,\infty)$, then $\mathcal S_D=[-a,a],$ where $a>0$ is characterized by 
\begin{align}
 \frac{2}{\pi}\int_0^1\frac{at V'(at)}{\sqrt{1-t^2}} \dd t =1. 
\end{align}
\end{lemma}
The second result gives a necessary and sufficient criterion for the extreme measure. In practice, once a candidate $\mu_\zeta$ is proposed, it suffices to check equilibrium condition \eqref{equcon}.

\begin{lemma}[Theorems I.1.3 and I.3.3 in \cite{ST97}] \label{lemr}
Let $e^{-V}$ be an admissible weight on the closed set $D$ and $\mu_V=\argmin_{\nu\in\mx_1(D)} I_{V,D}(\nu)$ the equilibrium measure associated with $V$ on $D$. Suppose that $\sigma\in \mathcal M_1(D)$ has compact support $S:=\supp(\sigma)$ and finite noncommutative entropy.
Then $\sigma=\mu_V$ if and only if there exists a constant $F_V\in\mathbb R$ such that
\begin{equation}\label{equcon}
V(z)- \int_D \log|z-t| \sigma(\dd t)
\begin{cases}
=F_V, & \text{q.e. on } S,\\
\ge F_V, & \text{q.e. on } D.
\end{cases}
\end{equation}
In particular, whenever \eqref{equcon} holds, one necessarily has $S=\supp(\mu_V)$.
\end{lemma}

We now relate the constant $F_V$ to the  noncommutative entropy.
By \cite{ST97}*{Remark I.1.7}, measures of finite logarithmic energy do not charge sets of zero logarithmic capacity. Hence the equality in \eqref{equcon} holds $\mu_V$ almost everywhere and
\begin{equation}\label{eq:Sigma}
\Sigma(\mu_V)
=
\int_D V(z) \mu_V(\dd z)-F_V.
\end{equation}
Moreover, if $\supp\mu_V=[\alpha,\beta]$ with $\alpha<\beta$,
averaging the equality in \eqref{equcon} against the arcsine law gives
\begin{equation}\label{eq:arAvg}
F_V
=\frac1\pi\int_\alpha^\beta
\frac{V(x)}{\sqrt{(\beta-x)(x-\alpha)}}\dd x
-\log\frac{\beta-\alpha}{4}.
\end{equation}
Here we used
$$
\int_\alpha^\beta
\frac{\log|x-y|}{\pi\sqrt{(\beta-x)(x-\alpha)}}\dd x
=\log\frac{\beta-\alpha}{4},
\qquad y\in[\alpha,\beta].
$$
\begin{remark}[{\cite{WZbeta}*{Remark 2.1}}]\label{rem:qepw}
In the setting of Lemma \ref{lemr}, assume that $D\subset\mathbb R$ is a closed interval with nonempty interior. 
Suppose that $V$ is finite and continuous in the interior and that its boundary values are its interior limits, possibly $+\infty$. Then the quasi-everywhere relations in \eqref{equcon} actually hold everywhere:
\begin{align}\label{eq:vLog}
 V(x)-\int\log|x-y| \mu_V(\dd y)
 \begin{cases}
  =F_V,&x\in \supp(\mu_V),\\
 \geq F_V,&x\in D.
 \end{cases}
\end{align}
%Indeed, we first show that $x\mapsto\int\log|x-y| \mu_V(\dd y)$ is continuous on $D$.  \cite{ST97}*{Theorem I.4.4} gives continuity outside $\supp(\mu_V)$.  Since $e^{-V}$ is a continuous admissible weight, \cite{ST97}*{Theorem I.5.1} applies. If $D=\mathbb R$, each support point belongs to the  boundary of both components of $\mathbb C\setminus D$. Thus Theorem I.5.1(ii) applies. If $D$ is a bounded closed interval or a closed half line, $\mathbb C\setminus D$ is connected and every support point is a regular boundary point for the Dirichlet problem. Theorem I.5.1(iv) therefore applies.  Thus the logarithmic potential is continuous on $D$. Together with the continuity and boundary limits of $V$, this extends \eqref{equcon} to \eqref{eq:vLog}.
\end{remark}

\subsection{The one dimensional equilibrium measure}
We first give the one dimensional equilibrium measure for the potential $Q_{\zeta_1,\zeta_2}^{(\tau)}$ in \eqref{def:qz12}. Its density will be used to construct the equilibrium measure $\mu_{\zeta_1,\zeta_2}$ in Section~\ref{sec:strp}.
Recall that $\tau_c=\sqrt{2/(1+\tau)}$ and $\zeta_c$ is given by \eqref{eq:zetac}.
With $A$ and $D_\tau$ as in Proposition~\ref{le:sRate}(i), let
$$
d_\tau(\theta)=\sqrt{\frac{2\pi(1-\tau^2)}{D_\tau(\theta)}},
\qquad
m_\tau(\theta)=-\frac{(1+\tau)A(\theta)}{\pi(1-\tau)}\,d_\tau(\theta), \qquad 0<\theta<\pi.
$$
Throughout this section, we adopt the convention $0\cdot(\pm\infty)=0$.

\begin{lemma}\label{le:qStr}
Let $-1<\tau<1$ and $-\infty\leq\zeta_1<\zeta_2\leq\infty$.
Then the equilibrium measure $\nu_{\zeta_1,\zeta_2}= \argmin_{\mu\in\mathcal M_1(\mathbb R)}I_{Q_{\zeta_1,\zeta_2}^{(\tau)},\R}(\mu)$
has support $[\alpha,\beta]=[m-d,m+d]$, where $m\in\mathbb R$ and $d>0$ are uniquely determined by
\begin{equation}\label{eq:qends}
    \begin{aligned}
0={} & \frac{\pi m}{1+\tau}
+\frac{(m-\tau_c \zeta_1)(\pi-\theta_1)-d\sin\theta_1}{1-\tau} 
+\frac{(m-\tau_c \zeta_2)\theta_2+d\sin\theta_2}{1-\tau},\\
1={} & \frac{d^2}{2(1+\tau)}
+\frac{d^2}{2\pi(1-\tau)}
\bigl(\pi-\theta_1+\theta_2
+\sin\theta_1\cos\theta_1-\sin\theta_2\cos\theta_2\bigr), 
\end{aligned}
\end{equation}
and 
\begin{align} \label{eq:thetaj}
 \theta_j=\arccos\left(
\max\left\{-1,\min\left\{1,\frac{\tau_c\zeta_j-m}{d}\right\}\right\}
\right),\qquad j=1,2.	
 \end{align} 
The density of $\nu_{\zeta_1,\zeta_2}$ is strictly positive on $(\alpha,\beta)$
and is given by
\begin{align}\label{eq:qden}
\eta_{\zeta_1,\zeta_2}(x)
={}&\left(\frac1{\pi(1+\tau)}
+\frac{\pi-\theta_1+\theta_2}{\pi^2(1-\tau)}\right)
\sqrt{d^2-(x-m)^2}\notag\\
&{}+\frac1{\pi^2(1-\tau)}
\sum_{\substack{j=1,2\\0<\theta_j<\pi}}(-1)^j(x-\tau_c\zeta_j)\log\left|
\frac{\sin((\arccos((x-m)/d)+\theta_j)/2)}
{\sin((\arccos((x-m)/d)-\theta_j)/2)}\right|. 
\end{align}
The endpoints $\alpha$ and $\beta$ are $C^1$ functions of
$(\zeta_1,\zeta_2)$ on $\{(\zeta_1,\zeta_2)\in\R^2:\zeta_1<\zeta_2\}$. Extending $\eta_{\zeta_1,\zeta_2}$ by zero outside $(\alpha,\beta)$, there exists a constant $C>0$ such that
$$
|\eta_{\zeta_1,\zeta_2}(x)-\eta_{\zeta_1,\zeta_2}(y)|
\leq C|x-y|^{1/2},\qquad x,y\in\mathbb R.
$$
For each $-\zeta_c<\zeta\leq1+\tau$, equation \eqref{eq:egezt}
has a unique solution $\theta(\zeta)\in[0,\pi)$. The parameters are given in the following table:
\begin{table}[!htp]
\centering
\caption{Wall positions and parameters}
\begin{tabular}{@{}l@{\ }l@{\quad}l@{}}
\textup{Case} & \textup{Conditions on $(\zeta_1,\zeta_2)$} & $(m,d,\theta_1,\theta_2)$\\
\textup{1:} & $\zeta_2\leq-\zeta_c$ & $(\zeta_2/\tau_c,\sqrt{1-\tau^2},\pi,\pi)$\\
\textup{2:} & $\zeta_1\geq\zeta_c$ & $(\zeta_1/\tau_c,\sqrt{1-\tau^2},0,0)$\\
\textup{3:} & $\zeta_1\leq-1-\tau,\ \zeta_2\geq1+\tau$ & $(0,\sqrt{2(1+\tau)},\pi,0)$\\
\textup{4:} & $-\zeta_c<\zeta_2<1+\tau,\ \tau_c\zeta_1\leq m_\tau(\theta(\zeta_2))-d_\tau(\theta(\zeta_2))$ & $(m_\tau(\theta(\zeta_2)),d_\tau(\theta(\zeta_2)),\pi,\theta(\zeta_2))$\\
\textup{5:} & $-1-\tau<\zeta_1<\zeta_c,\ \tau_c\zeta_2\geq d_\tau (\theta(-\zeta_1))-m_\tau(\theta(-\zeta_1))$ & $(-m_\tau(\theta(-\zeta_1)),d_\tau(\theta(-\zeta_1)),\pi-\theta(-\zeta_1),0)$\\
\textup{6:} & All remaining pairs $(0<\theta_2<\theta_1<\pi)$ & Unique solution to \eqref{eq:qends} and \eqref{eq:thetaj}
\end{tabular}
\end{table}
% $$
% (m,d,\theta_1,\theta_2)=
% \begin{cases}
% \bigl(\zeta_2/\tau_c,\sqrt{1-\tau^2},\pi,\pi\bigr),
%   &\zeta_2\leq-\zeta_c,\\
% \bigl(\zeta_1/\tau_c,\sqrt{1-\tau^2},0,0\bigr),
%   &\zeta_1\geq\zeta_c,\\
% \bigl(0,\sqrt{2(1+\tau)},\pi,0\bigr),
%   &\zeta_1\leq-(1+\tau),\quad\zeta_2\geq1+\tau,\\
% \bigl(m_\tau\!(\theta(\zeta_2)),d_\tau\!(\theta(\zeta_2)),\pi,\theta(\zeta_2)\bigr),
%   &\begin{gathered}
%     -\zeta_c<\zeta_2<1+\tau,\\
%     \tau_c\zeta_1\leq m_\tau\!(\theta(\zeta_2))-d_\tau\!(\theta(\zeta_2)),
%   \end{gathered}\\
% \bigl(-m_\tau\!(\theta(-\zeta_1)),d_\tau\!(\theta(-\zeta_1)),\pi-\theta(-\zeta_1),0\bigr),
%   &\begin{gathered}
%     -(1+\tau)<\zeta_1<\zeta_c,\\
%     \tau_c\zeta_2\geq d_\tau\!(\theta(-\zeta_1))-m_\tau\!(\theta(-\zeta_1)).
%   \end{gathered}
% \end{cases}
% $$
% For all remaining pairs $(\zeta_1,\zeta_2)$, we have
% $0<\theta_2<\theta_1<\pi$, and the parameters
% $(m,d,\theta_1,\theta_2)$ are uniquely determined by
% \eqref{eq:qends} and \eqref{eq:thetaj}.
\end{lemma}

\begin{proof}%[Proof of Lemma \ref{le:qStr}]
By \eqref{def:qz12}, the potential
$Q_{\zeta_1,\zeta_2}^{(\tau)}$ is continuously differentiable and strictly convex on $\mathbb R$. Moreover, as $|x|\to\infty$,
$$
Q_{\zeta_1,\zeta_2}^{(\tau)}(x)-\log|x|
\geq \frac{x^2}{2(1+\tau)}-\log|x|
\to \infty.
$$
Thus, $e^{-Q_{\zeta_1,\zeta_2}^{(\tau)}}$ is an admissible
weight on $\mathbb R$.
By Lemma \ref{remr}, its equilibrium measure is supported
on a compact interval $[\alpha,\beta]:=[m-d, m+d]$. 
Since $D=\mathbb R$, both endpoint conditions
\eqref{eqb} and \eqref{eqa} hold with equality.
Thus $m$ and $d$ are uniquely determined by
\begin{equation}\label{eq:qmom}
\int_\alpha^\beta\frac{Q_{\zeta_1,\zeta_2}^{(\tau)\prime}(x)}{\sqrt{d^2-(x-m)^2}}\dd x=0,
\qquad
\int_\alpha^\beta\frac{xQ_{\zeta_1,\zeta_2}^{(\tau)\prime}(x)}{\sqrt{d^2-(x-m)^2}}\dd x=\pi.
\end{equation}
By  \eqref{eq:thetaj}, we have
$$
\{u\in(0,\pi):m+d\cos u<\tau_c\zeta_1\}
=(\theta_1,\pi),
\qquad
\{u\in(0,\pi):m+d\cos u>\tau_c\zeta_2\}
=(0,\theta_2).
$$
Substituting
\begin{equation}\label{eq:qDer}
Q_{\zeta_1,\zeta_2}^{(\tau)\prime}(x)
=\frac{x}{1+\tau}
-\frac{(\tau_c \zeta_1-x)_+}{1-\tau}
+\frac{(x-\tau_c \zeta_2)_+}{1-\tau}
\end{equation}
into \eqref{eq:qmom} and setting $x=m+d\cos u$, we obtain \eqref{eq:qends}.

For finite $\zeta_1<\zeta_2$, we show that the endpoints $\alpha, \beta$ are $C^1$ as functions of  $(\zeta_1,\zeta_2)$. Let
$$
J(m,d)=\frac1\pi\int_0^\pi Q_{\zeta_1,\zeta_2}^{(\tau)}(m+d\cos t)\,\dd t-\log d.
$$
Writing $x=m+d\cos t$, the endpoint equations
\eqref{eq:qmom} become
\begin{equation}\label{eq:qIFT}
\begin{split}
\partial_m J
&=\frac1\pi\int_0^\pi Q_{\zeta_1,\zeta_2}^{(\tau)\prime}(m+d\cos t)\,\dd t=0,\\
\partial_d J
&=\frac1\pi\int_0^\pi Q_{\zeta_1,\zeta_2}^{(\tau)\prime}(m+d\cos t)\cos t\,\dd t-\frac1d=0.
\end{split}
\end{equation}
By \eqref{eq:qDer}, the integrands in \eqref{eq:qIFT} are Lipschitz in $(m,d,\zeta_1,\zeta_2)$ and the Lipschitz constant is uniform in $t$. Moreover, they are differentiable for a.e.\ $t\in[0,\pi]$. Then dominated convergence theorem and \eqref{eq:thetaj} imply that
$$
\partial_{\zeta_1}\partial_m J
=\frac1\pi\int_0^\pi\partial_{\zeta_1}Q_{\zeta_1,\zeta_2}^{(\tau)\prime}(m+d\cos t)\,\dd t
=-\frac{\tau_c}{\pi(1-\tau)}\int_0^\pi\mathbf1_{\{m+d\cos t<\tau_c\zeta_1\}}\,\dd t
=-\frac{\tau_c(\pi-\theta_1)}{\pi(1-\tau)}.
$$
By similar computations, we conclude
\begin{equation}\label{eq:qJreg}
\partial_m J,\ \partial_d J\in
C^1\bigl(\{(m,d,\zeta_1,\zeta_2)\in\R^4:d>0,\ \zeta_1<\zeta_2\}\bigr).
\end{equation}
Since $Q_{\zeta_1,\zeta_2}^{(\tau)\prime\prime}\geq1/(1+\tau)$ a.e.\ by \eqref{eq:qDer}, for every
$(h,k)\in\R^2\setminus\{(0,0)\}$ we have
\begin{align*}
\begin{pmatrix}h&k\end{pmatrix}\nabla_{m,d}^2J\begin{pmatrix}h\\k\end{pmatrix}
&=\frac1\pi\int_0^\pi Q_{\zeta_1,\zeta_2}^{(\tau)\prime\prime}(m+d\cos t)(h+k\cos t)^2\,\dd t+\frac{k^2}{d^2}\\
&\geq\frac1{\pi(1+\tau)}\int_0^\pi(h+k\cos t)^2\,\dd t
=\frac{h^2+k^2/2}{1+\tau}>0.
\end{align*}
Thus $\nabla_{m,d}^2J$ is positive definite and
\begin{equation}\label{eq:qJpos}
\det\nabla_{m,d}^2J>0.
\end{equation}
By \eqref{eq:qJreg}, \eqref{eq:qJpos} and the implicit function theorem, the unique solution $(m,d)$ of \eqref{eq:qIFT} is $C^1$ in $(\zeta_1,\zeta_2)$, as are $\alpha$ and $\beta$.

Next, we derive \eqref{eq:qden}. Fix $\alpha<x<\beta$.
By \eqref{eq:densd}, we get
\begin{equation}\label{eq:etaPV}
\pi^2\eta_{\zeta_1,\zeta_2}(x)
=\frac1{\sqrt{(x-\alpha)(\beta-x)}}
\left[\pi-\pv\int_\alpha^\beta
\frac{\sqrt{(y-\alpha)(\beta-y)}}{x-y}
Q_{\zeta_1,\zeta_2}^{(\tau)\prime}(y)\,\dd y\right].
\end{equation}
Note that
\begin{align*}
&\pv\int_\alpha^\beta
\frac{\sqrt{d^2-(y-m)^2}\,Q_{\zeta_1,\zeta_2}^{(\tau)\prime}(y)}{x-y}\dd y \\
={} & \bigl(d^2-(x-m)^2\bigr)
\pv\int_\alpha^\beta
\frac{Q_{\zeta_1,\zeta_2}^{(\tau)\prime}(y)}{(x-y)\sqrt{d^2-(y-m)^2}}\dd y +(x-2m)\int_\alpha^\beta
\frac{Q_{\zeta_1,\zeta_2}^{(\tau)\prime}(y)}{\sqrt{d^2-(y-m)^2}}\dd y \\
& 
+\int_\alpha^\beta\frac{yQ_{\zeta_1,\zeta_2}^{(\tau)\prime}(y)}{\sqrt{d^2-(y-m)^2}}\dd y\\
={}&\pi+\bigl(d^2-(x-m)^2\bigr)
\pv\int_\alpha^\beta
\frac{Q_{\zeta_1,\zeta_2}^{(\tau)\prime}(y)}{(x-y)\sqrt{d^2-(y-m)^2}}\dd y.
\end{align*}
Thus, substituting $y=m+d\cos u$ and using \eqref{eq:qDer}
and \eqref{eq:thetaj}, we obtain
\begin{align}
\frac{\pi^2\eta_{\zeta_1,\zeta_2}(x)}
     {\sqrt{d^2-(x-m)^2}} ={} & \pv\int_\alpha^\beta
\frac{Q_{\zeta_1,\zeta_2}^{(\tau)\prime}(y)}
     {(y-x)\sqrt{d^2-(y-m)^2}}\dd y \notag \\
% ={}&\pv\int_0^\pi \frac{Q_{\zeta_1,\zeta_2}^{(\tau)\prime}(m+d\cos u)}  {m+d\cos u-x}\dd u\\
={} & \frac1{1+\tau}\pv\int_0^\pi
\frac{m+d\cos u}{m+d\cos u-x}\dd u\notag +\frac1{1-\tau}\pv\int_{\theta_1}^\pi
\frac{m+d\cos u-\tau_c\zeta_1}
     {m+d\cos u-x}\dd u \notag \\ 
& +\frac1{1-\tau}\pv\int_0^{\theta_2}
\frac{m+d\cos u-\tau_c\zeta_2}
     {m+d\cos u-x}\dd u, \label{eq:etaden}
\end{align}
where the terms corresponding to infinite walls are omitted. 
Note that for $0<u,\phi<\pi$ with $u\neq\phi$,
\begin{equation}\label{eq:dlog}
\frac{\dd}{\dd u}\log\left|
\frac{\sin((\phi+u)/2)}{\sin((\phi-u)/2)}\right|
=\frac{\sin\phi}{\cos u-\cos\phi}.
\end{equation}
Let $\phi(x)=\arccos((x-m)/d)$, so that $d\sin\phi(x)=\sqrt{d^2-(x-m)^2}$. For $0\leq\theta\leq\pi$ with $\theta\neq\phi(x)$, we obtain
$$
\pv\int_0^\theta\frac{\dd u}{m+d\cos u-x}
=\frac{1}{\sqrt{d^2-(x-m)^2}}
\log\left|\frac{\sin((\phi(x)+\theta)/2)}
{\sin((\phi(x)-\theta)/2)}\right|.
$$
The first term in \eqref{eq:etaden} is therefore
$$
\frac1{1+\tau}\pv\int_0^\pi
\frac{m+d\cos u}{m+d\cos u-x}\dd u
=\frac1{1+\tau}\left(\pi+x\pv\int_0^\pi
\frac{\dd u}{m+d\cos u-x}\right)
=\frac{\pi}{1+\tau}.
$$
For $x\in(\alpha,\beta)\setminus\{\tau_c\zeta_1\}$, we compute the second term in \eqref{eq:etaden} as follows:
\begin{align*}
\frac1{1-\tau}\pv\!\int_{\theta_1}^\pi
\frac{m+d\cos u-\tau_c\zeta_1}{m+d\cos u-x}\dd u
={}&\frac{\pi-\theta_1}{1-\tau}
+\frac{x-\tau_c\zeta_1}{1-\tau}\pv\int_{\theta_1}^{\pi}
\frac{\dd u}{m+d\cos u-x}\\ 
={}&\frac{\pi-\theta_1}{1-\tau}
-\frac{x-\tau_c\zeta_1}{1-\tau}\pv\int_0^{\theta_1}
\frac{\dd u}{m+d\cos u-x}\\ 
={}&\frac{\pi-\theta_1}{1-\tau}
-\frac{x-\tau_c\zeta_1}{(1-\tau)\sqrt{d^2-(x-m)^2}}
\log\!\left|\frac{\sin((\phi(x)+\theta_1)/2)}
{\sin((\phi(x)-\theta_1)/2)}\right|.
\end{align*}
If $\tau_c\zeta_1\in(\alpha,\beta)$, then at $x=\tau_c\zeta_1$ the integrand on the left is $1$ and the integral is $\frac{\pi-\theta_1}{1-\tau}$. The last expression extends continuously to this value. Indeed, whenever $0<\theta_j<\pi$,
$$
x-\tau_c\zeta_j
=d(\cos\phi(x)-\cos\theta_j)
=-2d\sin\frac{\phi(x)+\theta_j}{2}
     \sin\frac{\phi(x)-\theta_j}{2}.
$$
Hence, as $x\to\tau_c\zeta_j$,
\begin{align*}
(x-\tau_c\zeta_j)
\log\left|
\frac{\sin((\phi(x)+\theta_j)/2)}
     {\sin((\phi(x)-\theta_j)/2)}
\right|
=(x-\tau_c\zeta_j)
\log\frac{2d\sin^2((\phi(x)+\theta_j)/2)}
         {|x-\tau_c\zeta_j|} \to 0,
%={}&\underbrace{(x-\tau_c\zeta_j)
%\log\left(2d\sin^2\frac{\phi(x)+\theta_j}{2}\right)}_{\to 0}
%-\underbrace{(x-\tau_c\zeta_j)\log|x-\tau_c\zeta_j|}_{\to 0},
\end{align*}
since $\phi(x)\to\theta_j\in(0,\pi)$ and $\lim_{s\to0}s\log|s|=0$.
Evaluating the third term in \eqref{eq:etaden} similarly and combining all three terms, we obtain \eqref{eq:qden} for every $x\in(\alpha,\beta)$ with each summand interpreted by continuity at its threshold. To show strict positivity, note that
$$
\pv\int_\alpha^\beta
\frac{\dd y}{(y-x)\sqrt{d^2-(y-m)^2}}=0
$$
and, by \eqref{eq:qDer},
$$
\frac1{1+\tau}
\leq
\frac{Q_{\zeta_1,\zeta_2}^{(\tau)\prime}(y)
-Q_{\zeta_1,\zeta_2}^{(\tau)\prime}(x)}{y-x}
\leq\frac2{1-\tau^2},
\qquad y\neq x.
$$
It follows from \eqref{eq:etaden} that
$$
\eta_{\zeta_1,\zeta_2}(x)
=\frac{\sqrt{(x-\alpha)(\beta-x)}}{\pi^2}
\int_\alpha^\beta
\frac{Q_{\zeta_1,\zeta_2}^{(\tau)\prime}(y)
-Q_{\zeta_1,\zeta_2}^{(\tau)\prime}(x)}{y-x}
\frac{\dd y}{\sqrt{(y-\alpha)(\beta-y)}}.
$$
Hence
\begin{equation}\label{eq:etaR}
\frac{\sqrt{(x-\alpha)(\beta-x)}}{\pi(1+\tau)}
\leq\eta_{\zeta_1,\zeta_2}(x)
\leq\frac{2\sqrt{(x-\alpha)(\beta-x)}}{\pi(1-\tau^2)}.
\end{equation}
% It follows from \eqref{eq:etaden} that
% \begin{align*}
% \eta_{\zeta_1,\zeta_2}(x)
% %={}&\frac{\sqrt{d^2-(x-m)^2}}{\pi^2} \pv\int_\alpha^\beta \frac{Q_{\zeta_1,\zeta_2}^{(\tau)\prime}(y)} {(y-x)\sqrt{d^2-(y-m)^2}}\dd y\\
% ={}&\frac{\sqrt{d^2-(x-m)^2}}{\pi^2}
% \int_\alpha^\beta
% \frac{Q_{\zeta_1,\zeta_2}^{(\tau)\prime}(y)
% -Q_{\zeta_1,\zeta_2}^{(\tau)\prime}(x)}{y-x}
% \frac{\dd y}{\sqrt{d^2-(y-m)^2}}\\
% \geq{}&\frac{\sqrt{d^2-(x-m)^2}}{\pi^2(1+\tau)}
% \int_\alpha^\beta
% \frac{\dd y}{\sqrt{d^2-(y-m)^2}}
% = \frac{\sqrt{d^2-(x-m)^2}}{\pi(1+\tau)}>0,
% \end{align*}
% where the principal value can be omitted since
% $$
% \int_\alpha^\beta
% \left|
% \frac{Q_{\zeta_1,\zeta_2}^{(\tau)\prime}(y)
% -Q_{\zeta_1,\zeta_2}^{(\tau)\prime}(x)}
% {y-x}
% \right|
% \frac{\mathrm dy}{\sqrt{d^2-(y-m)^2}}
% \leq
% \frac2{1-\tau^2}
% \int_\alpha^\beta
% \frac{\mathrm dy}{\sqrt{d^2-(y-m)^2}}
% ={}\frac{2\pi}{1-\tau^2}<\infty.
% $$
From this we also see  $\eta_{\zeta_1,\zeta_2}(\alpha+) =\eta_{\zeta_1,\zeta_2}(\beta-)=0$ and we extend $\eta_{\zeta_1,\zeta_2}$ continuously to the endpoints.

To prove the H\"older estimate, note that the $j$th summand in
\eqref{eq:qden} vanishes identically when $\theta_j\in\{0,\pi\}$.
For $0\leq t\leq\pi$, define
\begin{align*}
F(t)
={}&\left(\frac1{\pi(1+\tau)}
+\frac{\pi-\theta_1+\theta_2}{\pi^2(1-\tau)}\right)d\sin t\\ 
&{}+\frac{d}{\pi^2(1-\tau)}
\sum_{\substack{j\in\{1,2\}\\0<\theta_j<\pi}}
(-1)^j(\cos t-\cos\theta_j)
\log\left(2d\sin^2\frac{t+\theta_j}{2}\right),
\end{align*}
and let
$$
g(s)=
\begin{cases}
s\log|s|,&s\neq0,\\
0,&s=0.
\end{cases}
$$
Using $\sqrt{d^2-(x-m)^2}=d\sin\phi(x)$
in \eqref{eq:qden} yields
\begin{align}\label{eq:etaFg}
\eta_{\zeta_1,\zeta_2}(x)
=F(\phi(x))-\frac1{\pi^2(1-\tau)}
\sum_{\substack{j\in\{1,2\}\\0<\theta_j<\pi}}
(-1)^jg(x-\tau_c\zeta_j).
\end{align}
Since $\sin((t+\theta_j)/2)>0$ on $[0,\pi]$ for $0<\theta_j<\pi$, we have $F\in C^1([0,\pi])$ and hence $F$ is Lipschitz continuous on $[0,\pi]$.
For $-2d\leq s<t\leq2d$, the Cauchy--Schwarz inequality gives
\begin{align*}
|g(t)-g(s)|
=\left|\int_s^t(1+\log|r|)\dd r\right|
\leq \left(\int_{-2d}^{2d}(1+\log|r|)^2\dd r\right)^{1/2}
|t-s|^{1/2}.
\end{align*}
Since $\phi$ is H\"older continuous of order $1/2$ on $[\alpha,\beta]$ and $|x-\tau_c\zeta_j|\leq2d$ for each summand in \eqref{eq:etaFg}, it follows that
$\eta_{\zeta_1,\zeta_2}$ is H\"older continuous of order $1/2$ on $[\alpha,\beta]$. Since $\eta_{\zeta_1,\zeta_2}(\alpha) =\eta_{\zeta_1,\zeta_2}(\beta)=0$,
the same H\"older estimate holds on $\mathbb R$
for the zero extension of $\eta_{\zeta_1,\zeta_2}$.

To determine $(m,d,\theta_1,\theta_2)$, we compare the thresholds $\tau_c\zeta_1$ and $\tau_c\zeta_2$ with the support $[\alpha,\beta]=[m-d,m+d]$. By \eqref{eq:thetaj}, we consider the following  six cases.
\begin{enumerate}[label=\emph{Case~\arabic*.},leftmargin=*]
\item If $\tau_c\zeta_1<\tau_c\zeta_2\leq\alpha$, then $\theta_1=\theta_2=\pi$.
The equations \eqref{eq:qends} reduce to
$$
0=\frac{\pi m}{1+\tau}+\frac{\pi(m-\tau_c\zeta_2)}{1-\tau},
\qquad
1=\frac{d^2}{2(1+\tau)}+\frac{d^2}{2(1-\tau)}.
$$
Since $d>0$, we obtain
$$
m=\frac{(1+\tau)\tau_c\zeta_2}{2}=\frac{\zeta_2}{\tau_c},
\qquad d=\sqrt{1-\tau^2}.
$$
Moreover, the condition
$\tau_c\zeta_2\leq m-d$ is equivalent to
$$
\zeta_2\leq-\frac{\sqrt{1-\tau^2}}{\tau_c-1/\tau_c}
=-(1+\tau)\sqrt{\frac2{1-\tau}}=-\zeta_c.
$$

\item If $\beta\leq\tau_c\zeta_1<\tau_c\zeta_2$, then
$\theta_1=\theta_2=0$. The equations \eqref{eq:qends} become
$$
0=\frac{\pi m}{1+\tau}+\frac{\pi(m-\tau_c\zeta_1)}{1-\tau},
\qquad
1=\frac{d^2}{2(1+\tau)}+\frac{d^2}{2(1-\tau)}.
$$
Thus $m=\zeta_1/\tau_c$ and $d=\sqrt{1-\tau^2}$. The condition
$m+d\leq\tau_c\zeta_1$ is equivalent to
$$
\zeta_1\geq\frac{\sqrt{1-\tau^2}}{\tau_c-1/\tau_c}
=(1+\tau)\sqrt{\frac2{1-\tau}}=\zeta_c.
$$

\item If $\tau_c\zeta_1\leq\alpha<\beta\leq\tau_c\zeta_2$, then $(\theta_1,\theta_2)=(\pi,0)$.
Equation \eqref{eq:qends} gives
$$
0=\frac{\pi m}{1+\tau},\qquad 1=\frac{d^2}{2(1+\tau)},
\qquad\text{so}\qquad m=0,\quad d=\sqrt{2(1+\tau)}.
$$
Since $d/\tau_c=1+\tau$, the conditions
$\tau_c\zeta_1\leq-d$ and $d\leq\tau_c\zeta_2$ are equivalent to
$\zeta_1\leq-(1+\tau)$ and $\zeta_2\geq1+\tau$, respectively.

\item If $\tau_c\zeta_1\leq\alpha<\tau_c\zeta_2<\beta$, then
$\theta_1=\pi$ and $0<\theta_2<\pi$. Substituting $\theta_1=\pi$
and $m-\tau_c\zeta_2=-d\cos\theta_2$ into \eqref{eq:qends} gives
\begin{align*}
0={}&\frac{\pi m}{1+\tau}
     +\frac{d(\sin\theta_2-\theta_2\cos\theta_2)}{1-\tau}
    =\frac{\pi m}{1+\tau}+\frac{dA(\theta_2)}{1-\tau},\\ 
1={}&\frac{d^2}{2(1+\tau)}
     +\frac{d^2(\theta_2-\sin\theta_2\cos\theta_2)}{2\pi(1-\tau)}
    =\frac{d^2D_\tau(\theta_2)}{2\pi(1-\tau^2)}.
\end{align*}
Solving first for $d$ and then for $m$, we obtain $d=d_\tau(\theta_2)$ and $m=m_\tau(\theta_2).$
By \eqref{eq:thetaj}, we have
\begin{align*}
\zeta_2
={}&\frac{m_\tau(\theta_2)+d_\tau(\theta_2)\cos\theta_2}{\tau_c}=\frac{d_\tau(\theta_2)}{\tau_c}
\left(\cos\theta_2-\frac{(1+\tau)A(\theta_2)}{\pi(1-\tau)}\right).
% \\ 
% ={}&\frac{1+\tau}{\sqrt{\pi(1-\tau)}}
% \frac{[\pi(1-\tau)+(1+\tau)\theta_2]\cos\theta_2-(1+\tau)\sin\theta_2}
%      {\sqrt{D_\tau(\theta_2)}}.
\end{align*}
This is \eqref{eq:egezt} with $\zeta=\zeta_2$.
% To determine its range and prove uniqueness, note that $D_\tau'(\theta)=2(1+\tau)\sin^2\theta$. 
Differentiating the right-hand side of \eqref{eq:egezt} on $(0,\pi)$ gives
\begin{equation}\label{eq:zder}
\frac{\dd\zeta}{\dd\theta}
=-\frac{(1+\tau)\sin\theta}{\sqrt{\pi(1-\tau)}\,D_\tau(\theta)^{3/2}}
\left(\bigl[\pi(1-\tau)+(1+\tau)\theta\bigr]^2
-(1+\tau)^2\sin^2\theta\right)<0,
\qquad 0<\theta<\pi,
\end{equation}
since $0<(1+\tau)\sin\theta<\pi(1-\tau)+(1+\tau)\theta$.
As $D_\tau(0)=\pi(1-\tau)$ and $D_\tau(\pi)=2\pi$, the right-hand
side of \eqref{eq:egezt} decreases continuously from $1+\tau$ to
$-\zeta_c$ on $[0,\pi]$. Thus $\theta(1+\tau)=0$, $\ta(-\zeta_c)=\pi$, and there is a unique
solution $\theta_2=\theta(\zeta_2)\in(0,\pi)$ precisely when
$-\zeta_c<\zeta_2<1+\tau$. The remaining condition $\tau_c\zeta_1\leq\alpha$
becomes
$$
\tau_c\zeta_1\leq m_\tau(\theta(\zeta_2))-d_\tau(\theta(\zeta_2)).
$$

\item Suppose that $\alpha<\tau_c\zeta_1<\beta\leq\tau_c\zeta_2$.
By \eqref{def:qz12}, $Q_{-\zeta_2,-\zeta_1}^{(\tau)}(x) =Q_{\zeta_1,\zeta_2}^{(\tau)}(-x)$. Since reflection preserves the logarithmic energy, uniqueness of the minimizer gives
$$
\nu_{-\zeta_2,-\zeta_1}
=\underset{\mu\in\mathcal M_1(\R)}{\argmin}\,
I_{Q_{-\zeta_2,-\zeta_1}^{(\tau)},\R}(\mu)
=(x\mapsto-x)_\#\nu_{\zeta_1,\zeta_2}.
$$
Thus $\supp\nu_{-\zeta_2,-\zeta_1}=[-\beta,-\alpha]$ and $-\tau_c\zeta_2\leq-\beta<-\tau_c\zeta_1<-\alpha$.
Applying Case~4 to $(-\zeta_2,-\zeta_1)$, we obtain
$$
(m,d,\theta_1,\theta_2)
=\bigl(-m_\tau(\theta(-\zeta_1)),d_\tau(\theta(-\zeta_1)),
\pi-\theta(-\zeta_1),0\bigr)
$$
for
$$
-(1+\tau)<\zeta_1<\zeta_c,\qquad
\tau_c\zeta_2\geq
d_\tau(\theta(-\zeta_1))-m_\tau(\theta(-\zeta_1)).
$$

\item In the remaining case,
$\alpha<\tau_c\zeta_1<\tau_c\zeta_2<\beta$.
Hence \eqref{eq:thetaj} gives $0<\theta_2<\theta_1<\pi$
and $\tau_c\zeta_j=m+d\cos\theta_j$ for $j=1,2$.\qedhere
\end{enumerate}
\end{proof}

\begin{figure}
\centering
\includegraphics[width=0.6\linewidth]{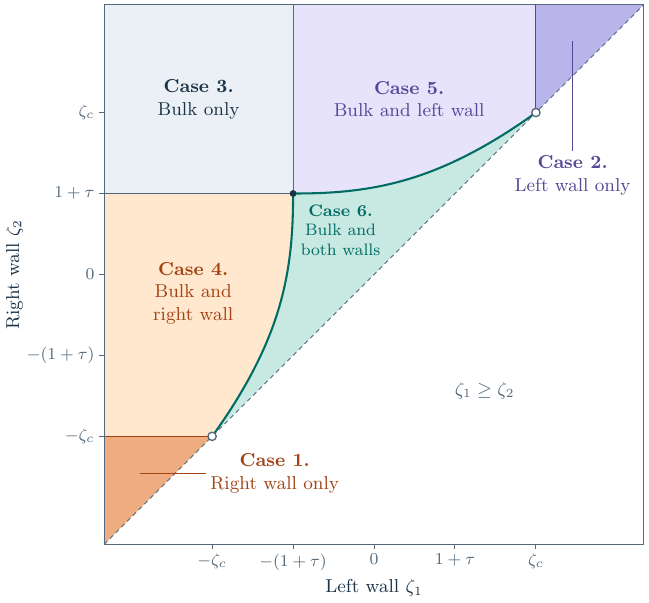}
\captionsetup{singlelinecheck=false}
\caption[Phase diagram of the equilibrium measure for $\tau=1/2$.]{% 
Phase diagram of $\mu_{\zeta_1,\zeta_2}$ for $\tau=1/2$ (see the proof of Lemma~\ref{le:qStr}).
In Case~6, both walls carry positive mass. The boundaries with Cases~4 and~5 are characterized by $\tau_c\zeta_1=\alpha$ and $\tau_c\zeta_2=\beta$, respectively. By Case~4, the former is given by
$$
(\zeta_1,\zeta_2)
=\frac1{\tau_c}
\bigl(m_\tau(\theta)-d_\tau(\theta),
      m_\tau(\theta)+d_\tau(\theta)\cos\theta\bigr),
\qquad 0<\theta<\pi.
$$
The latter follows by symmetry under $(\zeta_1,\zeta_2)\mapsto(-\zeta_2,-\zeta_1)$.}
\label{fig:phs}
\end{figure}

The six cases in Lemma~\ref{le:qStr} give rise to six different configurations of the support of the planar equilibrium measure $\mu_{\zeta_1,\zeta_2}$, as illustrated in Figure~\ref{fig:phs} for $\tau=1/2$. 
For $-\infty<\zeta_1<\zeta_2<\infty$, Corollary~\ref{co:crit}(i) shows that the rank of the Hessian of $\mathcal I_\tau$ equals the number of walls carrying positive mass. Thus
$$
\operatorname{rank}\bigl(\nabla^2\mathcal I_\tau(\zeta_1,\zeta_2)\bigr)
=\begin{cases}
0,&\text{Case 3},\\
1,&\text{Cases 1, 2, 4, 5},\\
2,&\text{Case 6}.
\end{cases}
$$

\section{The equilibrium measure in a strip}\label{sec:strp}
%In this section, we prove Theorem~\ref{le:sMu}. 

\subsection{Construction of the equilibrium measure}
We now construct a candidate for the planar equilibrium measure. Recall the bulk region $\Omega$ as in \eqref{eq:Ome} and the function $\si_j$ as in \eqref{eq:sWall}. Let $\rho_\Omega(w)=\mathbf1_\Omega(w)/(\pi(1-\tau^2))$ for $w\in\cz$ and 
$$
\mu_*(\dd z)
=\rho_\Omega(z)\,\dd^2z
+\sum_{j\in\{1,2\}, |\zeta_j|<\infty}
\delta_{\zeta_j}(\dd x)\sigma_j(y)\dd y,\qquad z=x+\ii y.
$$

\begin{lemma}\label{le:sPush}
The support of $\mu_*$ is compact and $\mu_*=T_\#\widetilde\mu$, where $\widetilde \mu$ and $T$ are given in \eqref{eq:Tuv}.
Moreover, $\Sigma(\mu_*)>-\infty$ and
$z\mapsto\int_{\mathbb C}\log|z-w|\,\mu_*(\dd w)$ is continuous on $\mathbb C$.
\end{lemma}

\begin{proof}
By definition of $\widetilde{\mu}$, for every bounded continuous $\varphi:\mathbb C\to\mathbb R$, we have
$$
\int_{\mathbb C}\varphi(z) (T_\#\widetilde\mu)(\dd z)
=\frac{\tau_c}{2\pi(1-\tau)}
\int_\alpha^\beta\int_{-H(u)}^{H(u)}
\varphi(T(u,v))\dd v\dd u,
$$
where $[\al,\bt]$ is the support of $\nu_{\zeta_1,\zeta_2}$.
We split the right-hand side integral domain into three parts, namely $u\leq\tau_c\zeta_1$, $\tau_c\zeta_1<u<\tau_c\zeta_2$, and $u\geq\tau_c\zeta_2$.
In the middle part, $\zeta_1<u/\tau_c<\zeta_2$ so that $T(u,v)=u/\tau_c+\ii v$. Since $H(u)=0$ for $u\notin(\al, \bt)$, we have
\begin{align*}
&\frac{\tau_c}{2\pi(1-\tau)}
\int_{(\alpha,\beta)\cap(\tau_c\zeta_1,\tau_c\zeta_2)}
\int_{-H(u)}^{H(u)}
\varphi(u/\tau_c+\ii v)\dd v\dd u\\
={} & \frac{\tau_c^2}{2\pi(1-\tau)}
\int_\Omega\varphi(z)\,\dd^2z
=\frac1{\pi(1-\tau^2)}
\int_\Omega\varphi(z)\,\dd^2z.
\end{align*}
For the other two parts, observe that for each $j$ with $|\zeta_j|<\infty$, $T(u,v)=\zeta_j+\ii v$ on $I_j\times\R$. By Fubini's theorem and \eqref{eq:sWall},
\begin{align*}
\int_{I_j\times\R}\varphi(T(u,v))\,\widetilde\mu(\dd u\dd v)=\frac{\tau_c}{2\pi(1-\tau)}
\int_\R\varphi(\zeta_j+\ii y)|E_j(y)|\,\dd y
=\int_\R\varphi(\zeta_j+\ii y)\sigma_j(y)\,\dd y.
\end{align*}
Combining the above, we obtain
\begin{align*}
\int_{\mathbb C}\varphi \dd(T_\#\widetilde\mu)
=\frac1{\pi(1-\tau^2)}
\int_\Omega\varphi(z)\,\dd^2z
+\sum_{j: |\zeta_j|<\8} \int_{\mathbb R}
\varphi(\zeta_j+\ii y)\sigma_j(y)\dd y
=\int_{\mathbb C}\varphi \dd\mu_*.
\end{align*}
Therefore, $\mu_*=T_\#\widetilde\mu$. In particular,
\begin{align*}
\mu_*(\mathbb C)
=\frac{\tau_c}{2\pi(1-\tau)}
\int_\alpha^\beta\int_{-H(u)}^{H(u)}\dd v\dd u
=\frac{\tau_c}{\pi(1-\tau)}\int_\alpha^\beta H(u)\dd u
=\int_\alpha^\beta\nu_{\zeta_1,\zeta_2}(\dd u)=1.
\end{align*}

Since $H$ is bounded on $[\alpha,\beta]$ and $T$ is continuous, $\mu_*$ has compact support. By \eqref{eq:sWall}, we have
$$
0\leq\sigma_j(y)
\leq\frac{\tau_c|I_j|}{2\pi(1-\tau)}
\leq\frac{\tau_c(\beta-\alpha)}{2\pi(1-\tau)},\qquad y\in\mathbb R.
$$
For $0<\varepsilon<1$, using $|\zeta_j+\ii y-z|\geq|y-\Im z|$ on each finite wall, we get
\begin{align}\label{eq:sLog}
\sup_{z\in\mathbb C}
\int_{|z-w|<\varepsilon}|\log|z-w|| \mu_*(\dd w)
\leq{} & C\left(\int_0^\varepsilon r|\log r|\dd r
+\int_0^\varepsilon|\log r|\dd r\right)\\
\leq{} & C\varepsilon(1+|\log\varepsilon|). \notag
\end{align}
Using \eqref{eq:sLog} and compactness of $\supp\mu_*$, we obtain
$$
\iint_{\mathbb C^2}|\log|z-w|| \mu_*(\dd z)\mu_*(\dd w)<\infty,
$$
which implies $\Sigma(\mu_*)>-\infty$.

To prove continuity, let
$$
U(z)=\int_{\mathbb C}\log|z-w| \mu_*(\dd w),\qquad
U_\varepsilon(z)=\int_{\mathbb C}
\log\max\{|z-w|,\varepsilon\} \mu_*(\dd w).
$$
For fixed $\varepsilon>0$, the truncated integrand of $U_\eps(z)$ is continuous and bounded when $z$ is in a compact set and $w\in\supp\mu_*$.
The dominated convergence theorem implies that $U_\varepsilon$ is continuous.
Moreover, for $0<\varepsilon<1$,
\begin{align*}
0\leq U_\varepsilon(z)-U(z)
=\int_{|z-w|<\varepsilon}
\log\frac{\varepsilon}{|z-w|} \mu_*(\dd w)
\leq\int_{|z-w|<\varepsilon}|\log|z-w|| \mu_*(\dd w).
\end{align*}
By \eqref{eq:sLog}, as $\varepsilon\downarrow0$,
$$
\sup_{z\in\mathbb C}|U_\varepsilon(z)-U(z)| \to 0.
$$
Hence $U$ is continuous as a uniform limit of continuous functions.
\end{proof}

\subsection{The Stieltjes transform and the conformal map} Our goal is to verify \eqref{equcon} for $\mu_*$. First we compute its Stieltjes transform through a conformal map.
For $w\in\mathbb C\setminus[\alpha,\beta]$, define
\begin{equation}\label{eq:sMf}
M(w)=\int_\alpha^\beta
\frac{\nu_{\zeta_1,\zeta_2}(\dd u)}{u-w},\qquad
f(w)=\tau_c\left(w+\frac{1-\tau^2}{2}M(w)\right).
\end{equation}
Thus the Stieltjes transform $M$ and the map $f$ are holomorphic on
$\mathbb C\setminus[\alpha,\beta]$ and satisfy
\begin{equation}\label{eq:sConj}
M(\bar w)=\overline{M(w)},\qquad
f(\bar w)=\overline{f(w)},\qquad
w\in\mathbb C\setminus[\alpha,\beta].
\end{equation}
Let
\begin{equation}
\mathcal A=\{\alpha,\beta\}\cup
\{\tau_c\zeta_j:j\in\{1,2\},\
\alpha<\tau_c\zeta_j<\beta\}
\end{equation}
be the set of support endpoints and interior wall thresholds.
%The next lemma describes the boundary values of $M$ and its first two derivatives from the upper half-plane.
%By \eqref{eq:sConj}, the boundary values from below satisfy
%$$
%M_-(u):=\lim_{v\downarrow0}M(u-\ii v)
%=\lim_{v\downarrow0}\overline{M(u+\ii v)}
%=\overline{M_+(u)},\qquad u\in\mathbb R.
%$$
\begin{lemma}\label{le:sM}
The function
$$
M_+(w)=
\begin{cases}
M(w),&\Im w>0,\\
\displaystyle\lim_{v\downarrow0}M(w+\ii v),&w\in\mathbb R,
\end{cases}
$$
is bounded and continuous on $\{\Im w\geq0\}$.
Its boundary values satisfy
$$
M_+(u)=\begin{cases}
	-Q_{\zeta_1,\zeta_2}^{(\tau)\prime}(u)
+\ii\pi\eta_{\zeta_1,\zeta_2}(u), & \alpha\leq u\leq\beta,\\
M(u), & u\in\mathbb R\setminus[\alpha,\beta].
\end{cases}
$$
Moreover, $M_+$ is twice continuously differentiable on
$\mathbb R\setminus \mathcal A$, and for $k=1,2$,
\begin{equation}\label{eq:MDer}
\lim_{v\downarrow0}M^{(k)}(u+\ii v)
=\frac{\dd^k M_+(u)}{\dd u^k}=:M_+^{(k)}(u).
\end{equation}
The convergence is uniform on every compact interval in $\mathbb R\setminus \mathcal A$.
\end{lemma}
\begin{proof}
We first show that 
\begin{equation}\label{eq:Mbdy}
M_+(u_0):=\lim_{\substack{(u,v)\to(u_0,0)\\v>0}}M(u+\ii v)
=\pv\int_\alpha^\beta
\frac{\nu_{\zeta_1,\zeta_2}(\dd r)}{r-u_0}
+\ii\pi\eta_{\zeta_1,\zeta_2}(u_0),\qquad u_0\in\mathbb R.
\end{equation}
For $v>0$, letting $r=u+s$, we have
\begin{align}\label{eq:Mpart}
M(u+\ii v)
&=\int_{|s|<1}
\frac{\eta_{\zeta_1,\zeta_2}(u+s)-\eta_{\zeta_1,\zeta_2}(u)}{s-\ii v}\dd s
+2\ii\eta_{\zeta_1,\zeta_2}(u)\arctan(1/v)+\int_{|s|\geq1}
\frac{\eta_{\zeta_1,\zeta_2}(u+s)}{s-\ii v}\dd s,
\end{align}
where we used $\int_{-1}^1(s-\ii v)^{-1}\dd s=2\ii\arctan(1/v)$.
By Lemma~\ref{le:qStr}, the first integrand satisfies
\begin{equation}\label{eq:MHld}
\left|\frac{\eta_{\zeta_1,\zeta_2}(u+s)-\eta_{\zeta_1,\zeta_2}(u)}{s-\ii v}\right|
\leq \frac{C|s|^{1/2}}{\sqrt{s^2+v^2}}
\leq C|s|^{-1/2},\qquad 0<|s|<1.
\end{equation}
For the last integral in \eqref{eq:Mpart}, fix $u_0\in\mathbb R$ and suppose that $|u-u_0|\leq1$.
Since $|s-\ii v|\geq|s|\geq1$ and $\nu_{\zeta_1,\zeta_2}$ is supported on
$[\alpha,\beta]$, we have
$$
\left|\frac{\eta_{\zeta_1,\zeta_2}(u+s)}{s-\ii v}\right|
\leq\|\eta_{\zeta_1,\zeta_2}\|_\infty
\mathbf1_{[\alpha-u_0-1,\beta-u_0+1]}(s),\qquad |s|\geq1.
$$
By \eqref{eq:MHld} and the preceding bound, we apply the dominated convergence theorem to \eqref{eq:Mpart} and obtain
\begin{align*}
&\lim_{\substack{(u,v)\to(u_0,0)\\v>0}}M(u+\ii v)
-\ii\pi\eta_{\zeta_1,\zeta_2}(u_0)\\
={}&\int_{|s|<1}
\frac{\eta_{\zeta_1,\zeta_2}(u_0+s)-\eta_{\zeta_1,\zeta_2}(u_0)}{s}\,\dd s
+\int_{|s|\geq1}\frac{\eta_{\zeta_1,\zeta_2}(u_0+s)}{s}\,\dd s
= \pv\int_\alpha^\beta\frac{\nu_{\zeta_1,\zeta_2}(\dd r)}{r-u_0},
\end{align*}
where the last equality uses $\pv\int_{-1}^1\dd s/s=0$.
The same bounds give continuity of $M_+$ on $\R$.

We next show that $M_+$ is bounded. Let $u\in\mathbb R$ and $v>0$.
Applying the triangle inequality to \eqref{eq:Mpart} and using
\eqref{eq:MHld}, we obtain
\begin{align*}
&|M(u+\ii v)|
\leq \int_{|s|<1}
\left|\frac{\eta_{\zeta_1,\zeta_2}(u+s)-\eta_{\zeta_1,\zeta_2}(u)}
{s-\ii v}\right|\dd s
+2\eta_{\zeta_1,\zeta_2}(u)\arctan(1/v)
+\int_{|s|\geq1}\frac{\eta_{\zeta_1,\zeta_2}(u+s)}{|s-\ii v|}\dd s\\ 
\leq{} & C\int_{-1}^1|s|^{-1/2}\dd s
+\pi\|\eta_{\zeta_1,\zeta_2}\|_\infty
+\int_{|s|\geq1}\eta_{\zeta_1,\zeta_2}(u+s)\dd s\\ 
\leq{} & 4C+\pi\|\eta_{\zeta_1,\zeta_2}\|_\infty
+\int_{\mathbb R}\eta_{\zeta_1,\zeta_2}(r)\dd r
=4C+\pi\|\eta_{\zeta_1,\zeta_2}\|_\infty+1.
\end{align*}
Hence
$$
\sup_{\Im w\geq0}|M_+(w)|
=\sup_{\Im w>0}|M(w)|
\leq4C+\pi\|\eta_{\zeta_1,\zeta_2}\|_\infty+1<\infty.
$$

We now determine $\Re M_+(u)$ on $[\alpha,\beta]$.
For fixed $v>0$, the bound $|u+\ii v-r|\geq v$ permits differentiation
under the integral sign. By \eqref{eq:sMf},
$$
\frac{\partial}{\partial u}\int_\alpha^\beta
\log|u+\ii v-r|\,\nu_{\zeta_1,\zeta_2}(\dd r)
=\int_\alpha^\beta\frac{u-r}{(u-r)^2+v^2}\,\nu_{\zeta_1,\zeta_2}(\dd r)
=-\Re M(u+\ii v).
$$
For $\alpha\leq x<y\leq\beta$, integrating over $u\in[x,y]$ gives
$$
\int_\alpha^\beta\log\frac{|y+\ii v-r|}{|x+\ii v-r|}
\,\nu_{\zeta_1,\zeta_2}(\dd r)
=-\int_x^y\Re M(u+\ii v)\dd u.
$$
For $t=x,y$ and $0<v\leq1$, we have
$$
\bigl|\log|t+\ii v-r|\bigr|
\leq\bigl|\log|t-r|\bigr|+\log(1+\beta-\alpha),
\qquad r\in[\alpha,\beta]\setminus\{t\},
$$
and $$\int_\alpha^\beta\bigl|\log|t-r|\bigr|\,\nu_{\zeta_1,\zeta_2}(\dd r)
\leq \|\eta_{\zeta_1,\zeta_2}\|_\infty
\int_\alpha^\beta\bigl|\log|t-r|\bigr|\dd r<\infty.$$
By dominated convergence theorem, we have
$$
\lim_{v\downarrow0}\int_\alpha^\beta\log|t+\ii v-r|\,\nu_{\zeta_1,\zeta_2}(\dd r)
=\int_\alpha^\beta\log|t-r|\,\nu_{\zeta_1,\zeta_2}(\dd r),\qquad t\in\{x,y\}.
$$
Therefore, the uniform continuity of $M_+$ on $[x,y]+\ii[0,1]$ yields
$$
\lim_{v\downarrow0}\sup_{x\leq u\leq y}|M(u+\ii v)-M_+(u)|=0.
$$
Since $x,y\in\supp\nu_{\zeta_1,\zeta_2}$, from \eqref{eq:vLog} we deduce
$$
Q_{\zeta_1,\zeta_2}^{(\tau)}(y)-Q_{\zeta_1,\zeta_2}^{(\tau)}(x)
=\int_\alpha^\beta\log\frac{|y-r|}{|x-r|}\,\nu_{\zeta_1,\zeta_2}(\dd r)
=-\int_x^y\Re M_+(u)\dd u,
$$ 
yielding that $\Re M_+(y)=-Q_{\zeta_1,\zeta_2}^{(\tau)\prime}(y)$ for $\alpha<y<\beta$ by differentiation.
Together with continuity and \eqref{eq:Mbdy}, we have
$$
M_+(u)=-Q_{\zeta_1,\zeta_2}^{(\tau)\prime}(u)
+\ii\pi\eta_{\zeta_1,\zeta_2}(u),\qquad \alpha\leq u\leq\beta.
$$
For $u\in\mathbb R\setminus[\alpha,\beta]$, using \eqref{eq:sConj} and continuity again, we find $M_+(u)=M(u)\in\mathbb R$.

We next prove \eqref{eq:MDer}. Fix $k\in\{1,2\}$ and let $J\subset\mathbb R\setminus \mathcal A$ be a compact interval. If $J\cap[\alpha,\beta]=\varnothing$, then $M$ is holomorphic in a neighborhood of $J$ and thus $M_+=M$ on $J$. Consequently, 
$$
\lim_{v\downarrow0}\sup_{u\in J}|M^{(k)}(u+\ii v)-M_+^{(k)}(u)|
=\lim_{v\downarrow0}\sup_{u\in J}|M^{(k)}(u+\ii v)-M^{(k)}(u)|=0.
$$
Otherwise, since $J$ is an interval and $\alpha,\beta\in\mathcal A$, we may choose $a<b$ such that
$$
J\subset(a,b)\subset[a,b]\subset(\alpha,\beta)\setminus\mathcal A.
$$
By \eqref{eq:qden}, $\eta_{\zeta_1,\zeta_2}\in C^\infty([a,b])$.
For $\Im w>0$, differentiating \eqref{eq:sMf} under the
integral sign and integrating by parts $k$ times on $[a,b]$, we obtain
\begin{align*}
M^{(k)}(w)
={}&k!\int_\alpha^\beta\frac{\eta_{\zeta_1,\zeta_2}(r)}{(r-w)^{k+1}}\dd r\\ 
={}&\int_a^b\frac{\eta_{\zeta_1,\zeta_2}^{(k)}(r)}{r-w}\dd r
-\left[\sum_{\ell=0}^{k-1}
\frac{\ell!\,\eta_{\zeta_1,\zeta_2}^{(k-1-\ell)}(r)}{(r-w)^{\ell+1}}\right]_a^b
+k!\int_{[\alpha,\beta]\setminus[a,b]}
\frac{\eta_{\zeta_1,\zeta_2}(r)}{(r-w)^{k+1}}\dd r.
\end{align*}
Since $\dist(J,\R\setminus(a,b))>0$, the  last two terms are continuous in $w$ near  $J$.
Hence, at $w=u+\ii v$, they converge uniformly in $u\in J$ as $v\downarrow0$.
For $u\in J$,
$$
\int_a^b\frac{\eta_{\zeta_1,\zeta_2}^{(k)}(r)}{r-u-\ii v}\dd r
= \int_a^b
\frac{\eta_{\zeta_1,\zeta_2}^{(k)}(r)-\eta_{\zeta_1,\zeta_2}^{(k)}(u)}{r-u-\ii v}\dd r
+\eta_{\zeta_1,\zeta_2}^{(k)}(u)\int_a^b\frac{\dd r}{r-u-\ii v}.
$$
Since $\eta_{\zeta_1,\zeta_2}^{(k)}$ is Lipschitz on $[a,b]$, for $0<v<1$ we have
\begin{align*}
&\left|\int_a^b[\eta_{\zeta_1,\zeta_2}^{(k)}(r)-\eta_{\zeta_1,\zeta_2}^{(k)}(u)]
\left(\frac1{r-u-\ii v}-\frac1{r-u}\right)\dd r\right|\\
\leq{} & Cv\int_a^b\frac{\dd r}{\sqrt{(r-u)^2+v^2}}
\leq C'v\log(1+1/v) \to 0
\end{align*}
uniformly for $u\in J$ as $v\downarrow0$.
Moreover, as $v\downarrow0$, we obtain
$$
\int_a^b\frac{\dd r}{r-u-\ii v}
=\frac12\log\frac{(b-u)^2+v^2}{(u-a)^2+v^2}
+\ii\left(\arctan\frac{b-u}{v}+\arctan\frac{u-a}{v}\right)
\to\log\frac{b-u}{u-a}+\ii\pi,
$$
uniformly on $J$, since $\inf_{u\in J}\min\{u-a,b-u\}>0$.
Thus, for $k=1,2$, there exists a continuous function $D_k$ on $J$ such that
$$
\lim_{v\downarrow0}\sup_{u\in J}|M^{(k)}(u+\ii v)-D_k(u)|=0.
$$
For $x<y$ in $J$, by \eqref{eq:Mbdy},
\begin{align*}
M_+(y)-M_+(x)
={}&\lim_{v\downarrow0}\int_x^y M'(u+\ii v)\dd u
=\int_x^y D_1(u)\dd u,\\
D_1(y)-D_1(x)
={}&\lim_{v\downarrow0}\int_x^y M''(u+\ii v)\dd u
=\int_x^y D_2(u)\dd u.
\end{align*}
Hence $M_+'=D_1$ and $M_+''=D_2$ on $J^\circ$.
Replacing $J$ by a slightly larger compact interval in $(a,b)$, we obtain
\eqref{eq:MDer} uniformly on $J$.
\end{proof}

For $|\zeta_j|<\infty$, let
\begin{align}\label{eq:Lj}
 L_j=\{\zeta_j+\ii y:y\in\supp\sigma_j\}
=\overline{\{\zeta_j+\ii y:E_j(y)\neq\varnothing\}}.   
\end{align}
Indeed, a nonempty $E_j(y)$ has positive length by continuity of $H$ and $H(\alpha)=H(\beta)=0$. Thus $\sigma_j(y)>0$ precisely when $E_j(y)\neq\varnothing$ by \eqref{eq:sWall}.
For $|\zeta_j|=\infty$, let $L_j=\varnothing$.

\begin{lemma}\label{le:sMap}
The following properties of $f$ hold.
\begin{enumerate}[label=\textup{(\roman*)}]
\item The map $f$ has continuous boundary values 
\begin{align*}
f_+(u):=\lim_{v\downarrow0}f(u+\ii v),\quad
f_-(u):=\lim_{v\downarrow0}f(u-\ii v)
=\overline{f_+(u)},\qquad u\in\mathbb R.
\end{align*}
In particular,
\begin{align}\label{eq:sMap}
	f_\pm(u)=\begin{cases}
		\max\{\zeta_1,\min\{u/\tau_c,\zeta_2\}\}\pm\ii H(u), & u\in [\alpha,\beta] ,\\
		f(u) \in \R ,& u\in\mathbb R\setminus[\alpha,\beta].
	\end{cases}
\end{align}
Moreover, as $|w|\to\infty$,
\begin{equation}\label{eq:sAsy}
f(w)=\tau_c w+O(|w|^{-1}),\qquad
f'(w)=\tau_c+O(|w|^{-2}).
\end{equation}
\item The boundary maps $f_\pm$ are twice continuously differentiable on $\mathbb R\setminus \mathcal A$, and for $k=1,2$,
\begin{equation}\label{eq:sBDer}
\lim_{v\downarrow0}f^{(k)}(u\pm\ii v)=f_\pm^{(k)}(u).
\end{equation}
The convergence is uniform on every compact interval in $\mathbb R\setminus \mathcal A$.
Moreover, $f_\pm$ are absolutely continuous on every compact interval
$[a,b]\subset\mathbb R$. 
\item For each wall interval $I_j$ with $|I_j|>0$, the function $H$
is strictly concave on $I_j^\circ$ and has a unique maximizer
$u_j^*\in I_j^\circ$. The set $E_j(y)$ is an interval or empty.
\item The map
\begin{equation}\label{eq:sImg}
f:\{\Im w>0\} \to 
\{\Im z>0\}\setminus
\bigl(\overline\Omega\cup L_1\cup L_2\bigr)
\end{equation}
is injective, surjective, and holomorphic, with $f'(w)\neq0$
for every $\Im w>0$; hence it is a conformal bijection.
\end{enumerate}
\end{lemma}

\begin{proof}

(i) By Lemma \ref{le:sM} and \eqref{eq:sMf}, $f$ has continuous
upper boundary values satisfying
$$f_+(u)=
\tau_c\left(u+\frac{1-\tau^2}{2}M_+(u)\right), \qquad u \in \R.
$$
By $\tau_c^2=2/(1+\tau)$, we rewrite 
\eqref{eq:qDer} as
\begin{equation}\label{eq:qMax}
Q_{\zeta_1,\zeta_2}^{(\tau)\prime}(x)
=\frac{2}{1-\tau^2}
\left[x-\frac1{\tau_c}
\max\left\{\zeta_1,\min\left\{\frac{x}{\tau_c},\zeta_2\right\}\right\}\right],
\qquad x\in\mathbb R.
\end{equation}
Combining \eqref{eq:qMax} with the boundary formula in Lemma \ref{le:sM},
we obtain, for $\alpha<u<\beta$,
\begin{align*}
\Re f_+(u)
={} & \tau_c\left(u-\frac{1-\tau^2}{2}
Q_{\zeta_1,\zeta_2}^{(\tau)\prime}(u)\right)
=\max\{\zeta_1,\min\{u/\tau_c,\zeta_2\}\},\\
\Im f_+(u)
={} & \frac{\pi\tau_c(1-\tau^2)}2
\eta_{\zeta_1,\zeta_2}(u)
=\frac{\pi(1-\tau)}{\tau_c}\eta_{\zeta_1,\zeta_2}(u)
=H(u).
\end{align*}
By continuity, these identities also hold at $\alpha$ and $\beta$. Together with \eqref{eq:sConj}, this proves
\eqref{eq:sMap} on $[\alpha,\beta]$. On $\R\setminus[\alpha,\beta]$, \eqref{eq:sMap} follows from \eqref{eq:sMf}.
Since $\nu_{\zeta_1,\zeta_2}$ has compact support, \eqref{eq:sMf} gives
$$
M(w)=O(|w|^{-1}),\qquad
M'(w)=\int_\alpha^\beta
\frac{\nu_{\zeta_1,\zeta_2}(\dd u)}{(u-w)^2}
=O(|w|^{-2}).
$$
This proves \eqref{eq:sAsy}.

(ii) By Lemma~\ref{le:sM} and $f_+(u)=\tau_cu+\frac{1-\tau}{\tau_c}M_+(u)$, we have
$f_+\in C^2(\mathbb R\setminus \mathcal A)$ and, for $k=1,2$ and compact
$J\subset\mathbb R\setminus \mathcal A$,
$$
\sup_{u\in J}|f^{(k)}(u+\ii v)-f_+^{(k)}(u)|
=\frac{1-\tau}{\tau_c}\sup_{u\in J}|M^{(k)}(u+\ii v)-M_+^{(k)}(u)|
\to0,\qquad v\downarrow0.
$$
To prove local absolute continuity, it suffices to consider $[a,b]$ with $a<\alpha<\beta<b$. Differentiating \eqref{eq:etaFg} and using \eqref{eq:sMap}
and \eqref{eq:sH}, we obtain, for
$u\in(\alpha,\beta)\setminus\mathcal A$,
$$
|f_+'(u)|\leq\frac1{\tau_c}+|H'(u)|
\leq C\left(
1+\frac1{\sqrt{(u-\alpha)(\beta-u)}}
+\sum_{\substack{j=1,2\\0<\theta_j<\pi}}
\bigl|\log|u-\tau_c\zeta_j|\bigr|
\right).
$$
Hence $f_+'\in L^1((\alpha,\beta))$.
Differentiating
\eqref{eq:sMf}, we have
\begin{equation}\label{eq:fext}
f_+'(u)=f'(u)=\tau_c+\frac{1-\tau}{\tau_c}
\int_\alpha^\beta\frac{\nu_{\zeta_1,\zeta_2}(\dd s)}{(s-u)^2}>0, \qquad u\in\mathbb R\setminus[\alpha,\beta].
\end{equation}
We integrate \eqref{eq:fext} over $[a,\alpha-\varepsilon]$ and
$[\beta+\varepsilon,b]$ and let $\varepsilon\downarrow0$.
Monotone convergence and continuity of $f_+$ give
$$
\int_a^\alpha |f_+'(u)|\dd u+\int_\beta^b |f_+'(u)|\dd u
=f_+(\alpha)-f_+(a)+f_+(b)-f_+(\beta)<\infty.
$$
Thus $f_+'\in L^1([a,b])$. Let $a\leq c<d\leq b$ with $(c,d)\cap \mathcal A=\varnothing$. Since $f_+\in C([c,d])\cap C^1((c,d))$, by dominated convergence,
$$
f_+(d)-f_+(c)
=\lim_{\varepsilon\downarrow0}\int_{c+\varepsilon}^{d-\varepsilon}f_+'(u)\dd u
=\int_c^d f_+'(u)\dd u.
$$
Summing over the components of $[a,t]\setminus \mathcal A$, we find
$$
f_+(t)=f_+(a)+\int_a^t f_+'(u)\dd u,\qquad t\in[a,b].
$$
Hence $f_+$ is absolutely continuous on $[a,b]$. The assertions for
$f_-=\overline{f_+}$ follow from \eqref{eq:sConj}.

(iii) We first write $\Re f'$ as the Poisson integral of
$(\Re f_+)'$. By \eqref{eq:sMap},
\begin{equation}\label{eq:sSlp}
(\Re f_+)'(u)=
\begin{cases}
f'(u),&u\notin[\alpha,\beta],\\
\tau_c^{-1},&u\in(\alpha,\beta)\setminus(I_1\cup I_2),\\
0,&u\in I_1^\circ\cup I_2^\circ.
\end{cases}
\end{equation}
By \eqref{eq:sAsy}, $(\Re f_+)'(u)-\tau_c=O(|u|^{-2})$ as $|u|\to\infty$.
Hence, for sufficiently large $R>0$, part (ii) gives
$$
\int_{\mathbb R}|(\Re f_+)'(u)-\tau_c|\dd u
\leq\int_{-R}^R|f_+'(u)|\dd u
+2R\tau_c+C\int_{|u|>R}\frac{\dd u}{u^2}
<\infty.
$$
By Lemma~\ref{le:sM}, the function
$$
\Re f(w)-\tau_c\Re w
=\frac{\tau_c(1-\tau^2)}2\Re M(w)
$$
is bounded and harmonic in the upper half-plane, with boundary values
$\Re f_+(r)-\tau_c r$. The Poisson representation \cite{ABR01}*{Theorem~7.5} gives
$$
\Re f(u+\ii v)-\tau_c u
=\frac1\pi\int_{\mathbb R}
\frac{v [\Re f_+(r)-\tau_c r]}{(u-r)^2+v^2}\dd r,
\qquad v>0.
$$
For fixed $v>0$ and $u_0\in\mathbb R$, we have
$$
\sup_{|u-u_0|\leq1}
\left|\frac{\partial}{\partial u}
\frac{v}{(u-r)^2+v^2}\right|
\leq\frac{C_v}{1+(r-u_0)^2},
\qquad r\in\mathbb R.
$$
This bound and the boundedness of $\Re f_+(r)-\tau_c r$ allow us to differentiate under the integral sign by 
dominated convergence. Thus
\begin{align*}
& \Re f'(u+\ii v)-\tau_c
= \frac1\pi\int_{\mathbb R}
\frac{\partial}{\partial u}\left(\frac{v}{(u-r)^2+v^2}\right)
[\Re f_+(r)-\tau_c r]\dd r\\
={} & -\frac1\pi\int_{\mathbb R}
\frac{\partial}{\partial r}\left(\frac{v}{(u-r)^2+v^2}\right)
[\Re f_+(r)-\tau_c r]\dd r
= \frac1\pi\int_{\mathbb R}
\frac{v [(\Re f_+)'(r)-\tau_c]}{(u-r)^2+v^2}\dd r,
\end{align*}
where in the last step we used the absolute continuity of $\Re f_+$ from part (ii) to integrate by parts
on $[-R,R]$ and then let $R\to\infty$.
Since the Poisson kernel has integral one, \eqref{eq:sSlp} and
\eqref{eq:fext} yield, for $v>0$,
\begin{equation}\label{eq:sDer}
\Re f'(u+\ii v)
=\frac1\pi\int_{\mathbb R}\frac{v(\Re f_+)'(r)}{(u-r)^2+v^2}\dd r
\geq\frac{\tau_c}{\pi}\int_{\mathbb R\setminus[\alpha,\beta]}
\frac{v}{(u-r)^2+v^2}\dd r>0.
\end{equation}

Fix $I_j=[a,b]$ with $a<b$.  By \eqref{eq:sMap}, $f_+=\zeta_j+\ii H$ on $(a,b)$.  Since $\Re f_+'(u)=0$,
the Cauchy--Riemann equations and \eqref{eq:sBDer} give
$$
\lim_{v\downarrow0}\frac{\Re f'(u+\ii v)}v
=-\lim_{v\downarrow0}\frac1v\int_0^v\Im f''(u+\ii t)\dd t
=-\Im f_+''(u)=-H''(u).
$$
Since $(\Re f_+)'\geq0$ a.e. by \eqref{eq:sSlp}, we can divide
\eqref{eq:sDer} by $v$ and apply monotone convergence as $v\downarrow0$
to obtain
$$
-H''(u)=\frac1\pi\int_{\mathbb R}\frac{(\Re f_+)'(r)}{(u-r)^2}\dd r.
$$
Since $I_1,I_2$ are disjoint and compact, there exists $\delta>0$ such that
$U_\delta:=(a-\delta,a)\cup(b,b+\delta)$ satisfies
$U_\delta\cap(I_1\cup I_2)=\varnothing$. By \eqref{eq:sSlp},
\eqref{eq:fext} and $\tau_c>1$, $(\Re f_+)'\geq\tau_c^{-1}$ a.e.\ on
$U_\delta$. Hence
\begin{align*}
-H''(u)
\geq{}&\frac1{\pi\tau_c}\int_{U_\delta}\frac{\dd r}{(u-r)^2}
=\frac{\delta}{\pi\tau_c}
\left(\frac1{(u-a)(u-a+\delta)}+\frac1{(b-u)(b-u+\delta)}\right)\\ 
\geq{}&\frac{\delta}{\pi\tau_c(b-a+\delta)}
\left(\frac1{u-a}+\frac1{b-u}\right)>0.
\end{align*}
Integrating the last inequality from a fixed point in $(a,b)$, we find
$$
\lim_{u\downarrow a}H'(u)=+\infty,\qquad
\lim_{u\uparrow b}H'(u)=-\infty.
$$
Hence $H$ has a unique maximizer $u_j^*\in(a,b)$, and $E_j(y)$ is an interval whenever $E_j(y)\neq\varnothing$.

(iv) Let $w=u+\ii v$ with $v>0$. By \eqref{eq:sMf}, we have
$$
\Im f(w)=\tau_c v\left(1+\frac{1-\tau^2}{2}
\int_\alpha^\beta\frac{\nu_{\zeta_1,\zeta_2}(\dd r)}
{(u-r)^2+v^2}\right)\geq\tau_c v>0.
$$
For distinct $w_1,w_2$ in the upper half-plane, we have
\begin{align*}
\Re\frac{f(w_2)-f(w_1)}{w_2-w_1}
&=\Re\left[\frac{1}{w_2-w_1}\int_0^1
  \frac{\dd}{\dd s}f\bigl((1-s)w_1+sw_2\bigr)\,\dd s\right]\\*
&=\Re\int_0^1 f'\bigl((1-s)w_1+sw_2\bigr)\,\dd s
=\int_0^1\Re f'\bigl((1-s)w_1+sw_2\bigr)\,\dd s>0,
\end{align*}
where the inequality follows from \eqref{eq:sDer}.
Thus $f$ is injective and $f'\neq0$ in the upper half-plane.

To prove \eqref{eq:sImg}, suppose first that $\Omega\neq\varnothing$.
For each $v>0$, \eqref{eq:sDer} and \eqref{eq:sAsy} give
$$
\partial_u\Re f(u+\ii v)=\Re f'(u+\ii v)>0,\qquad
\lim_{u\to\pm\infty}\Re f(u+\ii v)=\pm\infty.
$$
Fix $x\in\R$. Then $\Re f(u+\ii v)=x$ has a unique solution $u=u(x,v)$.
By \eqref{eq:sMf} and Lemma~\ref{le:sM},
$$
\sup_{v>0}\left|u(x,v)-\frac{x}{\tau_c}\right|
\leq\frac{1-\tau^2}{2}\sup_{\Im w>0}|M(w)|<\infty.
$$
Thus $u(x,v)$ is bounded as $v\downarrow0$. By continuity, every limit point $u$ satisfies $\Re f_+(u)=x$.

For $x\notin\{\zeta_j:|I_j|>0\}$, \eqref{eq:sMap} and \eqref{eq:fext}
give a unique solution $u$, so $u(x,v)\to u$. Here $u\in(\alpha,\beta)$
if and only if $\zeta_1<x<\zeta_2$ and $\alpha<\tau_c x<\beta$,
in which case $u=\tau_c x$. Thus
$$
\lim_{v\downarrow0}\Im f(u(x,v)+\ii v)
=\Im f_+(u)=\mathbf1_{(\zeta_1,\zeta_2)}(x)H(\tau_c x).
$$
If $x=\zeta_j$ and $|I_j|>0$, then
$\{u\in\R:\Re f_+(u)=\zeta_j\}=I_j$.
Fix $u\in I_j^\circ$.
By the Cauchy--Riemann equations and
\eqref{eq:sBDer}, as $v\downarrow0$,
$$
\Re f(u+\ii v)
=\zeta_j-\int_0^v\Im f'(u+\ii t)\dd t
=\zeta_j-vH'(u)+o(v).
$$
For every sufficiently small $\varepsilon>0$, part (iii) gives
$H'(u_j^*-\varepsilon)>0$ and $H'(u_j^*+\varepsilon)<0$.
Thus, for all sufficiently small $v>0$,
$$
\Re f(u_j^*-\varepsilon+\ii v)<\zeta_j
<\Re f(u_j^*+\varepsilon+\ii v).
$$
Strict monotonicity in $u$ implies
$$
u_j^*-\varepsilon<u(\zeta_j,v)<u_j^*+\varepsilon.
$$
Thus $u(\zeta_j,v)\to u_j^*$ and
$\Im f(u(\zeta_j,v)+\ii v)\to H(u_j^*)$ as $v\downarrow0$.
By \eqref{eq:sWall}, $\sigma_j(y)>0$ if and only if $|y|<H(u_j^*)$, hence $L_j=\{\zeta_j+\ii y:|y|\leq H(u_j^*)\}$.

For fixed $x$, the implicit function theorem and the
Cauchy--Riemann equations give
$$
\frac{\dd}{\dd v}\Im f(u(x,v)+\ii v)
=\frac{|f'(u(x,v)+\ii v)|^2}{\Re f'(u(x,v)+\ii v)}>0.
$$
Since $\Im f(u(x,v)+\ii v)\geq\tau_c v$, we have
$$
\{\Im f(u(x,v)+\ii v):v>0\}
=\Bigl(\lim_{v\downarrow0}\Im f(u(x,v)+\ii v),\infty\Bigr).
$$
This proves \eqref{eq:sImg} when $\Omega\neq\varnothing$.

Suppose next that $\Omega=\varnothing$. Since $H>0$ on $(\alpha,\beta)$,
we have $(\alpha,\beta)\cap(\tau_c\zeta_1,\tau_c\zeta_2)=\varnothing$.
Thus either $\beta\leq\tau_c\zeta_1$ or $\tau_c\zeta_2\leq\alpha$.
In either case $I_j=[\alpha,\beta]$ for one finite wall $\zeta_j$
and $I_k=\varnothing$ for $k\neq j$. 
By \eqref{eq:qmom} and \eqref{eq:qden},
$$
m=\frac{\zeta_j}{\tau_c},\qquad d=\sqrt{1-\tau^2},\qquad
\eta_{\zeta_1,\zeta_2}(u)=\frac{2}{\pi d^2}\sqrt{d^2-(u-m)^2},
\qquad \alpha<u<\beta.
$$
It follows from \eqref{eq:sH} that
$$
H(u)=\tau_c\sqrt{d^2-(u-m)^2},\qquad
u_j^*=m,\qquad H(m)=\tau_cd=\sqrt{2(1-\tau)}.
$$
Thus $L_j=\zeta_j+\ii[-\tau_c d,\tau_c d]$ and $L_k=\varnothing$.
By \eqref{eq:sMf} and the Stieltjes transform of the semicircle law,
\begin{equation}\label{eq:sSem}
M(w)=\frac2{d^2}\left(m-w+\sqrt{(w-m)^2-d^2}\right),\qquad
f(w)=\zeta_j+\tau_c\sqrt{(w-m)^2-d^2},
\end{equation}
where the square root is analytic on $\C\setminus[\alpha,\beta]$
and asymptotic to $w-m$ at infinity. Since $\Im f(w)>0$ for $\Im w>0$
and squaring maps the upper half-plane bijectively onto $\C\setminus[0,\infty)$,
\eqref{eq:sSem} gives, for $\Im z>0$,
$$
z\in f(\{\Im w>0\})
\quad\Longleftrightarrow\quad
(z-\zeta_j)^2+\tau_c^2d^2\notin[0,\infty)
\quad\Longleftrightarrow\quad z\notin L_j.
$$
This proves \eqref{eq:sImg} for $\Omega=\varnothing$, with inverse
\begin{equation}\label{eq:sSq}
f^{-1}(z)=m+\frac1{\tau_c}\sqrt{(z-\zeta_j)^2+\tau_c^2d^2},
\end{equation}
where the square root has positive imaginary part.
\end{proof}

\subsection{The Stieltjes transform of the candidate measure}
\begin{lemma}\label{le:sS}
The Stieltjes transform of $\mu_*$  is given by
\begin{equation}\label{eq:sC}
S(z):=\int_{\mathbb C}\frac{\mu_*(\dd w)}{w-z}
=\begin{cases}
\dfrac{\tau z-\bar z}{1-\tau^2},&z\in\Omega,\\
\dfrac{z-\tau_c f^{-1}(z)}{1-\tau},
&\Im z\geq0,\quad z\notin\supp\mu_*,
\end{cases}
\end{equation}
where $f^{-1}(x):=\lim_{z\to x,\,\Im z>0}f^{-1}(z)$ for $x\in\mathbb R\setminus\supp\mu_*$.
\end{lemma}

\begin{proof}
For $z\notin L_1\cup L_2$, by the definition of $\mu_*$,
\begin{align}\label{eq:sInt}
S(z)
=\frac1{\pi(1-\tau^2)}\int_\Omega\frac{\dd^2w}{w-z}
+\sum_{j\in\{1,2\}, |\zeta_j|<\infty}\int_{\mathbb R}\frac{\sigma_j(y)}{\zeta_j+\ii y-z}\dd y.
\end{align}
By construction, $\supp\mu_*=\overline\Omega\cup L_1\cup L_2$.
Fix $z$ with $\Im z>0$ and either $z\in\Omega$ or
$z\notin\supp\mu_*$. By \eqref{eq:sMap}, $z\notin f_\pm(\mathbb R)$. For $\Im w\neq0$ and $u\in\mathbb R\setminus \mathcal A$, let
\begin{equation}\label{eq:sK}
K_z(w)=\frac{(f(w)-\tau_cw)f'(w)}{f(w)-z},\qquad
K_{z,\pm}(u)=\frac{(f_\pm(u)-\tau_cu)f_\pm'(u)}{f_\pm(u)-z}.
\end{equation}
We first show that
\begin{equation}\label{eq:sPar}
S(z)=\frac{\tau z-\bar z}{1-\tau^2}\mathbf1_\Omega(z)
+\frac1{2\pi\ii(1-\tau)}
\left(\int_{\mathbb R}K_{z,+}(u)\dd u-\int_{\mathbb R}K_{z,-}(u)\dd u\right).
\end{equation}

We start with the integrability of $K_{z,\pm}$.
For any compact interval $J$, Lemma~\ref{le:sMap}(i)--(ii) gives
\begin{equation}\label{eq:sKLoc}
\int_J|K_{z,\pm}(u)|\dd u
\leq\sup_{u\in J}\left|\frac{f_\pm(u)-\tau_cu}{f_\pm(u)-z}\right|
\int_J|f_\pm'(u)|\dd u<\infty.
\end{equation}
By \eqref{eq:sAsy}, as $|w|\to\infty$,
\begin{equation}\label{eq:sFar}
K_z(w)=\frac{O(|w|^{-1})(\tau_c+O(|w|^{-2}))}{\tau_c w+O(1)}
=O(|w|^{-2}).
\end{equation}
Hence $K_{z,\pm}\in L^1(\mathbb R)$. By \eqref{eq:sMap}, $K_{z,+}=K_{z,-}$ on $\mathbb R\setminus[\alpha,\beta]$, so it suffices to integrate over $[\alpha,\beta]$ in \eqref{eq:sPar}.

We next compute the wall integrals in \eqref{eq:sInt}. Let $|I_j|>0$. By \eqref{eq:sWall} and Fubini's theorem,
$$
\int_{\mathbb R}\frac{\sigma_j(y)}{\zeta_j+\ii y-z}\dd y
=\frac{\tau_c}{2\pi(1-\tau)}\int_{I_j}\int_{-H(u)}^{H(u)}\frac{\dd y}{\zeta_j+\ii y-z}\dd u.
$$
By Lemma~\ref{le:sMap}(ii), $H=\Im f_+$ is absolutely continuous on $I_j$. Since $\dist(z,L_j)>0$ and $f_\pm=\zeta_j\pm\ii H$ on $I_j$, we have, for a.e.\ $u\in I_j$,
$$
\frac{\dd}{\dd u}\int_{-H(u)}^{H(u)}
\frac{\zeta_j+\ii y-\tau_cu}{\zeta_j+\ii y-z}\dd y
=\frac{K_{z,+}(u)-K_{z,-}(u)}{\ii}
-\tau_c\int_{-H(u)}^{H(u)}\frac{\dd y}{\zeta_j+\ii y-z}.
$$
The integral on the left is absolutely continuous in $u$. Integrating over $I_j$, we get

\begin{equation}\label{eq:sWInt}
\begin{aligned}
\int_{\mathbb R}\frac{\sigma_j(y)}{\zeta_j+\ii y-z}\dd y
={}&\frac1{2\pi\ii(1-\tau)}\int_{I_j}\bigl(K_{z,+}(u)-K_{z,-}(u)\bigr)\dd u\\
&-\frac1{2\pi(1-\tau)}\left[\int_{-H(u)}^{H(u)}\frac{\zeta_j+\ii y-\tau_cu}{\zeta_j+\ii y-z}\dd y\right]_{u=\inf I_j}^{u=\sup I_j}.
\end{aligned}
\end{equation}

If $\Omega=\varnothing$, then $I_j=[\alpha,\beta]$ for one $j$ and $\sigma_k\equiv0$ for $k\neq j$. Since $H(\alpha)=H(\beta)=0$, the last term in \eqref{eq:sWInt} vanishes, which proves \eqref{eq:sPar}.

Suppose next that $\Omega\neq\varnothing$. Let
$a=\max\{\alpha,\tau_c\zeta_1\}$ and  $b=\min\{\beta,\tau_c\zeta_2\}.$
Then $a<b$,
$$
\Omega=\{u/\tau_c+\ii v:a<u<b,\ |v|<H(u)\},\qquad
\partial\Omega=\Gamma_+\cup\Gamma_-\cup\Gamma_1\cup\Gamma_2,
$$
where
\begin{align*}
&\Gamma_\pm=f_\pm([a,b])
=\{u/\tau_c\pm\ii H(u):a\leq u\leq b\},\\
&\Gamma_1=\{a/\tau_c+\ii y:|y|\leq H(a)\},\qquad
\Gamma_2=\{b/\tau_c+\ii y:|y|\leq H(b)\}.
\end{align*}
By Lemma~\ref{le:qStr} and \eqref{eq:sH}, $H$ is continuous on $[a,b]$ and positive on $(a,b)$. Thus $\partial\Omega$ is a Jordan curve. Using Lemma~\ref{le:sMap}(ii) and $f_-=\overline{f_+}$, we get
$$
\operatorname{length}(\partial\Omega)
=2\int_a^b|f_+'(u)|\dd u+2H(a)+2H(b)<\infty.
$$
Let $\partial\Omega$ be positively oriented with $\Omega$ on the left. Since $\partial_{\bar w}(\tau w-\bar w)=-1$, applying Lemma~\ref{le:CPr} to $\tau w-\bar w$ if $z\in\Omega$, and Lemma~\ref{le:CGr} to $(\tau w-\bar w)/(w-z)$ if $z\notin\overline\Omega$,  we obtain
\begin{equation}\label{eq:sArea}
\frac1{\pi(1-\tau^2)}\int_\Omega\frac{\dd^2w}{w-z}
=\frac{\tau z-\bar z}{1-\tau^2}\mathbf1_\Omega(z)
-\frac1{2\pi\ii(1-\tau^2)}
\int_{\partial\Omega}\frac{\tau w-\bar w}{w-z}\dd w.
\end{equation}
For $w=u/\tau_c+\ii y$, we have
$$
\frac{\tau w-\bar w}{1-\tau^2}
=\frac{w}{1-\tau}-\frac{2\Re w}{1-\tau^2}
=\frac{w-\tau_cu}{1-\tau}.
$$
In the positive orientation, $u$ decreases from $b$ to $a$ on
$\Gamma_+$ and increases from $a$ to $b$ on $\Gamma_-$, while
$y$ decreases on $\Gamma_1$ and increases on $\Gamma_2$. Therefore,
\begin{align}\label{eq:sFour}
-\frac1{2\pi\ii(1-\tau^2)}
\int_{\partial\Omega}\frac{\tau w-\bar w}{w-z}\dd w
={}&\frac1{2\pi\ii(1-\tau)}\int_a^b
\bigl(K_{z,+}(u)-K_{z,-}(u)\bigr)\dd u\notag\\
&-\frac1{2\pi(1-\tau)}
\left[\int_{-H(u)}^{H(u)}
\frac{u/\tau_c+\ii y-\tau_cu}{u/\tau_c+\ii y-z}\dd y\right]_{u=a}^{u=b}.
\end{align}
Since $H(\alpha)=H(\beta)=0$, the boundary terms in \eqref{eq:sWInt} and \eqref{eq:sFour} vanish at $\alpha$ and $\beta$, and they cancel at $u=\tau_c\zeta_j$ if $|I_j|>0$. Up to endpoints, $I_1$, $(a,b)$ and $I_2$ partition $[\alpha,\beta]$. Adding \eqref{eq:sWInt}, \eqref{eq:sArea} and \eqref{eq:sFour}, we get \eqref{eq:sPar}.

For the first integral in \eqref{eq:sPar}, we claim that
\begin{equation}\label{eq:sKRes}
\frac1{2\pi\ii}\int_{\mathbb R}K_{z,+}(u)\dd u
=\sum_{\Im w_0>0}\operatorname*{Res}_{w=w_0}K_z(w).
\end{equation}
By \eqref{eq:sImg}, $K_z$ has no pole in the upper half-plane
for $z\in\Omega$ and at most one pole, at $f^{-1}(z)$, for
$z\notin\supp\mu_*$.

Write $\mathcal A=\{r_1,\ldots,r_N\}$. Choose $R$ so that the disk $|w|<R$
contains $\mathcal A$ and any pole of $K_z$ in the upper half-plane.
To avoid the possible singularities of $f_+'$, set
$$
J_\varepsilon=[-R,R]\setminus
\bigcup_{\ell=1}^N(r_\ell-\varepsilon,r_\ell+\varepsilon),
$$
where the closed disks $|w-r_\ell|\leq\varepsilon$ are disjoint,
lie in $|w|<R$ and contain no pole of $K_z$.
Orient $J_\varepsilon$ from left to right.
 Let $\gamma_{\ell,\varepsilon}$ be the upper semicircle from $r_\ell-\varepsilon$ to $r_\ell+\varepsilon$ and $\Gamma_R^+$ the upper semicircle from $R$ to $-R$.
For fixed $R,\varepsilon$ and all sufficiently small $v>0$, the closed contour $\ii v+\bigl(J_\varepsilon\cup\bigcup_{\ell=1}^N\gamma_{\ell,\varepsilon}\cup\Gamma_R^+\bigr)$ encloses all poles of $K_z$ in the upper half-plane.
By the residue theorem,
\begin{equation}\label{eq:sShft}
\int_{J_\varepsilon}K_z(u+\ii v)\dd u
+\sum_{\ell=1}^N\int_{\gamma_{\ell,\varepsilon}}K_z(w+\ii v)\dd w
+\int_{\Gamma_R^+}K_z(w+\ii v)\dd w
=2\pi\ii\sum_{\Im w_0>0}\operatorname*{Res}_{w=w_0}K_z(w).
\end{equation}

We first let $v\downarrow0$ in \eqref{eq:sShft}.
On each component $J$ of $J_\varepsilon$,
Lemma~\ref{le:sMap}(i) and \eqref{eq:sBDer} with $k=1$
give uniform convergence of $f(u+\ii v)$ and $f'(u+\ii v)$ to
$f_+(u)$ and $f_+'(u)$, respectively. Since
$\min_{u\in J}|f_+(u)-z|>0$, we obtain
\begin{equation}\label{eq:sKBdy}
\lim_{v\downarrow0}\sup_{u\in J}|K_z(u+\ii v)-K_{z,+}(u)|=0.
\end{equation}
Let $\gamma\in\{\Gamma_R^+,\gamma_{1,\varepsilon}, \ldots,\gamma_{N,\varepsilon}\}$. Note that $\gamma$ avoids the poles of $K_z$ and has endpoints in $\mathbb R\setminus \mathcal A$. 
By Lemma~\ref{le:sMap}(i)--(ii), $K_z$ extends continuously from above to these endpoints with values $K_{z,+}$.
Hence,
$$
\lim_{v\downarrow0}\sup_{w\in\gamma}|K_z(w+\ii v)-K_z(w)|=0.
$$
Using this and \eqref{eq:sKBdy} to pass to the limit in
\eqref{eq:sShft}, we obtain
\begin{equation}\label{eq:sInd}
\int_{J_\varepsilon}K_{z,+}(u)\dd u
+\sum_{\ell=1}^N\int_{\gamma_{\ell,\varepsilon}}K_z(w)\dd w
+\int_{\Gamma_R^+}K_z(w)\dd w
=2\pi\ii\sum_{\Im w_0>0}\operatorname*{Res}_{w=w_0}K_z(w).
\end{equation}

For fixed $R$, \eqref{eq:sKLoc} gives, as $\varepsilon\downarrow0$,
$$
\left|\int_{-R}^R K_{z,+}(u)\dd u-\int_{J_\varepsilon}K_{z,+}(u)\dd u\right|
\leq\sum_{\ell=1}^N\int_{r_\ell-\varepsilon}^{r_\ell+\varepsilon}
|K_{z,+}(u)|\dd u\to0.
$$
Since $f_+(r_\ell)\neq z$, the continuous extension of $f$ from
above satisfies, for some $\delta>0$,
$$
|f(w)-f_+(r_\ell)|<\tfrac12|f_+(r_\ell)-z|
\qquad\text{for } |w-r_\ell|\leq\delta,\quad\Im w\geq0.
$$
We may thus fix a single branch of $\log(f(w)-z)$ for all
$0<\varepsilon<\delta$. On $\gamma_{\ell,\varepsilon}$, \eqref{eq:sK}
becomes
$$
K_z(w)=f'(w)+(z-\tau_cw)\frac{\dd}{\dd w}\log(f(w)-z).
$$
As $r_\ell\pm\varepsilon\notin \mathcal A$, both $f$ and $f'$ extend
continuously from above to the endpoints by
Lemma~\ref{le:sMap}(i)--(ii). Integration by parts yields
\begin{align}\label{eq:sKArc}
\int_{\gamma_{\ell,\varepsilon}}K_z(w)\dd w
={}&\bigl[f(w)+(z-\tau_cw)\log(f(w)-z)\bigr]_{r_\ell-\varepsilon}^{r_\ell+\varepsilon}
\notag\\
&+\tau_c\int_{\gamma_{\ell,\varepsilon}}\log(f(w)-z)\dd w.
\end{align}
As $\varepsilon\downarrow0$, both endpoint values in \eqref{eq:sKArc}
converge by continuity to
$$
f_+(r_\ell)+(z-\tau_cr_\ell)\log(f_+(r_\ell)-z).
$$
For the same branch of the logarithm, we have
$$
\left|\tau_c\int_{\gamma_{\ell,\varepsilon}}\log(f(w)-z)\dd w\right|
\leq\tau_c\pi\varepsilon
\sup_{\substack{|w-r_\ell|\leq\delta\\ \Im w\geq0}}
|\log(f(w)-z)|\to0.
$$
Thus $\int_{\gamma_{\ell,\varepsilon}}K_z(w)\dd w\to0$.
Letting $\varepsilon\downarrow0$ in \eqref{eq:sInd}, we obtain
\begin{equation}\label{eq:sResR}
\int_{-R}^R K_{z,+}(u)\dd u+\int_{\Gamma_R^+}K_z(w)\dd w
=2\pi\ii\sum_{\Im w_0>0}\operatorname*{Res}_{w=w_0}K_z(w).
\end{equation}
By \eqref{eq:sFar},
$$
\left|\int_{\Gamma_R^+}K_z(w)\dd w\right|
\leq\pi R\sup_{w\in\Gamma_R^+}|K_z(w)|=O(R^{-1}),
\qquad
\int_{|u|>R}|K_{z,\pm}(u)|\dd u=O(R^{-1}).
$$
Letting $R\to\infty$ in \eqref{eq:sResR} proves \eqref{eq:sKRes}.

For the second integral in \eqref{eq:sPar}, by \eqref{eq:sConj} and \eqref{eq:sImg}, $\Im f(w)<0<\Im z$ for $\Im w<0$. Hence $K_z$ is holomorphic in the lower half-plane. With $\overline{\gamma}$ denoting the complex conjugate of a contour $\gamma$, Cauchy's theorem gives, for $v>0$,
$$
\int_{J_\varepsilon}K_z(u-\ii v)\dd u
+\sum_{\ell=1}^N\int_{\overline{\gamma_{\ell,\varepsilon}}}K_z(w-\ii v)\dd w
+\int_{\overline{\Gamma_R^+}}K_z(w-\ii v)\dd w=0.
$$
By Lemma~\ref{le:sMap}(i)--(ii) and $f_-(r_\ell)\neq z$, the analogues of \eqref{eq:sKBdy} and \eqref{eq:sKArc} hold for $K_{z,-}$ and $\overline{\gamma_{\ell,\varepsilon}}$. Sending $v\downarrow0$, $\varepsilon\downarrow0$ and $R\to\infty$ in this order, by \eqref{eq:sKLoc} and \eqref{eq:sFar},
we obtain
\begin{equation}\label{eq:sLow}
\frac1{2\pi\ii}\int_{\mathbb R}K_{z,-}(u)\dd u=0.
\end{equation}
For $\Im z>0$ and $z\notin\supp\mu_*$, by
Lemma~\ref{le:sMap}(iv), $w_0=f^{-1}(z)$ is the unique zero of
$f(w)-z$ in the upper half-plane and $f'(w_0)\neq0$. Hence \eqref{eq:sKRes} gives
\begin{align*}
\frac1{2\pi\ii}\int_{\mathbb R}K_{z,+}(u)\dd u
={}&\operatorname*{Res}_{w=w_0}\frac{(f(w)-\tau_cw)f'(w)}{f(w)-z}\\ 
={}&\frac{(f(w_0)-\tau_cw_0)f'(w_0)}{f'(w_0)}
=z-\tau_cf^{-1}(z).
\end{align*}
For $\Im z>0$ and $z\in\Omega$, $\int_{\mathbb R}K_{z,+}(u)\dd u=0$ by \eqref{eq:sImg} and \eqref{eq:sKRes}. Together with \eqref{eq:sLow} and \eqref{eq:sPar}, this proves \eqref{eq:sC} for $\Im z>0$.

Since $S(\bar z)=\overline{S(z)}$, the first formula in \eqref{eq:sC} also holds on $\Omega\cap\{\Im z<0\}$. 
To extend it to $\Omega\cap\mathbb R$, note that the wall integrals in \eqref{eq:sInt}
are holomorphic off $L_1\cup L_2$. The area integral is continuous
by dominated convergence away from $w=z$ and the uniform estimate
\begin{equation}\label{eq:sLoc}
\int_{|w-z|<\delta}\frac{\rho_\Omega(w)}{|w-z|}\dd^2w
\leq 2\pi\delta\|\rho_\Omega\|_\infty.
\end{equation}
Hence the first formula in \eqref{eq:sC} holds on $\Omega$.

Finally, for $s\in\mathbb R\setminus\supp\mu_*$, $S$ is holomorphic near $s$ and $S(s)=\overline{S(s)}\in\mathbb R$. By \eqref{eq:sC} for $\Im z>0$,
\begin{equation}\label{eq:sRInv}
\lim_{\substack{z\to s\\ \Im z>0}}f^{-1}(z)
=\lim_{\substack{z\to s\\ \Im z>0}}\frac{z-(1-\tau)S(z)}{\tau_c}
=\frac{s-(1-\tau)S(s)}{\tau_c}=f^{-1}(s)\in\mathbb R.
\end{equation}
This extends \eqref{eq:sC} to $\mathbb R\setminus\supp\mu_*$.
\end{proof}

\subsection{Proof of Theorem~\ref{le:sMu}}
%\begin{proof}[Proof of Theorem~\ref{le:sMu}]
Since $V_\tau$ is continuous and $V_\tau(z)\geq |z|^2/(2(1+|\tau|))$,
$e^{-V_\tau}$ is admissible on $D_{\zeta_1,\zeta_2}$.
By Lemma~\ref{le:sPush}, $\mu_*$ is a compactly supported probability
measure on $D_{\zeta_1,\zeta_2}$ with $\Sigma(\mu_*)>-\infty$ and
continuous logarithmic potential. In view of Lemma~\ref{lemr}, it suffices to show that for some $F\in\mathbb R$,
\begin{equation}\label{eq:sCrit}
\Phi(z):=V_\tau(z)-\int_{\mathbb C}\log|z-w|\,\mu_*(\dd w)
\begin{cases}
=F,&z\in\supp\mu_*,\\
\geq F,&z\in D_{\zeta_1,\zeta_2}.
\end{cases}
\end{equation}

(i) We first express $\Phi_x$ and $\Phi_y$ in terms of $S$ in Lemma~\ref{le:sS}. We claim that for every $z=x+\ii y$,
\begin{equation}\label{eq:Adx}
\frac{\partial}{\partial x}
\int_{\mathbb C}\log|z-w|\rho_\Omega(w)\dd^2w
=\int_{\mathbb C}\Re\frac1{z-w}\rho_\Omega(w)\dd^2w.
\end{equation}
To prove this, we fix $\varepsilon>0$ and let $h\in\mathbb R$ with $0<|h|<\varepsilon/2$.
For a.e.~$w\in\mathbb C$,
$$
\frac{\log|z+h-w|-\log|z-w|}{h}
=\int_0^1\Re\frac1{z+th-w}\dd t.
$$
If $|w-z|\geq\varepsilon$, then $|z+th-w|\geq\varepsilon/2$ for $0\leq t\leq1$, and the left-hand side is bounded by $2/\varepsilon$ in absolute value. 
Since $\rho_\Omega$ is integrable, dominated convergence theorem gives
$$
\lim_{h\to0}\int_{|w-z|\geq\varepsilon}
\frac{\log|z+h-w|-\log|z-w|}{h}\rho_\Omega(w)\dd^2w
=\int_{|w-z|\geq\varepsilon}
\Re\frac1{z-w}\rho_\Omega(w)\dd^2w.
$$
If $|w-z|<\varepsilon$, then $|w-(z+th)|<2\varepsilon$.
By Fubini's theorem and \eqref{eq:sLoc}, we obtain
\begin{align*}
&\left|\int_{|w-z|<\varepsilon}
\frac{\log|z+h-w|-\log|z-w|}{h}\rho_\Omega(w)\dd^2w\right|\\
\leq{}&\int_0^1\int_{|w-(z+th)|<2\varepsilon}
\frac{\rho_\Omega(w)}{|z+th-w|}\dd^2w\dd t
\leq4\pi\|\rho_\Omega\|_\infty\varepsilon
\end{align*}
and
$$
\int_{|w-z|<\varepsilon}\left|\Re\frac1{z-w}\right|\rho_\Omega(w)\dd^2w
\leq2\pi\|\rho_\Omega\|_\infty\varepsilon.
$$
It follows that
$$
\limsup_{h\to0}\left|
\int_{\mathbb C}\left(
\frac{\log|z+h-w|-\log|z-w|}{h}-\Re\frac1{z-w}
\right)\rho_\Omega(w)\dd^2w\right|
\leq 6\pi\|\rho_\Omega\|_\infty\varepsilon.
$$
Since the left-hand side is independent of $\varepsilon$,
letting $\varepsilon\downarrow0$ gives \eqref{eq:Adx}.
Replacing $h$ by $\ii h$ in the above argument, we deduce
$$
\frac{\partial}{\partial y}
\int_{\mathbb C}\log|z-w|\rho_\Omega(w)\dd^2w
=-\int_{\mathbb C}\Im\frac1{z-w}\rho_\Omega(w)\dd^2w.
$$
Recalling \eqref{eq:Lj}, for $z\notin L_1\cup L_2$, we have $\dist(z,L_1\cup L_2)>0$, so the wall potentials can be differentiated under the integral sign. By the definition of $S$ in \eqref{eq:sC},
$$
(\partial_x-\ii\partial_y) \int_{\mathbb C}\log|z-w|\,\mu_*(\dd w)
=\int_{\mathbb C}\frac{\mu_*(\dd w)}{z-w}=-S(z),\qquad z\notin L_1\cup L_2.
$$
Together with \eqref{eq:Vtau}, this gives
\begin{equation}\label{eq:dPhi}
\Phi_x(z)-\ii\Phi_y(z)
=\frac{x}{1+\tau}-\frac{\ii y}{1-\tau}+S(z)
=\frac{\bar z-\tau z}{1-\tau^2}+S(z).
\end{equation}

(ii) We next prove the equality in \eqref{eq:sCrit}. By \eqref{eq:dPhi} and the first formula in \eqref{eq:sC},
$$
\Phi_x(z)-\ii\Phi_y(z)
=\frac{\bar z-\tau z}{1-\tau^2}
+\frac{\tau z-\bar z}{1-\tau^2}=0, \qquad z\in\Omega.
$$
If $\Omega\neq\varnothing$, the connectedness of $\Omega$ and continuity of $\Phi$ give a constant $F\in\mathbb R$ such that
$$
\Phi(z)=F,\qquad z\in\overline\Omega.
$$

We now compute $\Phi_y$ in the upper exterior, whether or not $\Omega$ is empty.
For $z=x+\ii y$ with $y>0$ and $z\notin\supp\mu_*$, substituting
\eqref{eq:sC} into \eqref{eq:dPhi} gives
$$
\Phi_x(z)-\ii\Phi_y(z)
=\frac{\bar z-\tau z}{1-\tau^2}
+\frac{z-\tau_cf^{-1}(z)}{1-\tau}
=\frac{z+\bar z}{1-\tau^2}-\frac{\tau_c}{1-\tau}f^{-1}(z)
=\frac{\tau_c}{1-\tau}\bigl(\tau_c x-f^{-1}(z)\bigr),
$$
where we used $\tau_c^2=2/(1+\tau)$. Taking imaginary parts and
using Lemma~\ref{le:sMap}(iv), we obtain
\begin{equation}\label{eq:sGrad}
\Phi_y(z)=\frac{\tau_c}{1-\tau}\Im f^{-1}(z)>0.
\end{equation}

Fix $j$ with $|I_j|>0$. To prove that $\Phi$ is constant on $L_j$, we use
\begin{equation}\label{eq:sInv}
\lim_{\substack{\dist(z,L_j)\to0\\ \Im z>0,\ z\notin\supp\mu_*}}
\Im f^{-1}(z)=0.
\end{equation}
If \eqref{eq:sInv} fails, there is a sequence $(w_n)$ such that
$$
\inf_n\Im w_n>0,\qquad \dist(f(w_n),L_j)\to0.
$$
By compactness of $L_j$ and \eqref{eq:sAsy}, $(w_n)$ is bounded.
Any limit point $w$ then satisfies $\Im w>0$ and $f(w)\in L_j$, contrary to Lemma \ref{le:sMap}(iv).

Recalling $u_j^*$ from Lemma \ref{le:sMap}(iii), we fix $0<y\leq H(u_j^*)$ and set $x_h=\zeta_j+(-1)^j h$ for $h>0$.
The segment $\{x_h+\ii t:0\leq t\leq y\}$ lies outside the strip.
By the mean value theorem and \eqref{eq:sGrad}, there exists $t_h\in(0,y)$
such that
$$
\Phi(x_h+\ii y)-\Phi(x_h)
=y\Phi_y(x_h+\ii t_h)
=\frac{\tau_c y}{1-\tau}\Im f^{-1}(x_h+\ii t_h).
$$
Since $\zeta_j+\ii t_h\in L_j$, we have $\dist(x_h+\ii t_h,L_j)=h$.
By continuity of $\Phi$ and \eqref{eq:sInv},
\begin{align*}
\Phi(\zeta_j+\ii y)-\Phi(\zeta_j)
={}&\lim_{h\downarrow0}\bigl[\Phi(x_h+\ii y)-\Phi(x_h)\bigr]\\
={}&\frac{\tau_c y}{1-\tau}\lim_{h\downarrow0}\Im f^{-1}(x_h+\ii t_h)=0.
\end{align*}
Since $\Phi(\bar z)=\Phi(z)$, we have $\Phi=\Phi(\zeta_j)$ on all of $L_j$.

If $\Omega\neq\varnothing$, then $|I_j|>0$ implies $\alpha<\tau_c\zeta_j<\beta$. Thus $H(\tau_c\zeta_j)>0$, and hence $\zeta_j\in\overline\Omega$ and $\Phi(\zeta_j)=F$.
If $\Omega=\varnothing$, the proof of Lemma~\ref{le:sMap}(iv) gives $\supp\mu_*=L_j$ for a unique $j\in\{1,2\}$.
We then let $F=\Phi(\zeta_j)$.
In either case,
$$
\Phi(z)=F,\qquad z\in\supp\mu_*.
$$

(iii) To prove the inequality in \eqref{eq:sCrit}, we first reduce it to
the real axis by showing that
\begin{equation}\label{eq:sVMon}
\Phi(x+\ii y)\geq\Phi(x),\qquad
\zeta_1\leq x\leq\zeta_2,\quad y\in\mathbb R.
\end{equation}
To this end, let $a=f_+(\alpha)$ and $b=f_+(\beta)$. By \eqref{eq:sMap} and the
construction of $\mu_*$ in Lemma~\ref{le:sPush},
$$
\{\Re z:z\in\supp\mu_*\}=\supp\mu_*\cap\mathbb R=[a,b].
$$
For $x\in[a,b]$, we have
$$
\{t\in\mathbb R:x+\ii t\in\supp\mu_*\}=[-y_x,y_x],\qquad
y_x=\begin{cases}
H(u_j^*),&x=\zeta_j\text{ with }|I_j|>0,\\
H(\tau_c x),&\text{otherwise}.
\end{cases}
$$
Set $y_x=0$ for $x\notin[a,b]$. Since $\Phi$ is constant on $\supp\mu_*$, \eqref{eq:sGrad} implies that for every $x\in\R$, $\Phi(x+\ii t)=\Phi(x)$ for $0\leq t\leq y_x$ and $\Phi_y(x+\ii t)>0$ for $t>y_x.$
By continuity and symmetry, we have $\Phi(x+\ii y)=\Phi(x+\ii|y|)\geq\Phi(x)$ and \eqref{eq:sVMon} follows.

It remains to show that $\Phi(s)\geq F$ for $s\in[\zeta_1,\zeta_2]\setminus[a,b]$.
Using \eqref{eq:fext}, \eqref{eq:sMap} and continuity at the endpoints, the restricted functions
$$
f:(-\infty,\alpha)\to(-\infty,a),\qquad
f:(\beta,\infty)\to(b,\infty)
$$
are strictly increasing bijections. Let $w\in\R\setminus[\alpha,\beta]$ be the unique solution to $f(w)=s$. By \eqref{eq:sImg}, $f(w+\ii v)$ lies in the upper half-plane
outside $\supp\mu_*$ for every $v>0$, while \eqref{eq:sMap}
gives $f(w+\ii v)\to f(w)=s$ as $v\downarrow0$.
Therefore, \eqref{eq:sRInv} yields
$$
f^{-1}(s)=\lim_{v\downarrow0}f^{-1}\bigl(f(w+\ii v)\bigr)
=\lim_{v\downarrow0}(w+\ii v)=w.
$$
Since $\Im s=0$ and $S(s)\in\R$, by \eqref{eq:dPhi} and \eqref{eq:sC}, we have
\begin{equation}\label{eq:sAx}
\Phi_x(s)=\frac{s}{1+\tau}+S(s)
=\frac{s}{1+\tau}+\frac{s-\tau_cw}{1-\tau}
=\frac{\tau_c}{1-\tau}(\tau_cs-w).
\end{equation}
We have to determine the sign of $\tau_cs-w$. Using \eqref{eq:qMax}, \eqref{eq:sMf} and $f(w)=s$,
\begin{equation}\label{eq:sCmp}
s-\max\{\zeta_1,\min\{w/\tau_c,\zeta_2\}\}
=\frac{1-\tau}{\tau_c}
\bigl(Q_{\zeta_1,\zeta_2}^{(\tau)\prime}(w)+M(w)\bigr).
\end{equation}
Since $\eta_{\zeta_1,\zeta_2}(\alpha)=\eta_{\zeta_1,\zeta_2}(\beta)=0$, the boundary values and continuity of $M_+$ in Lemma~\ref{le:sM} yield
\begin{equation}\label{eq:qedge}
\lim_{w\uparrow\alpha}\bigl(Q_{\zeta_1,\zeta_2}^{(\tau)\prime}(w)+M(w)\bigr)
=\lim_{w\downarrow\beta}\bigl(Q_{\zeta_1,\zeta_2}^{(\tau)\prime}(w)+M(w)\bigr)=0.
\end{equation}
For $w\in\mathbb R\setminus[\alpha,\beta]$, we have
$$
M'(w)=\int_\alpha^\beta
\frac{\nu_{\zeta_1,\zeta_2}(\dd u)}{(u-w)^2}>0.
$$
Since $Q_{\zeta_1,\zeta_2}^{(\tau)\prime}$ is strictly increasing, $Q_{\zeta_1,\zeta_2}^{(\tau)\prime}+M$ is strictly increasing on each of $(-\infty,\alpha)$ and $(\beta,\infty)$.
It follows from \eqref{eq:qedge} that
\begin{equation}\label{eq:qsign}
Q_{\zeta_1,\zeta_2}^{(\tau)\prime}(w)+M(w)
\begin{cases}
<0,&w<\alpha,\\
>0,&w>\beta.
\end{cases}
\end{equation}
If $\zeta_1\leq s<a$, then $w<\alpha$, and \eqref{eq:sCmp} and \eqref{eq:qsign} give $s<\max\{\zeta_1,\min\{w/\tau_c,\zeta_2\}\}$. Since $s\geq\zeta_1$, we have $s<w/\tau_c$.
Similarly, if $b<s\leq\zeta_2$, then $w>\beta$ and $s>w/\tau_c$. By \eqref{eq:sAx},
$$
\Phi_x(s)
\begin{cases}
<0,&\zeta_1\leq s<a,\\
>0,&b<s\leq\zeta_2.
\end{cases}
$$
By continuity and $\Phi(a)=\Phi(b)=F$, we have $\Phi(s)\geq F$
throughout the real interval $[\zeta_1,\zeta_2]$. Combining this
inequality with \eqref{eq:sVMon} gives
$$
\Phi(x+\ii y)\geq\Phi(x)\geq F,\qquad x+\ii y\in D_{\zeta_1,\zeta_2}.
$$
This proves \eqref{eq:sCrit}. Lemma~\ref{lemr} now yields $\mu_*=\argmin_{\mu\in\mathcal M_1(D_{\zeta_1,\zeta_2})} I_{V_\tau,D_{\zeta_1,\zeta_2}}(\mu)$. Lemma~\ref{le:sPush} then gives \eqref{eq:sPush}. The proof is complete.
%\end{proof}

\section{Large deviation probability for strip confinement}\label{sec:ldp}

In this section, we prove Theorems~\ref{thm:eGe} and \ref{pr:real}, Proposition~\ref{le:sRate}, and Corollaries~\ref{co:crit} and \ref{co:cont}.

\subsection{Large deviation asymptotics}

\begin{proof}[Proof of Theorem \ref{thm:eGe}]
We first consider the complex elliptic Ginibre ensemble.
In the notation of \cite{WZbeta}*{(2.12)}, the joint density
\eqref{eq:defpc} corresponds to $\beta=2$, $W_n=V=V_\tau$
and $\omega_n\equiv1$.
Since $V_\tau$ is finite and continuous on $\mathbb C$ and
$$
V_\tau(z)\geq\frac{|z|^2}{2(1+|\tau|)},
$$
conditions (A0)--(A2) hold on the closed convex sets $\C$ and $D_{\zeta_1,\zeta_2}$.
Condition (A3) and Assumption B follow from \cite{WZbeta}*{Remark~2.3, Lemma~2.3}.
Applying \cite{WZbeta}*{Proposition~2.7} to the partition functions on $D_{\zeta_1,\zeta_2}$ and $\C$ gives 
\begin{align*}
&\lim_{n\to\infty}\frac1{\beta n^2}
\log\PP\bigl(\lambda_i \in D_{\zeta_1,\zeta_2},\ 1\leq i\leq n\bigr)
\notag\\
={}&-C_{V_\tau,D_{\zeta_1,\zeta_2}}+C_{V_\tau,\C}
=-I_{V_\tau,\C}(\mu_{\zeta_1,\zeta_2})
=-\mathcal I_\tau(\zeta_1,\zeta_2).
\end{align*}
Since $D_{\zeta_1,\zeta_2}$ is invariant under
conjugation, applying Propositions~\ref{pr:GOldp} and~\ref{pr:GSldp}
to  $D_{\zeta_1,\zeta_2}$ and $\mathbb C$, we obtain
\eqref{eq:lamre} for $\beta=1$ and $\beta=4$, respectively.

We next prove \eqref{eq:lamim}. For $\beta=2$, let
$\lambda_i=\ii z_i$, $1\leq i\leq n$. By \eqref{eq:Vtau},
$$
V_\tau(\ii z)
=\frac{(\Im z)^2}{2(1+\tau)}
+\frac{(\Re z)^2}{2(1-\tau)}
=V_{-\tau}(z).
$$
Hence $(z_1,\ldots,z_n)$ has the joint density \eqref{eq:defpc} with $\tau$ replaced by $-\tau$, and \eqref{eq:lamim} follows from \eqref{eq:lamre} and $\Im\lambda_i=\Re z_i$.

For $\beta\in\{1,4\}$, let $s=|\zeta_1|\wedge\zeta_2$.
Since $\Im\bar\lambda_i=-\Im\lambda_i$, the event $\{\Im\lambda_i,\Im\bar\lambda_i\}
\subseteq[\zeta_1,\zeta_2]$ is precisely $\{\lambda_i\in\ii D_{-s,s},\ 1\leq i\leq n\}$.
The strip $\ii D_{-s,s}=\{z\in\C:|\Im z|\leq s\}$ is invariant under complex conjugation. Since $V_\tau(\ii z)=V_{-\tau}(z)$ and rotations
preserve the logarithmic energy, we have
$$
C_{V_\tau,\ii D_{-s,s}}=C_{V_{-\tau},D_{-s,s}},
\qquad
C_{V_\tau,\C}=C_{V_{-\tau},\C}.
$$
Applying Propositions~\ref{pr:GOldp}(iii)
and~\ref{pr:GSldp}(iii) as in the proof of \eqref{eq:lamre},
we obtain
$$
\lim_{n\to\infty}\frac1{\beta n^2}
\log\PP\bigl(|\Im\lambda_i|\leq s,\
1\leq i\leq n\bigr)
=-C_{V_{-\tau},D_{-s,s}}+C_{V_{-\tau},\C}
=-\mathcal I_{-\tau}(-s,s).
$$
This proves \eqref{eq:ege4}.

It remains to prove \eqref{eq:eGereal} for the real ensemble.
Taking $\ell=0$ in Lemma~\ref{le:RGEEd}, we get
$$
 \PP(\Im\lambda_i=0, 1\leq i\leq n)
 =\frac{1}{n!Z_{n,\C}^{ R}}
 \int_{\R^n}\prod_{1\leq i<j\leq n}|x_i-x_j|
 e^{-n\sum_{i=1}^n V_\tau^H(x_i)} \dd\boldsymbol x,
$$
where $V_\tau^H(x)=x^2/(2(1+\tau))$ and the factor $1/n!$ indicates that we consider the unordered eigenvalues.  
With $\beta=1$ and $V_n=V_\tau^H$, the same argument verifies Assumptions~A and~B of \cite{WZbeta} on $\mathbb R$. By \eqref{eq:IV-E} and \eqref{eq:GOZlim},
$$
 \lim_{n\to\infty}\frac1{n^2}\log Z_{n,\C}^{ R}
 =-C_{V_\tau,\C}=-\frac38.
$$
Hence \cite{WZbeta}*{Proposition~2.7} and \eqref{eq:EHtau} yield
\begin{align*}
 \lim_{n\to\infty}\frac1{n^2}
 \log\PP(\Im\lambda_i=0, 1\leq i\leq n)
 &=-C_{V_\tau^H,\R}+C_{V_\tau,\C}
 =-\frac14\log\frac{2}{1+\tau}.\qedhere
\end{align*}
\end{proof}

\begin{proof}[Proof of Theorem~\ref{pr:real}]
We first show that the partition function in Proposition~\ref{pr:GOldp} satisfies
\begin{equation}\label{eq:realZ}
\log Z_{n,D_{\zeta_1,\zeta_2}}^R
=-n^2C_{V_\tau,D_{\zeta_1,\zeta_2}}
-\frac{2+\mu_{\zeta_1,\zeta_2}(\partial D_{\zeta_1,\zeta_2})}{4}\,n\log n+O(n).
\end{equation}
For $k,\ell\geq0$ with $k+2\ell=n$, let
\begin{align*}
\blambda={}&(\lambda_1,\ldots,\lambda_n)=(\sigma_1,\ldots,\sigma_k,z_1,\bar z_1,\ldots,z_\ell,\bar z_\ell),
\qquad \sigma_i\in\R,\quad z_j=x_j+\ii y_j\in\C_+, \\
\mathcal L(\blambda)
={}&\sum_{1\leq i<j\leq n}\log|\lambda_i-\lambda_j|
-n\sum_{i=1}^nV_\tau(\lambda_i)-\sum_{j=1}^\ell\log(y_j+n^{-1/2}),\\
J_k={}&\int_{(D_{\zeta_1,\zeta_2}\cap\R)^k\times(D_{\zeta_1,\zeta_2}\cap\C_+)^\ell}
e^{\mathcal L(\blambda)}\prod_{i=1}^k\dd\sigma_i\prod_{j=1}^\ell\dd^2z_j.
\end{align*}
Stirling's formula gives
\begin{equation}\label{eq:realStirling}
\log j!=j\log n+O(n),\qquad 0\leq j\leq n.
\end{equation}
By \eqref{eq:erfcbd} and continuity at $y=0$, uniformly for $y\geq0$,
$$
e^{2ny^2/(1-\tau^2)}\erfc\!\left(\sqrt{\frac{2n}{1-\tau^2}}\,y\right)
\asymp\frac{n^{-1/2}}{y+n^{-1/2}}.
$$
Removing the orderings in Lemma~\ref{le:RGEEd} and using \eqref{eq:realStirling}, we obtain
\begin{align}
\log Z_{n,D_{\zeta_1,\zeta_2}}^R
={}&\log\left(
\sum_{k+2\ell=n}\frac{(2/\sqrt n)^\ell}{k!\,\ell!}J_k
\right)+O(n)\notag\\
={}&\max_{k+2\ell=n}
\left\{\log J_k-\frac{3n+k}{4}\log n\right\}
+O(n),\label{eq:ZJk}
\end{align}
where the errors are uniform in $k$ and the sum has $O(n)$ terms.
It suffices to show that
\begin{equation}\label{eq:Jk}
\log J_k\leq-n^2C_{V_\tau,D_{\zeta_1,\zeta_2}}
+\frac{1-\mu_{\zeta_1,\zeta_2}(\partial D_{\zeta_1,\zeta_2})}{4}\,n\log n+O(n)
\end{equation}
uniformly in $k$, with equality up to $O(n)$ for $k=n-2\lfloor n/2\rfloor$.

To prove the upper bound, let $\Phi,F$ be as in \eqref{eq:sCrit} with $\mu_*=\mu_{\zeta_1,\zeta_2}$, and set
$$
U(z)=\int_\C\log|z-w|\,\mu_*(\dd w)=V_\tau(z)-\Phi(z).
$$
For $n\geq2$ and $z\in\C$, set
\begin{equation}\label{eq:rA}
r(z)=\frac14\min\left\{n^{-1/2},
\dist(z,\partial D_{\zeta_1,\zeta_2})+n^{-1}\right\},
\end{equation}
where $\dist(z,\varnothing)=+\infty$.
Let $\omega_i$ be the uniform probability
measure on $|z-\lambda_i|=r_i$, where $r_i=r(\lambda_i)$. The circle mean formula gives
\begin{equation}\label{eq:circ}
\int\log|z-w|\,\omega_i(\dd w)=\log\max\{|z-\lambda_i|,r_i\}.
\end{equation}

The bounded area and line densities in \eqref{eq:sMu} give
\begin{equation}\label{eq:stripBall}
\mu_*(B(z,t))\leq C\bigl(t^2+t\mathbf1_{\{t>\dist(z,\partial D_{\zeta_1,\zeta_2})\}}\bigr),
\qquad z\in\C,\quad t>0.
\end{equation}
By \eqref{eq:circ}, \eqref{eq:rA} and Fubini's theorem,
\begin{align*}
0\leq\int U\,\dd\omega_i-U(\lambda_i)
={}&\int_{|w-\lambda_i|<r_i}\log\frac{r_i}{|w-\lambda_i|}\,\mu_*(\dd w)
=\int_0^{r_i}\frac{\mu_*(B(\lambda_i,t))}{t}\,\dd t\\
\leq{}&C\bigl(r_i^2+(r_i-\dist(\lambda_i,\partial D_{\zeta_1,\zeta_2}))_+\bigr)\leq C/n.
\end{align*}
Let $\xi=n^{-1}\sum_{i=1}^n\omega_i-\mu_*$. By \eqref{eq:circ} and
Lemma~\ref{le:sPush}, the integral defining $\Sigma(\xi)$ converges absolutely.
Since $\int U\,\dd\omega_i=U(\lambda_i)+O(n^{-1})$ and $\Sigma(\omega_i)=\log r_i$, we obtain
\begin{align*}
\sum_{i<j}\log|\lambda_i-\lambda_j|
\leq{}&\frac{n^2}2\Sigma(\mu_*+\xi)-\frac12\sum_i\log r_i\\
={}&n\sum_i U(\lambda_i)-\frac{n^2}2\Sigma(\mu_*)
+\frac{n^2}2\Sigma(\xi)-\frac12\sum_i\log r_i+O(n).
\end{align*}
By \eqref{eq:Sigma}, $C_{V_\tau,D_{\zeta_1,\zeta_2}}=F+\frac12\Sigma(\mu_*)$.
Since $\Im\sigma_i=0$ and $|\Im z_j|=|\Im\bar z_j|=y_j$,
$$
-\sum_{j=1}^{\ell}\log(y_j+n^{-1/2})
=-\frac12\sum_{i=1}^n\log(|\Im\lambda_i|+n^{-1/2})-\frac k4\log n
\leq-\frac12\sum_{i=1}^n\log(|\Im\lambda_i|+n^{-1/2}).
$$
Writing $-\log r_i=\frac12\log n+\log\frac1{4\sqrt n\,r_i}+\log4$, we obtain
\begin{align*}
\mathcal L(\blambda)
\leq{}&-n^2C_{V_\tau,D_{\zeta_1,\zeta_2}}+\frac n4\log n+\frac{n^2}2\Sigma(\xi)\\
&+\frac12\sum_i\left[\log\frac1{4\sqrt n\,r_i(|\Im\lambda_i|+n^{-1/2})}
-2n(\Phi(\lambda_i)-F)\right]+O(n).
\end{align*}

Since $\Phi(z)=V_\tau(z)-\log|z|+O(|z|^{-1})$ as $|z|\to\infty$,
there exist $c>0$ and $R\geq1$ such that $\supp\mu_*\subset B(0,R)$
and $\Phi(z)-F\geq c|z|^2$ for $|z|\geq R$.
Take $\chi\in C_c^\infty(\C)$ with $0\leq\chi\leq1$ and $\chi=1$ on $B(0,R)$, and set
$$
g_n(z)=\log\frac{|\Im z|+n^{-1/2}}{4\sqrt n\,r(z)},\qquad \psi(z)=-\chi(z)g_n(z).
$$
Let $z\in D_{\zeta_1,\zeta_2}$. By \eqref{eq:rA} and \eqref{eq:sCrit},
$4\sqrt n\,r(z)\leq1$ and $\Phi(z)\geq F$. Hence $g_n(z)\geq-\frac12\log n$. Since
$0\leq1-\chi\leq\mathbf1_{\{|z|\geq R\}}$, we have
$$
-g_n(z)=\psi(z)-(1-\chi(z))g_n(z)
\leq\psi(z)+\tfrac12\mathbf1_{\{|z|\geq R\}}\log n,\qquad
-2n(\Phi(z)-F)\leq-2cn|z|^2\mathbf1_{\{|z|\geq R\}}.
$$
For $n\geq1/c$ and $|z|\geq R\geq1$,
$$
\tfrac12\log n-2cn|z|^2
\leq-2|z|^2+\tfrac12\log n-2(cn-1)
\leq-2|z|^2+O(1),
$$
while $0\leq-2|z|^2+2R^2$ for $|z|<R$. Therefore, for large $n$,
\begin{align}\label{eq:gnup}
&\log\frac1{4\sqrt n\,r(z)(|\Im z|+n^{-1/2})}-2n(\Phi(z)-F)
=2\log\frac1{4\sqrt n\,r(z)}-g_n(z)-2n(\Phi(z)-F)\notag\\*
\leq{}&2\log\frac1{4\sqrt n\,r(z)}+\psi(z)
+\mathbf1_{\{|z|\geq R\}}\left(\tfrac12\log n-2cn|z|^2\right)\notag\\*
\leq{}&2\log\frac1{4\sqrt n\,r(z)}+\psi(z)-2|z|^2+O(1).
\end{align}

We next compare $\psi(\lambda_i)$ with $\int\psi\,\dd\omega_i$. Let $z\in\supp\omega_i$  so that $|z-\lambda_i|=r_i\leq\frac14n^{-1/2}$. By \eqref{eq:rA}, $|r(z)-r(w)|\leq\frac14|z-w|$ for $z,w\in\C$. It follows that
$$
|r(z)-r_i|\leq\frac{r_i}4,\qquad
\bigl||\Im z|-|\Im\lambda_i|\bigr|\leq r_i
\leq\frac14\bigl(|\Im\lambda_i|+n^{-1/2}\bigr).
$$
Hence,
$$
\frac{r(z)}{r_i},\quad
\frac{|\Im z|+n^{-1/2}}{|\Im\lambda_i|+n^{-1/2}}\in\Big[\frac34,\frac54\Big],
\qquad |g_n(z)-g_n(\lambda_i)|\leq\log\frac53.
$$
Since $n^{-1}\leq4r\leq n^{-1/2}$, we have
$$
-\tfrac12\log n\leq g_n(\lambda_i)\leq\tfrac12\log n+\log(1+|\lambda_i|).
$$
If $\dist(\lambda_i,\supp\chi)>1$, then $\psi(z)=\psi(\lambda_i)=0$. Otherwise, $|\lambda_i|\leq C$ and
\begin{align*}
|\psi(z)-\psi(\lambda_i)|
\leq{}&\chi(z)|g_n(z)-g_n(\lambda_i)|+|\chi(z)-\chi(\lambda_i)|\,|g_n(\lambda_i)|\\*
\leq{}&\log\frac53+\|\nabla\chi\|_\infty r_i\bigl(\tfrac12\log n+C\bigr)
=O(1).
\end{align*}
Thus $\psi(\lambda_i)=\int\psi\,\dd\omega_i+O(1)$ uniformly in $\lambda_i$. Taking $z=\lambda_i$ in
\eqref{eq:gnup}, summing over $i$ and using $\sum_i\omega_i=n(\mu_*+\xi)$, we obtain
\begin{align}\label{eq:Lup}
\mathcal L(\blambda)
\leq{}&-n^2C_{V_\tau,D_{\zeta_1,\zeta_2}}+\frac n4\log n
+\sum_i\left[\log\frac1{4\sqrt n\,r_i}-|\lambda_i|^2\right]\notag\\*
&+\frac n2\int\psi\,\dd\mu_*+\frac n2\int\psi\,\dd\xi+\frac{n^2}2\Sigma(\xi)+O(n).
\end{align}

To bound the two terms involving $\xi$ in \eqref{eq:Lup}, we use
$$
\int_{\C}\log|z-w|\,\Delta g(w)\,\dd^2w=2\pi g(z),\qquad
\int_{\C}g\,\Delta g\,\dd^2z=-\|\nabla g\|_2^2,\qquad g\in C_c^\infty(\C;\R).
$$
Since $\xi(\C)=\int_\C\Delta g\,\dd^2z=0$, applying the concavity of
$\Sigma$ to the normalized positive and negative parts of
$\xi+\frac{\Delta g}{4\pi n}\,\dd^2z$ gives
\begin{equation}\label{eq:strip-dual}
0\geq\frac{n^2}2\Sigma\left(\xi+\frac{\Delta g}{4\pi n}\,\dd^2z\right)
=\frac{n^2}2\Sigma(\xi)+\frac n2\int g\,\dd\xi
-\frac{\|\nabla g\|_2^2}{16\pi}.
\end{equation}
Since $\psi$ is Lipschitz and compactly supported, its smooth
mollifications $g$ satisfy $g\to\psi$ uniformly and
$\|\nabla g\|_2\leq\|\nabla\psi\|_2$.
Thus \eqref{eq:strip-dual} and the bound
$|\nabla\log r(z)|\leq(\dist(z,\partial D_{\zeta_1,\zeta_2})+n^{-1})^{-1}$ almost everywhere give
$$
\frac{n^2}2\Sigma(\xi)+\frac n2\int\psi\,\dd\xi
\leq\frac{\|\nabla\psi\|_2^2}{16\pi}
\leq C\left(\log^2 n+\int_0^\infty
\left[\frac1{(t+n^{-1})^2}+\frac1{(t+n^{-1/2})^2}\right]\dd t\right)=O(n).
$$
By \eqref{eq:sMu}, the projection of $\mu_*$ onto the imaginary axis has bounded
density. Since $\chi=1$ on $\supp\mu_*$, \eqref{eq:rA} gives
\begin{align*}
\frac n2\int\psi\,\dd\mu_*
={}&-\frac n2\int_\C\log\frac1{4\sqrt n\,r(z)}\,\mu_*(\dd z)+O(n)\\
\leq{}&-\frac n2\int_{\partial D_{\zeta_1,\zeta_2}}
\log\frac1{4\sqrt n\,r(z)}\,\mu_*(\dd z)+O(n)
=-\frac{\mu_{\zeta_1,\zeta_2}(\partial D_{\zeta_1,\zeta_2})}{4}
\,n\log n+O(n).
\end{align*}
Substituting both estimates into \eqref{eq:Lup} gives
\begin{equation}\label{eq:Lfin}
\mathcal L(\blambda)\leq-n^2C_{V_\tau,D_{\zeta_1,\zeta_2}}
+\frac{1-\mu_{\zeta_1,\zeta_2}(\partial D_{\zeta_1,\zeta_2})}4\,n\log n
+\sum_i\left[\log\frac1{4\sqrt n\,r_i}-|\lambda_i|^2\right]+O(n).
\end{equation}
By \eqref{eq:rA}, we have
$$
\frac1{4\sqrt n\,r(z)}\leq\frac1{16n\,r(z)^2}
\leq1+\sum_{j:\,|\zeta_j|<\infty}
\frac{n^{-1}}{(|\Re z-\zeta_j|+n^{-1})^2},
\qquad
\int_0^\infty\frac{n^{-1}\,\dd t}{(t+n^{-1})^2}=1.
$$
Hence there is a constant $C$ such that, for all $n\geq2$,
$$
\int_{D_{\zeta_1,\zeta_2}\cap\R}\frac{e^{-x^2}}{4\sqrt n\,r(x)}\,\dd x\leq C,\qquad
\int_{D_{\zeta_1,\zeta_2}\cap\C_+}\frac{e^{-2|z|^2}}{16n\,r(z)^2}\,\dd^2z\leq C.
$$
We deduce \eqref{eq:Jk} from integrating the exponential of \eqref{eq:Lfin} over the variables $\sigma_1,\ldots,\sigma_k,z_1,\ldots,z_\ell$.

We now turn to the lower bound. Let $\ell=\lfloor n/2\rfloor$ and $k=n-2\ell$.
Fix $x_0\in(\zeta_1,\zeta_2)$, $0<c<\dist(x_0,\partial D_{\zeta_1,\zeta_2})$ and let $\varphi$ be a smooth radial probability density  supported in $B(0,1)$. For $n\geq2$, define
$$
T_n(z)=(1-n^{-1})z+n^{-1}x_0,\qquad
\varphi_n(z)=\frac{n^2}{c^2}\varphi\!\left(\frac{nz}{c}\right),\qquad
\rho_n=\varphi_n*(T_n)_\#\mu_*.
$$
Then $\rho_n$ is invariant under conjugation and supported in a compact set independent of $n$. Since
$$
\dist(T_n(z),\partial D_{\zeta_1,\zeta_2})
\geq n^{-1}\dist(x_0,\partial D_{\zeta_1,\zeta_2})>c/n,\qquad z\in D_{\zeta_1,\zeta_2},
$$
we have $\supp\rho_n\subset D_{\zeta_1,\zeta_2}^\circ$.

Since $\varphi_n$ is radial, \eqref{eq:circ} gives
$$
\int_\C\log|z-u|\,\varphi_n(u)\,\dd^2u
=2\pi\int_0^{c/n}\log\max\{|z|,t\}\,\varphi_n(t)t\,\dd t\geq\log|z|.
$$
Applying this inequality to both variables in $\Sigma(\rho_n)$, we obtain
\begin{equation}\label{eq:rhoSigma}
\Sigma(\mu_*)+\log(1-n^{-1})
=\Sigma\bigl((T_n)_\#\mu_*\bigr)\leq\Sigma(\rho_n)\leq C.
\end{equation}
Since $|T_n(z)+u-z|\leq C/n$ for $z\in\supp\mu_*$ and $|u|\leq c/n$, we also have
$$
\int V_\tau\,\dd\rho_n=\int V_\tau\,\dd\mu_*+O(n^{-1}).
$$
Thus \eqref{eq:rhoSigma} and the minimality of $\mu_*$ give
\begin{equation}\label{eq:rhoE}
0\leq\cE_{V_\tau}(\rho_n)-C_{V_\tau,D_{\zeta_1,\zeta_2}}
\leq C/n-\tfrac12\log(1-n^{-1})=O(n^{-1}).
\end{equation}

After contraction and convolution, the line measure on each finite wall
$\Re z=\zeta_j$ is supported in $S_{j,n}=\{z:|\Re z-T_n(\zeta_j)|\leq c/n\}$.
Since $\varphi_n\leq Cn^2\mathbf1_{B(0,c/n)}$, \eqref{eq:stripBall} gives
\begin{align}\label{eq:rhoD}
\frac{\dd\rho_n}{\dd^2z}(z)
={}&\int_\C\varphi_n(z-T_n(w))\,\mu_*(\dd w)
\leq Cn^2\mu_*\left(B\left(T_n^{-1}(z),\frac c{n-1}\right)\right)\notag\\*
\leq{}&C\left(1+n\sum_{j:\,|\zeta_j|<\infty}\mathbf1_{S_{j,n}}(z)\right).
\end{align}
For large $n$, the strips $S_{j,n}$ are disjoint, and the area part of $\mu_*$ in \eqref{eq:sMu}
contributes $O(n^{-1})$ to $\rho_n(S_{j,n})$. By conjugation symmetry and \eqref{eq:sPush},
$$
2\rho_n(S_{j,n}\cap\C_+)=\rho_n(S_{j,n})=\nu_{\zeta_1,\zeta_2}(I_j)+O(n^{-1}).
$$

We divide $\supp\rho_n\cap\C_+$, up to a $\rho_n$-null set, into disjoint sets
$E_1,\ldots,E_\ell$ with $\rho_n(E_j)=1/(2\ell)$ as follows. We first cut each $S_{j,n}\cap\supp\rho_n\cap\C_+$ by horizontal lines
into sets of mass $1/(2\ell)$ and a remainder of smaller mass. Denote these sets of mass $1/(2\ell)$ by $E_1,\ldots,E_N$, where
\begin{equation}\label{eq:wallCount}
N:=\sum_{j:\,|\zeta_j|<\infty}
\left\lfloor2\ell\rho_n(S_{j,n}\cap\C_+)\right\rfloor
=\ell\mu_{\zeta_1,\zeta_2}(\partial D_{\zeta_1,\zeta_2})+O(1).
\end{equation}
Next, we cut the part of $\supp\rho_n\cap\C_+$ outside the strips $S_{j,n}$
by vertical lines into bulk strips of mass $\lceil\sqrt\ell\rceil/(2\ell)$, except possibly the last one,
and cut each bulk strip by horizontal lines into sets of mass $1/(2\ell)$.
Only the last bulk strip may leave a remainder of smaller mass.
Since $\rho_n(\C_+)=1/2$, the total mass of the at most three
remainders belongs to $\{0,1/(2\ell),1/\ell\}$. We divide their union into at most two sets of mass $1/(2\ell)$.

Let $z_1,\ldots,z_\ell$ be independent with laws
$P_j(\dd z)=2\ell\,\mathbf1_{E_j}(z)\rho_n(\dd z)=p_j(z)\,\dd^2z$, and let $\bar P_j$
be the law of $\bar z_j$. By the conjugation symmetry of $\rho_n$,
\begin{equation}\label{eq:sumP}
\sum_{j=1}^\ell P_j=2\ell\,\rho_n|_{\C_+},\qquad
\sum_{j=1}^\ell(P_j+\bar P_j)=2\ell\rho_n.
\end{equation}
Fix a bounded interval $I\subset(\zeta_1,\zeta_2)$ of positive length. If $k=1$, let $\sigma_1$
be uniform on $I$ and independent of $z_1,\ldots,z_\ell$. Since these laws have bounded
densities with compact support, $\EE|\mathcal L|<\infty$ for each $n$.

The function $\mathcal L$ is symmetric in $z_1,\ldots,z_\ell$, and the $\ell!$ sets
$E_{\pi(1)}\times\cdots\times E_{\pi(\ell)}$, where $\pi$ is a permutation of
$\{1,\ldots,\ell\}$, are disjoint. By $p_j\leq\|p_j\|_\infty$ and Jensen's inequality,
\begin{align}\label{eq:JkJens}
\log J_k
\geq\log\left(\frac{\ell!\,|I|^k}{\prod_{j=1}^\ell\|p_j\|_\infty}
\,\EE e^{\mathcal L}\right)
\geq\EE\mathcal L+\log\ell!-\sum_{j=1}^\ell\log\|p_j\|_\infty+k\log|I|.
\end{align}
By \eqref{eq:rhoD}, $\|p_j\|_\infty=O(n)$ for the bulk sets and $\|p_j\|_\infty=O(n^2)$ for the
$N$ wall sets and the remainder sets. By \eqref{eq:realStirling},
\begin{equation}\label{eq:JkDensity}
\log\ell!-\sum_{j=1}^\ell\log\|p_j\|_\infty
\geq\ell\log n-(\ell-N)\log n-2N\log n-O(n)
=-N\log n-O(n).
\end{equation}

We next estimate $\EE\mathcal L$. Let $d_j=\operatorname{diam}E_j$. Since
$|z-w|\leq d_j$ and $|z-\bar w|\leq C$ for $z,w\in E_j$,
$$
\tfrac12\Sigma(P_j+\bar P_j)
=\Sigma(P_j)+\iint\log|z-\bar w|\,P_j(\dd z)P_j(\dd w)
\leq\log d_j+O(1).
$$
The diameter $d_j$ is at most the sum of the width and the height of $E_j$, and the heights of
the sets in each strip sum to $O(1)$. The strips $S_{j,n}$ have width $2c/n$. The $O(\sqrt n)$
bulk strips have bounded total width, and each contains at most $\lceil\sqrt\ell\rceil$ sets.
The remainder sets have bounded diameter. Hence
$$
\sum_{j\leq N}d_j\leq\frac{2cN}n+O(1)=O(1),\qquad
\sum_{j>N}d_j\leq C\lceil\sqrt\ell\rceil+C\sqrt n+O(1)=O(\sqrt n).
$$
Using $\log t\leq t$ for $t>0$, we obtain
\begin{align}\label{eq:diam}
\sum_{j=1}^\ell\log d_j
={}&-\frac{\ell+N}{2}\log n
+\sum_{j\leq N}\log(nd_j)+\sum_{j>N}\log(\sqrt n\,d_j)\notag\\*
\leq{}&-\frac{\ell+N}{2}\log n
+n\sum_{j\leq N}d_j+\sqrt n\sum_{j>N}d_j\notag\\*
={}&-\frac{\ell+N}{2}\log n+O(n).
\end{align}

For $k=1$, the terms involving $\sigma_1$ contribute $O(n)$ to $\EE\mathcal L$
since all points lie in a fixed compact set and
$\inf_{z\in\C}\EE\log|\sigma_1-z|\geq-2/|I|$.
By \eqref{eq:rhoD} and the width $2c/n$ of each wall strip, the projection
of $\rho_n$ onto the imaginary axis has uniformly bounded density.
Since $|\log(2y/(y+n^{-1/2}))|\leq C+|\log y|$ for $y>0$,
\eqref{eq:sumP} gives
\begin{align*}
&\sum_{j=1}^\ell\EE\bigl[\log|z_j-\bar z_j|-\log(y_j+n^{-1/2})\bigr]\\*
={}&\sum_{j=1}^\ell\EE\log\frac{2y_j}{y_j+n^{-1/2}}
=2\ell\int_{\C_+}\log\frac{2\Im z}{\Im z+n^{-1/2}}\,\rho_n(\dd z)=O(n).
\end{align*}
For the interactions between distinct pairs, we use independence and
\eqref{eq:sumP}. Together with $2\ell=n+O(1)$, \eqref{eq:rhoSigma},
\eqref{eq:rhoE} and \eqref{eq:diam}, this gives
\begin{align}\label{eq:meanL}
\EE\mathcal L
={}&2\ell^2\Sigma(\rho_n)-2n\ell\int V_\tau\,\dd\rho_n
-\frac12\sum_{j=1}^\ell\Sigma(P_j+\bar P_j)+O(n)\notag\\*
={}&-n^2\cE_{V_\tau}(\rho_n)-\frac12\sum_{j=1}^\ell\Sigma(P_j+\bar P_j)+O(n)\notag\\*
\geq{}&-n^2\cE_{V_\tau}(\rho_n)-\sum_{j=1}^\ell\log d_j-O(n)\notag\\*
\geq{}&-n^2C_{V_\tau,D_{\zeta_1,\zeta_2}}+\frac{\ell+N}{2}\log n-O(n).
\end{align}
Combining \eqref{eq:JkJens}, \eqref{eq:JkDensity} and \eqref{eq:meanL}
and using \eqref{eq:wallCount}, we obtain
\begin{align}\label{eq:Jklb}
\log J_k
\geq{}&-n^2C_{V_\tau,D_{\zeta_1,\zeta_2}}
+\left(\frac{\ell+N}{2}-N\right)\log n-O(n)\notag\\*
={}&-n^2C_{V_\tau,D_{\zeta_1,\zeta_2}}
+\frac{1-\mu_{\zeta_1,\zeta_2}(\partial D_{\zeta_1,\zeta_2})}{4}\,n\log n-O(n).
\end{align}
Now \eqref{eq:ZJk}, \eqref{eq:Jk} and \eqref{eq:Jklb} give \eqref{eq:realZ}.
Since $C_{n,\tau}Z_{n,\C}^R=1$ by Lemma~\ref{le:RGEEd} and
Proposition~\ref{pr:GOldp}, \eqref{eq:realZ} and \eqref{eq:varredu} give
\begin{align*}
-\log\PP(\lambda_i\in D_{\zeta_1,\zeta_2},\ 1\leq i\leq n)
={}&\log Z_{n,\C}^R-\log Z_{n,D_{\zeta_1,\zeta_2}}^R\\*
={}&n^2\mathcal I_\tau(\zeta_1,\zeta_2)
+\frac{\mu_{\zeta_1,\zeta_2}(\partial D_{\zeta_1,\zeta_2})}{4}\,n\log n+O(n).\qedhere
\end{align*}
\end{proof}

\subsection{The rate function for a general strip}

In this subsection, we compute the rate functions and study their properties. First, we prove the reduction lemma, which is the cornerstone of our approach.

\begin{lemma}\label{le:ediff}
    Let $-1<\tau<1$ and $-\infty\leq\zeta_1<\zeta_2\leq+\infty$.
Recall $V_\tau$, $D_{\zeta_1,\zeta_2}$, $C_{V,D}$ and $Q_{\zeta_1,\zeta_2}^{(\tau)}$
as in \eqref{eq:Vtau}, \eqref{defiv}, \eqref{eq:strip} and \eqref{def:qz12}, respectively. Then
\begin{equation}\label{eq:CCsh}
\int_{\mathbb C} V_\tau(z) \mu_{\zeta_1,\zeta_2}(\dd z)
  =\int_{\mathbb R} Q_{\zeta_1,\zeta_2}^{(\tau)}(u)                         \nu_{\zeta_1,\zeta_2}(\dd u), \quad C_{V_\tau,D_{\zeta_1,\zeta_2}} =C_{Q_{\zeta_1,\zeta_2}^{(\tau)},\mathbb R}
       -\frac14\log\frac{2}{1+\tau}.
\end{equation}
Consequently, we have
\begin{align}
 \ix_\tau(\zeta_1,\zeta_2)
  &=C_{V_\tau,D_{\zeta_1,\zeta_2}}-C_{V_\tau,\mathbb C}
  =C_{Q_{\zeta_1,\zeta_2}^{(\tau)},\mathbb R}-C_{V_\tau^H,\mathbb R},\label{eq:varredu}\\
 C_{V_\tau^H,\mathbb R}& =\frac38+\frac14\log\frac{2}{1+\tau}.\label{eq:EHtau}
\end{align}
\end{lemma}

\begin{proof}
For brevity, we write
$D=D_{\zeta_1,\zeta_2}, Q=Q_{\zeta_1,\zeta_2}^{(\tau)},
 \mu=\mu_{\zeta_1,\zeta_2}, \nu=\nu_{\zeta_1,\zeta_2},
 \eta=\eta_{\zeta_1,\zeta_2}
$ in this proof. By Lemma \ref{le:qStr}, $\nu(\dd u)=\eta(u)\dd u$ has support $[\alpha,\beta]$.
Let $F$ and $F_Q$ denote the constants in \eqref{eq:sCrit} and \eqref{eq:vLog}
for $\mu$ and $\nu$, respectively. By \eqref{defiv} and \eqref{eq:Sigma}, we have
\[
 2C_{V_\tau,D}=F+\int_{\mathbb C}V_\tau\,\dd\mu, \qquad
 2C_{Q,\mathbb R}=F_Q+\int_{\mathbb R}Q\,\dd\nu .
\]
For the first assertion, it is sufficient to prove that $\int_{\mathbb C}V_\tau\dd\mu = \int_{\mathbb R}Q\dd\nu$ and that $F=F_Q-\log\tau_c$, where we recall $\tau_c=\sqrt{2/(1+\tau)}$. In the following, we establish the identities in two parts.

(i) Writing $ x(u)=\max\{\zeta_1,\min\{u/\tau_c,\zeta_2\}\}$, we have $T(u,v)=x(u)+\ii v$ as in \eqref{eq:Tuv}. By \eqref{def:qz12} and \eqref{eq:qDer}, we rewrite for every $u\in\mathbb R$,
\[
 Q(u)=\frac{u^2}{2(1+\tau)}
        +\frac{(u-\tau_c x(u))^2}{2(1-\tau)},\qquad
 Q'(u)=\frac{u}{1+\tau}+\frac{u-\tau_c x(u)}{1-\tau}.
\]
Letting $\gamma=\frac{1-\tau^2}{4}$, straightforward computation yields that
\begin{align*}
 Q(u)-\gamma Q'(u)^2=\frac{\tau_c^2 x(u)^2}{4}
    =\frac{x(u)^2}{2(1+\tau)}=V_\tau(x(u)).
\end{align*}
Since $\mu=T_\#\widetilde\mu$, by Fubini's theorem,
\begin{align*}
 \int_{\mathbb C} V_\tau\dd\mu
 &=\frac{\tau_c}{2\pi(1-\tau)}
    \int_\alpha^\beta\int_{-H(u)}^{H(u)}
       \left(V_\tau(x(u))+\frac{v^2}{2(1-\tau)}\right)\dd v \dd u\\
 % &=\int_\alpha^\beta\left(V_\tau(x(u))+
 %              \frac{H(u)^2}{6(1-\tau)}\right)\eta(u)\dd u\\
 &=\int_\alpha^\beta V_\tau(x(u))\,\nu(\dd u)
      +\frac{\gamma\pi^2}{3}\int_\alpha^\beta\eta(u)^3\dd u .
\end{align*}
Comparing the above two identities, we see that it suffices to prove
\begin{align}\label{eq:Qeta}
     \int_\alpha^\beta Q'(u)^2\,\nu(\dd u)
     =\frac{\pi^2}{3}\int_\alpha^\beta\eta(u)^3\,\dd u .
\end{align}
To this end, we recall from \eqref{eq:sMf} that
\[
 M(w)=\int_\alpha^\beta\frac{\nu(du)}{u-w},\qquad
 f(w)=\tau_c\bigl(w+2\gamma M(w)\bigr),\qquad
 w\in\mathbb C\setminus[\alpha,\beta].
\]
Fix $\varepsilon>0$. Integrate $M(w)^3$ over the positively oriented
boundary of the upper half-disk $D_{R,\eps}=\{w\in \cz: |w-\ii \eps|<R, \Im w>\eps \}$. The integral is zero by Cauchy's theorem.
Since $\nu$ is compactly supported, $M(w)=O(|w|^{-1})$ at infinity.
On the semicircular arc, we have $|w|\ge R$ so that the integral over the arc is
$O(R^{-2})$. Letting $R\to\infty$ yields
$\int_{\mathbb R} M(u+\ii \varepsilon)^3\dd u=0.$ 
By Lemma \ref{le:sM}, $M$ is bounded in the upper half-plane and has continuous
boundary values $M_+$. Also, for $|u|$ large enough,
\[
 |M(u+\ii \varepsilon)|  \leq\int_\alpha^\beta\frac{\nu(\dd t)}{|t-u|}
 \leq\frac{2}{|u|}.
\]
The dominated convergence theorem yields 
$\int_{\mathbb R}M_+(u)^3\dd u=0$.  
Taking imaginary parts on both sides, we obtain
\[
 0=3\pi\int_\alpha^\beta Q'(u)^2\eta(u)\dd u
       -\pi^3\int_\alpha^\beta\eta(u)^3\dd u,
\] 
and \eqref{eq:Qeta} follows.

(ii) For $\rho=\mu$ or $\nu$, we write $\Phi(z;\rho)=\int\log|z-t|\,\rho(\dd t)$
as in Corollary \ref{co:cont}. 
Let $b=x(\beta)$. Then $b\in\operatorname{supp}\mu$ and
$\operatorname{Re}z\le b$ for every $z\in\operatorname{supp}\mu$.
By \eqref{eq:sMap}, $f(w)\to f_+(\beta)=b$ as $w\downarrow\beta$. From \eqref{eq:fext} we know $f'(w)>0$ for real $w>\beta$.
In particular, $f(w)>b$ for all such $w$.  By Lemma \ref{le:sMap}(iv) and \eqref{eq:sRInv}, we find
\[
 f^{-1}(f(w))
 =\lim_{v\downarrow0}f^{-1}(f(w+\ii v))
 =\lim_{v\downarrow0}(w+\ii v)=w.
\]
It follows that
\[
 S(f(w))=\frac{f(w)-\tau_c w}{1-\tau}
         =\frac{2\gamma\tau_c}{1-\tau}M(w)
         =\frac{M(w)}{\tau_c},\qquad w>\beta .
\]
Since $\mu$ is invariant under complex conjugation, $S(s)$ is real
for $s>b$. Differentiation yields that
\[
 \frac{\dd}{\dd s}\Phi(s;\mu)
   =\Re\int_{\mathbb C}\frac{\mu(dz)}{s-z}
   =-S(s),\qquad
 \frac{\dd}{\dd w}\Phi(w;\nu)=-M(w).
\]
Using $f'(w)=\tau_c(1+2\gamma M'(w))$, we conclude that
\begin{align*}
 \frac{\dd}{\dd w}\Phi(f(w);\mu)
 &=-S(f(w))f'(w)=-M(w)\bigl(1+2\gamma M'(w)\bigr)\\
 &=\frac{\dd}{\dd w}\bigl(\Phi(w;\nu)-\gamma M(w)^2\bigr).
\end{align*}
Note that $\Phi(s;\rho)=\log s+O(s^{-1})$ as $s\to+\infty$. Since
$f(w)=\tau_c w+O(w^{-1})$ and $M(w)=O(w^{-1})$, we find
\[
 \Phi(f(w);\mu)=\Phi(w;\nu)-\gamma M(w)^2+\log\tau_c,
 \qquad w>\beta .
\]
By Lemma \eqref{le:sM},  $M(w)\to M_+(\beta)=-Q'(\beta)$ as $w\downarrow\beta$.
Since the logarithmic potentials are continuous, we have
\[
 \Phi(b;\mu)=\Phi(\beta;\nu)-\gamma Q'(\beta)^2+\log\tau_c.
\]
Evaluating the equilibrium equalities \eqref{eq:sCrit} and \eqref{eq:vLog} at
$b$ and $\beta$ respectively, we compute
\begin{align*}
 F&=V_\tau(b)-\Phi(b;\mu)=V_\tau(x(\beta))+\gamma Q'(\beta)^2-\Phi(\beta;\nu)-\log\tau_c\\
  &=Q(\beta)-\Phi(\beta;\nu)-\log\tau_c=F_Q-\log\tau_c.
\end{align*}
The proof of \eqref{eq:CCsh} is complete. Finally, \eqref{eq:varredu} and \eqref{eq:EHtau} follow from the observation that $Q_{-\infty,+\infty}^{(\tau)}(u)=\frac{u^2}{2(1+\tau)}=V_\tau^H(u).$
\end{proof}

To prove Proposition \ref{le:sRate}, we first
establish the following identity for equilibrium measures.
\begin{lemma}
Let $V\in C^1(\mathbb R)$ and suppose that $e^{-V}$ is an
admissible weight on $\mathbb R$. Its equilibrium measure
$\mu_V=\argmin_{\mu\in\mathcal M_1(\mathbb R)}I_{V,\R}(\mu)$ satisfies
\begin{equation}\label{eq:xVp}
\int_{\mathbb R}xV'(x)\,\mu_V(\dd x)=\frac12.
\end{equation}
\end{lemma}

\begin{proof}
For $t>0$, let $\mu_t=(x\mapsto tx)_\#\mu_V$. 
Since $C_{V,\R}=\mathcal E_V(\mu_V)$, \eqref{defiv} gives
\begin{align*}
I_{V,\R}(\mu_t)
=\mathcal E_V(\mu_t)-\mathcal E_V(\mu_V)
=\int_{\mathbb R}[V(tx)-V(x)]\,\mu_V(\dd x)
-\frac12\log t\geq0,
\end{align*}
with equality at $t=1$.
The compact support of $\mu_V$ and the continuity of $V'$
allow differentiation under the integral.
Since $t\mapsto I_{V,\R}(\mu_t)$ is differentiable and attains
its minimum at the interior point $t=1$, we have
$$
0=\left.\frac{\dd}{\dd t}I_{V,\R}(\mu_t)\right|_{t=1}
=\int_{\mathbb R}xV'(x)\,\mu_V(\dd x)-\frac12,
$$
which proves \eqref{eq:xVp}.
\end{proof}

\begin{proof}[Proof of Proposition \ref{le:sRate}]
Substituting \eqref{eq:EHtau} and $\nu_{\zeta_1,\zeta_2}$ from
Lemma~\ref{le:qStr} into \eqref{eq:varredu}, we find
\begin{equation}\label{def:itz}
\mathcal I_\tau(\zeta_1,\zeta_2)
=\mathcal E_{Q_{\zeta_1,\zeta_2}^{(\tau)}}(\nu_{\zeta_1,\zeta_2})-\frac38-\frac14\log\frac{2}{1+\tau}.
\end{equation}
Let us compute the energy of $\nu_{\zeta_1,\zeta_2}$. The identity
$$
Q_{\zeta_1,\zeta_2}^{(\tau)}(x)=\frac12xQ_{\zeta_1,\zeta_2}^{(\tau)\prime}(x)
+\frac{\tau_c}{2(1-\tau)}
\bigl[\zeta_1(\tau_c \zeta_1-x)_+
-\zeta_2(x-\tau_c \zeta_2)_+\bigr]
$$
and equation \eqref{eq:xVp} give
\begin{equation}\label{eq:qmean}
\int Q_{\zeta_1,\zeta_2}^{(\tau)}\dd\nu_{\zeta_1,\zeta_2}
=\frac14+\frac{\tau_c(\zeta_1K_L-\zeta_2K_R)}{2(1-\tau)}.
\end{equation} 
Writing $r(x)=\sqrt{d^2-(x-m)^2}$, we obtain from
\eqref{eq:arAvg} and \eqref{eq:qmom}
\begin{align*}
&F_{Q_{\zeta_1,\zeta_2}^{(\tau)}}
= \frac1\pi\int_\alpha^\beta\frac{Q_{\zeta_1,\zeta_2}^{(\tau)}(x)}{r(x)}\dd x
-\log\frac d2\\
&{}= \frac12-\log\frac d2
+\frac{\tau_c}{2\pi(1-\tau)}
\int_\alpha^\beta
\frac{\zeta_1(\tau_c \zeta_1-x)_+
-\zeta_2(x-\tau_c \zeta_2)_+}{r(x)}\dd x
= \frac12-\log\frac d2
+\frac{\tau_c(\zeta_1D_L-\zeta_2D_R)}{2\pi(1-\tau)},
\end{align*}
where in the last step we used $x=m+d\cos u$.
Finally, \eqref{def:itz}, \eqref{eq:Sigma}, and \eqref{eq:qmean}
yield
\begin{align*}
\mathcal I_\tau(\zeta_1,\zeta_2)
={} & \frac12\left(F_{Q_{\zeta_1,\zeta_2}^{(\tau)}}+\int Q_{\zeta_1,\zeta_2}^{(\tau)}\dd\nu_{\zeta_1,\zeta_2}\right)
-\frac38-\frac14\log\frac2{1+\tau}\\
={} & \frac14\log\frac{2(1+\tau)}{d^2}
+\frac{\tau_c\bigl[\zeta_1(D_L+\pi K_L)-\zeta_2(D_R+\pi K_R)\bigr]}
{4\pi(1-\tau)},
\end{align*}
which proves \eqref{eq:sRate}.

For (i), take $(\zeta_1,\zeta_2)=(-\infty,\zeta)$ in \eqref{eq:sRate}. Then
$$
\mathcal I_\tau(-\infty,\zeta)
=\frac14\log\frac{2(1+\tau)}{d^2}
-\frac{\tau_c\zeta}{4\pi(1-\tau)}(D_R+\pi K_R).
$$
If $\zeta\leq-\zeta_c$, Lemma~\ref{le:qStr} gives
$$
m=\frac{\zeta}{\tau_c},\qquad d=\sqrt{1-\tau^2},\qquad
\theta_1=\theta_2=\pi.
$$
In this case $\tau_c\zeta\leq\alpha$ and $\nu_{-\infty,\zeta}$ is
symmetric about $m$ by \eqref{eq:qden}. Hence
$$
K_R=\int_\alpha^\beta(x-\tau_c\zeta)\,\nu_{-\infty,\zeta}(\dd x)
=m-\tau_c\zeta=\frac{D_R}{\pi}=-\frac{1-\tau}{2}\tau_c\zeta,
$$
and
$$
\mathcal I_\tau(-\infty,\zeta)
=\frac14\log\frac{2(1+\tau)}{1-\tau^2}
-\frac{\tau_c\zeta(m-\tau_c\zeta)}{2(1-\tau)}
=\frac14\log\frac{2}{1-\tau}+\frac{\zeta^2}{2(1+\tau)}.
$$

For $-\zeta_c<\zeta<1+\tau$, Lemma~\ref{le:qStr} gives
$(\theta_1,\theta_2)=(\pi,\theta)$ and $d=d_\tau(\theta)$ with
$\theta=\theta(\zeta)\in(0,\pi)$. Since
$\tau_c\zeta=m+d\cos\theta$, we have $D_R=dA(\theta)$.
Putting $x=m+d\cos u$ in \eqref{eq:qden} and integrating the
logarithmic term by parts using \eqref{eq:dlog}, we obtain
\begin{align}
K_R
&=\int_{\tau_c\zeta}^{\beta}(x-\tau_c\zeta)\,
  \eta_{-\infty,\zeta}(x)\,\dd x \notag\\
&=d^2\int_0^\theta(\cos u-\cos\theta)
  \eta_{-\infty,\zeta}(m+d\cos u)\sin u\,\dd u \notag\\
&=\frac{d^3}{\pi^2(1-\tau)}\int_0^\theta(\cos u-\cos\theta)
  \left[\left(\frac{\pi(1-\tau)}{1+\tau}+\theta\right)\sin^2u
  +\frac{\sin\theta}{3}(\cos u-\cos\theta)\right]\dd u \notag\\
&=\frac d\pi\left(A(\theta)
  -\frac{\pi(1-\tau)\sin^3\theta}{3D_\tau(\theta)}\right).
  \label{eq:sKR}
\end{align}
Substituting $D_R$ and $K_R$ into \eqref{eq:sRate} proves (i) for $\zeta<1+\tau$.

At $\zeta=1+\tau$, Lemma~\ref{le:qStr} gives $m=0$,
$d^2=2(1+\tau)$ and $(\theta_1,\theta_2)=(\pi,0)$. Hence $\mathcal I_\tau(-\infty,\zeta)=\mathcal I_\tau(-\zeta,\zeta)=0$.

Let $0<\zeta<1+\tau$.
Since $Q_{-\zeta,\zeta}^{(\tau)}$ is even, $\nu_{-\zeta,\zeta}$ is
symmetric. It follows that $m=0$ and $[\alpha,\beta]=[-d,d]$.
By \eqref{eq:thetaj}, $(\theta_1,\theta_2)=(\pi-\theta,\theta)$
for some $\theta\in[0,\pi/2)$.
The second equation in \eqref{eq:qends} reduces to
$$
1=\frac{d^2}{2(1+\tau)}
+\frac{d^2}{\pi(1-\tau)}(\theta-\sin\theta\cos\theta)
=\frac{d^2\widehat D_\tau(\theta)}{2\pi(1-\tau^2)}.
$$
Thus
$$
d^2=\frac{2\pi(1-\tau^2)}{\widehat D_\tau(\theta)},\qquad
\zeta=\frac{d\cos\theta}{\tau_c}
=(1+\tau)\cos\theta\sqrt{\frac{\pi(1-\tau)}{\widehat D_\tau(\theta)}}.
$$
Since $\widehat D_\tau'(\theta)=4(1+\tau)\sin^2\theta>0$ on $(0,\pi/2)$, the right-hand side of \eqref{eq:thjtau} decreases strictly from $1+\tau$ to $0$ on $[0,\pi/2]$. 

By symmetry, $K_L=K_R$ and $D_L=D_R=d(\sin\theta-\theta\cos\theta)=dA(\theta)$.
Thus \eqref{eq:sRate} reduces to
$$
\mathcal I_\tau(-\zeta,\zeta)
=\frac14\log\frac{2(1+\tau)}{d^2}
-\frac{\tau_c\zeta}{2\pi(1-\tau)}(D_R+\pi K_R).
$$
It remains to compute $K_R$. Setting $x=d\cos u$
and using \eqref{eq:qden}, we obtain
\begin{align*}
\frac{K_R}{d^3}
={}&\frac1{d^3}\int_{d\cos\theta}^d(x-d\cos\theta)
      \eta_{-\zeta,\zeta}(x)\,\dd x\\ 
={}&\left(\frac1{\pi(1+\tau)}+\frac{2\theta}{\pi^2(1-\tau)}\right)
\int_0^\theta(\cos u-\cos\theta)\sin^2u\,\dd u
+\frac{J_R+J_L}{\pi^2(1-\tau)},
\end{align*}
where the two logarithmic terms give
\begin{align*}
J_R={}&\int_0^\theta(\cos u-\cos\theta)^2\sin u
\log\frac{\sin((\theta+u)/2)}{\sin((\theta-u)/2)}\,\dd u,\\ 
J_L={}&-\int_0^\theta(\cos^2u-\cos^2\theta)\sin u
\log\frac{\cos((\theta-u)/2)}{\cos((\theta+u)/2)}\,\dd u.
\end{align*}
Integrating by parts therefore yields
$$
J_R=\frac{\sin\theta}{3}\int_0^\theta(\cos u-\cos\theta)^2\,\dd u
$$
and
$$
J_L=-\frac{\sin\theta}{3}\int_0^\theta
(\cos u-\cos\theta)^2\frac{\cos u+2\cos\theta}{\cos u+\cos\theta}\,\dd u.
$$
By \eqref{eq:dlog} with $\phi=\pi-\theta$, we have
$$
\int_0^\theta\frac{\dd u}{\cos u+\cos\theta}
=\frac1{\sin\theta}\left[\log\frac{\cos((\theta-u)/2)}{\cos((\theta+u)/2)}\right]_0^\theta
=-\frac{\log(\cos\theta)}{\sin\theta}.
$$
It follows that
\begin{align*}
J_R+J_L
={}&-\frac{\sin\theta\cos\theta}{3}\int_0^\theta
\frac{(\cos u-\cos\theta)^2}{\cos u+\cos\theta}\,\dd u\\ 
={}&-\frac{\sin\theta\cos\theta}{3}\int_0^\theta
\left(\cos u-3\cos\theta+\frac{4\cos^2\theta}{\cos u+\cos\theta}\right)\dd u\\ 
={}&\frac{-\sin^2\theta\cos\theta+3\theta\sin\theta\cos^2\theta
+4\cos^3\theta\log(\cos\theta)}{3}
=\frac{E(\theta)}3.
\end{align*}
Evaluating the remaining integral in $K_R$, we obtain
$$
\frac{K_R}{d^3}
=\left(\frac1{\pi(1+\tau)}+\frac{2\theta}{\pi^2(1-\tau)}\right)
\frac{3A(\theta)-\sin^3\theta}{6}
+\frac{E(\theta)}{3\pi^2(1-\tau)}.
$$
Substituting these identities into \eqref{eq:sRate} and using
$$
\frac{2(1+\tau)}{d^2}=\frac{\widehat D_\tau(\theta)}{\pi(1-\tau)},\qquad
\frac{\tau_c d}{2\pi(1-\tau)}
=\frac1{\sqrt{\pi(1-\tau)\widehat D_\tau(\theta)}}
$$
gives (ii).

For (iii), using $V_{-\tau}(\ii y)=V_\tau^H(y)$ and $|\ii y-\ii y'|=|y-y'|$, \eqref{eq:IV-E} and \eqref{eq:EHtau} give
\[
\mathcal I_{-\tau}(0,0)
=C_{V_{-\tau},\ii\R}-C_{V_{-\tau},\C}
=C_{V_\tau^H,\R}-\frac38
=\frac14\log\frac2{1+\tau}.\qedhere
\]
\end{proof}

\begin{proof}[Proof of Corollary~\ref{co:crit}]
(i) By Lemma~\ref{le:qStr} and \eqref{eq:qden}, for a.e.\ $x\in\R$,
$$
\eta_{\zeta_1',\zeta_2'}(x)\to\eta_{\zeta_1,\zeta_2}(x)
\qquad\text{as }(\zeta_1',\zeta_2')\to(\zeta_1,\zeta_2).
$$
It follows from \eqref{eq:etaR} and dominated convergence that $\|\eta_{\zeta_1',\zeta_2'}-\eta_{\zeta_1,\zeta_2}\|_{L^1(\R)}\to0.$
For $0<|h|<\zeta_2-\zeta_1$, the variational formula \eqref{eq:varredu} gives
\begin{align}\label{eq:varq}
\int\bigl(Q_{\zeta_1+h,\zeta_2}^{(\tau)}-Q_{\zeta_1,\zeta_2}^{(\tau)}\bigr)
\,\dd\nu_{\zeta_1+h,\zeta_2}
\leq{}&\mathcal I_\tau(\zeta_1+h,\zeta_2)-\mathcal I_\tau(\zeta_1,\zeta_2)\\*
\leq{}&\int\bigl(Q_{\zeta_1+h,\zeta_2}^{(\tau)}-Q_{\zeta_1,\zeta_2}^{(\tau)}\bigr)
\,\dd\nu_{\zeta_1,\zeta_2}.\notag
\end{align}
Since $\partial_{\zeta_1}Q_{\zeta_1,\zeta_2}^{(\tau)}(x)=\frac{\tau_c}{1-\tau}(\tau_c\zeta_1-x)_+$
and $|a_+-b_+|\leq|a-b|$, we have
\begin{align}\label{eq:qDiff}
&\sup_{x\in\R}\left|
\frac{Q_{\zeta_1+h,\zeta_2}^{(\tau)}(x)-Q_{\zeta_1,\zeta_2}^{(\tau)}(x)}h
-\frac{\tau_c}{1-\tau}(\tau_c\zeta_1-x)_+\right|\notag\\*
\leq{}&\frac{\tau_c}{1-\tau}\int_0^1\sup_{x\in\R}
\bigl|(\tau_c(\zeta_1+th)-x)_+-(\tau_c\zeta_1-x)_+\bigr|\,\dd t
\leq\frac{\tau_c^2|h|}{2(1-\tau)}.
\end{align}
By Lemma~\ref{le:qStr}, there is a compact interval $K$ such that
$\supp\nu_{\zeta_1+h,\zeta_2}\subset K$ for all sufficiently small $|h|$.
By \eqref{eq:qDiff}, for $\nu\in\{\nu_{\zeta_1,\zeta_2},\nu_{\zeta_1+h,\zeta_2}\}$,
\begin{align*}
&\left|\int_\R
\frac{Q_{\zeta_1+h,\zeta_2}^{(\tau)}-Q_{\zeta_1,\zeta_2}^{(\tau)}}h\,\dd\nu
-\frac{\tau_c}{1-\tau}\int_\R(\tau_c\zeta_1-x)_+\,\nu_{\zeta_1,\zeta_2}(\dd x)\right|\\*
\leq{}&\frac{\tau_c^2|h|}{2(1-\tau)}
+\frac{\tau_c}{1-\tau}\sup_{x\in K}(\tau_c\zeta_1-x)_+
\|\eta_{\zeta_1+h,\zeta_2}-\eta_{\zeta_1,\zeta_2}\|_{L^1(\R)}
\longrightarrow0.
\end{align*}
Dividing \eqref{eq:varq} by $h$ and letting $h\to0$, we obtain, for $j=1$,
\begin{equation}\label{eq:dI}
\partial_{\zeta_j}\mathcal I_\tau
=\int\partial_{\zeta_j}Q_{\zeta_1,\zeta_2}^{(\tau)}\,\dd\nu_{\zeta_1,\zeta_2}
=\frac{\tau_c}{1-\tau}\int_{I_j}(\tau_c\zeta_j-x)
\eta_{\zeta_1,\zeta_2}(x)\,\dd x,\qquad j=1,2.
\end{equation}
The case $j=2$ follows by the same argument with $\zeta_1$ fixed and $\zeta_2$ varying.
The $L^1$ continuity of the densities and the continuity of $\alpha$ and $\beta$ imply that $\mathcal I_\tau\in C^1$.

To compute the mixed derivatives of $\mathcal I_\tau$, we use
\eqref{eq:etaPV} for $\alpha<x<\beta$.
For fixed $x$, denote the right-hand side with independent endpoints
$a<x<b$ by $F(a,b)$. Keeping $Q_{\zeta_1,\zeta_2}^{(\tau)\prime}$ fixed,
we have for $\gamma\in\{a,b\}$,
$$
\frac1{y-x}\partial_\gamma
\sqrt{\frac{(y-a)(b-y)}{(x-a)(b-x)}}
=\frac{a+b-\gamma-y}
{2(x-\gamma)\sqrt{(x-a)(b-x)}\sqrt{(y-a)(b-y)}}.
$$
The differentiated integrand is continuous at $y=x$ and bounded by $C/\sqrt{(y-a)(b-y)}$. We first differentiate the principal value integral over $[a+\varepsilon,b-\varepsilon]$.
Letting $\varepsilon\downarrow0$, the dominated convergence theorem implies that
$$
2(x-\gamma)\sqrt{(x-a)(b-x)}\,\partial_\gamma F(a,b)
=\pi+\int_a^b
\frac{(a+b-\gamma-y)Q_{\zeta_1,\zeta_2}^{(\tau)\prime}(y)}
{\sqrt{(y-a)(b-y)}}\,\dd y.
$$
By \eqref{eq:qmom}, we have
\begin{equation}\label{eq:etaEnd}
\partial_aF(\alpha,\beta)=\partial_bF(\alpha,\beta)=0.
\end{equation}
Let $\{j,k\}=\{1,2\}$ and $x\in I_j^\circ$. By \eqref{eq:qDer},
$\partial_{\zeta_k}Q_{\zeta_1,\zeta_2}^{(\tau)\prime}
=-\frac{\tau_c}{1-\tau}\mathbf1_{I_k}$ a.e.\ on $[\alpha,\beta]$, and
$|y-x|\geq\tau_c(\zeta_2-\zeta_1)$ for $y\in I_k$. Differentiating
\eqref{eq:etaPV} in $\zeta_k$ and using \eqref{eq:etaEnd}, we get
\begin{align}\label{eq:etaMix}
\pi^2\partial_{\zeta_k}\eta_{\zeta_1,\zeta_2}(x)
={}&\partial_aF(\alpha,\beta)\,\partial_{\zeta_k}\alpha
+\partial_bF(\alpha,\beta)\,\partial_{\zeta_k}\beta
+\int_\alpha^\beta\frac{\partial_{\zeta_k}Q_{\zeta_1,\zeta_2}^{(\tau)\prime}(y)}{y-x}
\sqrt{\frac{(y-\alpha)(\beta-y)}{(x-\alpha)(\beta-x)}}\,\dd y\notag\\*
={}&-\frac{\tau_c}{1-\tau}
\int_{I_k}\frac1{y-x}
\sqrt{\frac{(y-\alpha)(\beta-y)}{(x-\alpha)(\beta-x)}}\,\dd y
=O\!\left(\frac1{\sqrt{(x-\alpha)(\beta-x)}}\right),
\end{align}
locally uniformly in $(\zeta_1,\zeta_2)$.
We next differentiate \eqref{eq:dI} in $\zeta_k$. Consider $(j,k)=(1,2)$; the case $(j,k)=(2,1)$
follows by the same argument. Fix $\zeta_1$ and, for $s>\zeta_1$, let $[\alpha(s),\beta(s)]=\supp\nu_{\zeta_1,s}$
and $I_1(s)=[\alpha(s),\beta(s)]\cap(-\infty,\tau_c\zeta_1]$.
Since $\eta_{\zeta_1,s}=0$ outside $(\alpha(s),\beta(s))$, \eqref{eq:dI} gives, for small $h>0$,
\begin{equation}\label{eq:mixInc}
\partial_{\zeta_1}\mathcal I_\tau(\zeta_1,\zeta_2+h)
-\partial_{\zeta_1}\mathcal I_\tau(\zeta_1,\zeta_2)
=\frac{\tau_c}{1-\tau}\int_{-\infty}^{\tau_c\zeta_1}(\tau_c\zeta_1-x)
\bigl[\eta_{\zeta_1,\zeta_2+h}(x)-\eta_{\zeta_1,\zeta_2}(x)\bigr]\,\dd x.
\end{equation}
Let $x<\tau_c\zeta_1$. By \eqref{eq:qden}, \eqref{eq:etaR} and the continuity of $\alpha(s)$ and
$\beta(s)$, the function $s\mapsto\eta_{\zeta_1,s}(x)$ is continuous. By \eqref{eq:etaMix}, it is $C^1$ on
the open set $\{s:\alpha(s)<x<\beta(s)\}$, and it vanishes on the complement of this set.
Moreover, \eqref{eq:etaMix} and Fubini's theorem give
$$
\int_{-\infty}^{\tau_c\zeta_1}\int_{\zeta_2}^{\zeta_2+h}
\mathbf1_{\{\alpha(s)<x<\beta(s)\}}|\partial_s\eta_{\zeta_1,s}(x)|\,\dd s\,\dd x
\leq C\int_{\zeta_2}^{\zeta_2+h}\int_{\alpha(s)}^{\beta(s)}
\frac{\dd x}{\sqrt{(x-\alpha(s))(\beta(s)-x)}}\,\dd s=C\pi h.
$$
Applying the fundamental theorem of calculus on each component of $\{s\in(\zeta_2,\zeta_2+h):\alpha(s)<x<\beta(s)\}$,
we get, for a.e.\ $x<\tau_c\zeta_1$,
$$
\eta_{\zeta_1,\zeta_2+h}(x)-\eta_{\zeta_1,\zeta_2}(x)
=\int_{\zeta_2}^{\zeta_2+h}\mathbf1_{\{\alpha(s)<x<\beta(s)\}}\,
\partial_s\eta_{\zeta_1,s}(x)\,\dd s.
$$
Substituting this into \eqref{eq:mixInc} and using Fubini's theorem, we obtain
\begin{equation}\label{eq:mixInt}
\partial_{\zeta_1}\mathcal I_\tau(\zeta_1,\zeta_2+h)
-\partial_{\zeta_1}\mathcal I_\tau(\zeta_1,\zeta_2)
=\frac{\tau_c}{1-\tau}\int_{\zeta_2}^{\zeta_2+h}
\int_{I_1(s)}(\tau_c\zeta_1-x)\,
\partial_s\eta_{\zeta_1,s}(x)\,\dd x\,\dd s.
\end{equation}
The same formula holds for small $h<0$.

We show that the inner integral in \eqref{eq:mixInt} is continuous in $s$. Let
$\Theta_1=(\theta_1,\pi)$ and $\Theta_2=(0,\theta_2)$. By \eqref{eq:etaMix} and the substitution
$x=m+d\cos u$, $y=m+d\cos t$,
\begin{align}\label{eq:mixTrig}
\int_{I_j}(\tau_c\zeta_j-x)\,\partial_{\zeta_k}\eta_{\zeta_1,\zeta_2}(x)\,\dd x
={}&-\frac{\tau_c}{\pi^2(1-\tau)}\int_{I_j}\int_{I_k}\frac{\tau_c\zeta_j-x}{y-x}
\sqrt{\frac{(y-\alpha)(\beta-y)}{(x-\alpha)(\beta-x)}}\,\dd y\,\dd x\notag\\*
={}&-\frac{\tau_c}{\pi^2(1-\tau)}\int_{\Theta_j}\int_{\Theta_k}
\frac{\tau_c\zeta_j-m-d\cos u}{d(\cos t-\cos u)}\,d^2\sin^2t\,\dd t\,\dd u.
\end{align}
For $x\in I_j^\circ$ and $y\in I_k^\circ$, $\tau_c\zeta_j$ lies between $x$ and $y$, and hence
$$
0<\frac{\tau_c\zeta_j-x}{y-x}
=\frac{\tau_c\zeta_j-m-d\cos u}{d(\cos t-\cos u)}<1.
$$
Thus the last integrand in \eqref{eq:mixTrig} is bounded by $d^2$. Since $m,d,\theta_1$ and $\theta_2$ are continuous
in $(\zeta_1,\zeta_2)$, dominated convergence shows that \eqref{eq:mixTrig} is continuous in $(\zeta_1,\zeta_2)$.
Dividing \eqref{eq:mixInt} by $h$ and letting $h\to0$, we conclude that
\begin{equation}\label{eq:mix}
\partial_{\zeta_k}\partial_{\zeta_j}\mathcal I_\tau
=-\frac{\tau_c^2}{\pi^2(1-\tau)^2}
\int_{I_j}\int_{I_k}\frac{\tau_c\zeta_j-x}{y-x}
\sqrt{\frac{(y-\alpha)(\beta-y)}{(x-\alpha)(\beta-x)}}\,\dd y\,\dd x\leq0
\end{equation}
is continuous. Since the integrand is positive on $I_j^\circ\times I_k^\circ$,
$$
\partial_{\zeta_1}\partial_{\zeta_2}\mathcal I_\tau<0
\ \Longleftrightarrow\ |I_1|\,|I_2|>0
\ \Longleftrightarrow\
\alpha<\tau_c\zeta_1<\tau_c\zeta_2<\beta.
$$

By translation invariance of $\Sigma$,
$x\mapsto\eta_{\zeta_1+h,\zeta_2+h}(x+\tau_ch)$ is the equilibrium density for
$$
Q_{\zeta_1+h,\zeta_2+h}^{(\tau)}(x+\tau_ch)
=Q_{\zeta_1,\zeta_2}^{(\tau)}(x)
+\frac{\tau_ch}{1+\tau}x+\frac{\tau_c^2h^2}{2(1+\tau)}.
$$
By \eqref{eq:etaPV}, \eqref{eq:etaEnd} and the Stieltjes transform of the semicircle law,
for $\alpha<x<\beta$,
\begin{align*}
\left.\frac{\dd}{\dd h}\eta_{\zeta_1+h,\zeta_2+h}(x+\tau_ch)\right|_{h=0}
={}&\frac{\tau_c}{\pi^2(1+\tau)\sqrt{(x-\alpha)(\beta-x)}}
\pv\int_\alpha^\beta\frac{\sqrt{(y-\alpha)(\beta-y)}}{y-x}\,\dd y\\
={}&\frac{\tau_c}{\pi(1+\tau)}
\frac{\dd}{\dd x}\sqrt{(x-\alpha)(\beta-x)}.
\end{align*}
Changing variables $x\mapsto x+\tau_ch$ in \eqref{eq:dI}
and arguing as above, we obtain
\begin{align*}
\left.\frac{\dd}{\dd h}\partial_{\zeta_j}\mathcal I_\tau
(\zeta_1+h,\zeta_2+h)\right|_{h=0}
={}&\frac{\tau_c^2}{\pi(1-\tau^2)}
\int_{I_j}(\tau_c\zeta_j-x)
\frac{\dd}{\dd x}\sqrt{(x-\alpha)(\beta-x)}\,\dd x\\
={}&\frac{\tau_c^2}{\pi(1-\tau^2)}
\int_{I_j}\sqrt{(x-\alpha)(\beta-x)}\,\dd x,
\end{align*}
since $(\tau_c\zeta_j-x)\sqrt{(x-\alpha)(\beta-x)}=0$ at both endpoints of $I_j$.
The right-hand side and \eqref{eq:mix} are continuous in $(\zeta_1,\zeta_2)$.
Each $\partial_{\zeta_j}\mathcal I_\tau$ therefore has continuous
derivatives in two linearly independent directions.
Thus $\mathcal I_\tau\in C^2$, and
\begin{equation}\label{eq:hessRow}
\sum_{k=1}^2\partial_{\zeta_j}\partial_{\zeta_k}\mathcal I_\tau
=\frac{\tau_c^2}{\pi(1-\tau^2)}
\int_{I_j}\sqrt{(x-\alpha)(\beta-x)}\,\dd x,\qquad j=1,2.
\end{equation}
The symmetry of the Hessian and \eqref{eq:hessRow} give \eqref{eq:hess}. For $v=(v_1,v_2)\in\R^2$,
$$
v^{\mathsf T}\nabla^2\mathcal I_\tau v
=\sum_{j=1}^2v_j^2\sum_{k=1}^2\partial_{\zeta_j}\partial_{\zeta_k}\mathcal I_\tau
-(v_1-v_2)^2\partial_{\zeta_1}\partial_{\zeta_2}\mathcal I_\tau\geq0.
$$
Since $\{\zeta_1<\zeta_2\}$ is convex, $\mathcal I_\tau$ is convex.
By \eqref{eq:hessRow}, $\sum_{k=1}^2\partial_{\zeta_j}\partial_{\zeta_k}\mathcal I_\tau>0$
if and only if $|I_j|>0$. Thus $\nabla^2\mathcal I_\tau$ is positive definite if $|I_1||I_2|>0$.
If $|I_1||I_2|=0$, then $\partial_{\zeta_1}\partial_{\zeta_2}\mathcal I_\tau=0$, and
$\partial_{\zeta_j}^2\mathcal I_\tau>0$ if and only if $|I_j|>0$. Hence
$$
\operatorname{rank}(\nabla^2\mathcal I_\tau)
=\#\{j:|I_j|>0\}
=\mathbf1_{\{\tau_c\zeta_1>\alpha\}}+
\mathbf1_{\{\tau_c\zeta_2<\beta\}}.
$$

(ii) By \eqref{eq:zder}, the map in \eqref{eq:egezt} is real analytic
with negative derivative on $(0,\pi)$. By the inverse function theorem
and \eqref{eq:singleRate}, $\mathcal I_\tau(-\infty,\cdot)$ is real analytic
on $(-\zeta_c,1+\tau)$. On the two outer intervals the rate is quadratic
and zero, respectively.

By Cases~1, 3 and~4 of Lemma~\ref{le:qStr} and \eqref{eq:sRate},
for each $\zeta\in\R$ and sufficiently negative $\zeta_1$,
$$
\nu_{\zeta_1,s}=\nu_{-\infty,s},\qquad
\mathcal I_\tau(\zeta_1,s)=\mathcal I_\tau(-\infty,s),\qquad I_1=\varnothing
$$
for all $s$ near $\zeta$. Hence $\mathcal I_\tau(-\infty,\cdot)\in C^2(\R)$
by (i).

Fix $-\zeta_c<\zeta<1+\tau$. By \eqref{eq:dI}, \eqref{eq:sKR} and \eqref{eq:egezt},
\begin{align}
\partial_\zeta\mathcal I_\tau(-\infty,\zeta)
={}&-\frac{\tau_c}{1-\tau}
\int_\alpha^\beta(x-\tau_c\zeta)_+\,\nu_{-\infty,\zeta}(\dd x)\notag\\
={}&\frac{2\zeta}{(1+\tau)^2}
\left(1-\frac{\pi(1-\tau)}{D_\tau(\theta)}\right)
-\frac{4\sqrt{\pi(1-\tau)}\sin^3\theta}{3D_\tau(\theta)^{3/2}}.\label{eq:singleSlope}
\end{align}
Since $I_1=\varnothing$, the mixed derivative vanishes.
By \eqref{eq:hessRow} with $j=2$ and $x=m+d\cos t$,
$$
\partial_\zeta^2\mathcal I_\tau(-\infty,\zeta)
=\frac{\tau_c^2}{\pi(1-\tau^2)}
\int_{\tau_c\zeta}^\beta\sqrt{(x-\alpha)(\beta-x)}\,\dd x
=\frac{\tau_c^2d_\tau(\theta)^2}{\pi(1-\tau^2)}
\int_0^\theta\sin^2t\,\dd t.
$$
Hence
\begin{equation}\label{eq:curv}
\partial_\zeta^2\mathcal I_\tau(-\infty,\zeta)
=\begin{cases}
1/(1+\tau),&\zeta\leq-\zeta_c,\\
\dfrac{2(\theta-\sin\theta\cos\theta)}{(1+\tau)D_\tau(\theta)},
&-\zeta_c<\zeta<1+\tau,\\
0,&\zeta\geq1+\tau.
\end{cases}
\end{equation}
By \eqref{eq:zder}, $-\sin\theta\,\frac{\dd\theta}{\dd\zeta}\asymp1$ for $0<\theta<\pi$, and hence
\begin{equation}\label{eq:third}
-\partial_\zeta^3\mathcal I_\tau(-\infty,\zeta)
=-\frac{4\pi(1-\tau)\sin^2\theta}{(1+\tau)D_\tau(\theta)^2}
\frac{\dd\theta}{\dd\zeta}\asymp\sin\theta,\qquad -\zeta_c<\zeta<1+\tau.
\end{equation}
Since $\sin\theta\to0$ as $\zeta\downarrow-\zeta_c$ or $\zeta\uparrow1+\tau$, and
$\partial_\zeta^3\mathcal I_\tau(-\infty,\zeta)=0$ for $\zeta<-\zeta_c$ and $\zeta>1+\tau$,
we get $\mathcal I_\tau(-\infty,\cdot)\in C^3(\R)$.

Taylor expansion of \eqref{eq:egezt} gives, as $\delta\downarrow0$,
$$
\theta=\sqrt{\frac{2\delta}{1+\tau}}+O(\delta)
\text{  for  }\zeta=1+\tau-\delta,\text{   and   }
\pi-\theta=\sqrt{\frac{2\delta}{\zeta_c}}+O(\delta)
\text{  for  } \zeta=-\zeta_c+\delta.
$$
By \eqref{eq:third}, $-\partial_\zeta^3\mathcal I_\tau(-\infty,\zeta)\asymp\delta^{1/2}$ in both cases.
Hence $\partial_\zeta^3\mathcal I_\tau(-\infty,\cdot)$ is not differentiable at $-\zeta_c$ or $1+\tau$,
and $\mathcal I_\tau(-\infty,\cdot)$ is not $C^4$ there.
Substituting these expansions into \eqref{eq:curv}, we get
\begin{align*}
\partial_\delta^2\mathcal I_\tau(-\infty,-\zeta_c+\delta)
={}&\frac1{1+\tau}-\frac{1-\tau}{3\pi(1+\tau)}
\left(\frac{2\delta}{\zeta_c}\right)^{3/2}+O(\delta^2),\\
\partial_\delta^2\mathcal I_\tau(-\infty,1+\tau-\delta)
={}&\frac4{3\pi(1-\tau^2)}
\left(\frac{2\delta}{1+\tau}\right)^{3/2}+O(\delta^2).
\end{align*}
By \eqref{eq:singleRate} and \eqref{eq:singleSlope}, we have
\begin{align*}
&\mathcal I_\tau(-\infty,-\zeta_c)=\frac{\zeta_c^2}{2(1+\tau)}+\frac14\log\frac2{1-\tau},
\qquad
\partial_\zeta\mathcal I_\tau(-\infty,-\zeta_c)=-\frac{\zeta_c}{1+\tau},\\
&\mathcal I_\tau(-\infty,1+\tau)=\partial_\zeta\mathcal I_\tau(-\infty,1+\tau)=0.
\end{align*}
Integrating twice and using
$\int_0^\delta(\delta-s)s^{3/2}\,\dd s=\frac4{35}\delta^{7/2}$, we obtain
\eqref{eq:crit} and \eqref{eq:critR}.
\end{proof}

\begin{proof}[Proof of Corollary \ref{co:cont}]
    Recalling the definition \eqref{defiv}, we have $K_\tau(x)=\ex_\tau(\mu_x)-\frac38$. Integrating the equality in the equilibrium condition \eqref{eq:sCrit}, we find
    \[
    F_x=2\ex_\tau(\mu_x)- \int V_\tau(z)\mu_x(\dd z),
    \]
    where we wrote the constant $F_x$ to emphasize its dependence on $x$.
    Since $x\in \supp \mu_x$, evaluating \eqref{eq:sCrit} at $z=x$ yields
    \begin{align}\label{eq:PhiVF}
        \Phi(x;\mu_x)= V_\tau(x)-F_x=\frac{x^2}{2(1+\tau)} +\int V_\tau(z)\mu_x(\dd z) -2 K_\tau(x) -\frac34. 
    \end{align}
    To connect the integral with the rate function, we consider the push-forward measure $(T_t)_{\#}\mu_x$ for the dilation $T_t(z)=tz$, $t>0,z\in\cz$. Since $(T_t)_{\#}\mu_x$ is supported on $D_{-\8,tx}$, we have 
    \begin{align*}
        \ex_\tau(\mu_{tx})\le \ex_\tau((T_t)_{\#}\mu_x) =t^2 \int V_\tau \dd\mu_x -\frac12\Sigma(\mu_x)-\frac12 \log t.
    \end{align*}
    It follows that
    \begin{align*}
        K_\tau(tx)\le K_\tau(x) +(t^2-1) \int V_\tau \dd \mu_x -\frac12\log t.
    \end{align*}
    Define $\phi(t)=(t^2-1) \int V_\tau \dd \mu_x -\frac12\log t -K_\tau(tx) +K_\tau(x)$. Then $\phi(1)=0$, $\phi(t)\ge0$ for $t>0$. By Corollary \ref{co:crit}, $K_\tau\in C^3(\rz)$. Therefore,
    \begin{align*}
        \phi'(1)=2 \int V_\tau\dd \mu_x -\frac12-x K_\tau'(x) = 0.
    \end{align*}
    Plugging into \eqref{eq:PhiVF}, we obtain the desired identity \eqref{eq:PhiKK}. 
    
    Since $K_\tau(x)=0$ for $x\ge 1+\tau$ and $K_\tau'$ is continuous, we find $K_\tau(1+\tau) =K_\tau'(1+\tau) =0$.  Taking the limit in \eqref{eq:PhiKK} gives $\lim_{x\uparrow 1+\tau} \Phi(x;\mu_x)=\frac\tau2$. Noting that the dilation argument in the last paragraph still holds at $x=1+\tau$, we have $\int V_\tau \dd \mu_\tau=\frac14$. Using \eqref{eq:sCrit} again at $z=1+\tau$ with $\mu_\tau$, we find $F_{1+\tau}=2\ex_\tau(\mu_\tau)-\frac14$. It follows from $\ex_\tau(\mu_\tau) =\frac38$ that
    \[
    \Phi(1+\tau;\mu_\tau)=\frac{1+\tau}{2} -\frac12=\frac{\tau}{2}.
    \]
    By Lemma \ref{le:sPush}, the logarithmic potential $\Phi(x;\mu_\tau)$ is continuous, and we conclude \eqref{eq:bfk23}.
\end{proof}

\appendix

\section{Auxiliary results}

\subsection{Integral formulas and Gaussian tail bounds}\label{app:formulas}
We first recall the Cauchy--Pompeiu and Cauchy--Green formulas used to derive \eqref{eq:sArea} in the proof of Lemma~\ref{le:sS}.

\begin{lemma}[Cauchy--Pompeiu formula]\label{le:CPr}
Let $\Omega\subset\C$ be a bounded Jordan domain with rectifiable,
positively oriented boundary. If $\varphi\in C^1(U;\C)$ for some open
neighborhood $U$ of $\overline\Omega$, then for $z\in\Omega$,
\begin{equation}
\varphi(z)=\frac1{2\pi\ii}\int_{\partial\Omega}
\frac{\varphi(w)}{w-z}\,\dd w
-\frac1\pi\int_\Omega\frac{\partial_{\bar w}\varphi(w)}{w-z}\,\dd^2w,
\end{equation}
where $\partial_{\bar w}=\frac12(\partial_x+\ii\partial_y)$.
\end{lemma}

\begin{proof}
Smooth approximation in $C^1$ on compact subsets of $U$ gives
$\varphi\in B^1(U;\C)$. The formula follows from
\cite{BD09}*{Theorem~10, p.~217} with $X=\C$.
\end{proof}

\begin{lemma}[Cauchy--Green formula]\label{le:CGr}
Let $\Omega\subset\mathbb C$ be a bounded Jordan domain whose boundary
is rectifiable and positively oriented. Let $U$ be an open
neighborhood of $\overline\Omega$ and let $h\in C^1(U;\mathbb C)$.
Then
\begin{equation}
\int_{\partial\Omega}h(w)\dd w
=2\ii\int_\Omega\partial_{\bar w}h(w)\dd^2w.
\end{equation}
\end{lemma}

\begin{proof}
Write $h=P+\ii Q$, where $P$ and $Q$ are real-valued.
Applying the real form of Green's theorem for rectifiable Jordan
curves \cite{Cra64}*{p.~289} to the real and imaginary parts gives
\begin{align*}
\int_{\partial\Omega}h(w)\dd w
={} & \int_{\partial\Omega}(P\dd x-Q\dd y)
+\ii\int_{\partial\Omega}(Q\dd x+P\dd y)\\
={} & \int_\Omega\bigl[-Q_x-P_y+\ii(P_x-Q_y)\bigr]\dd^2w
=2\ii\int_\Omega\partial_{\bar w}h(w)\dd^2w.\qedhere
\end{align*}
\end{proof}

\begin{lemma}[\cite{AS64}*{Eq.~(7.1.13)}]\label{le:gauerf}
For every $x>0$,
\begin{equation}\label{eq:erfcbd}
\frac{2}{\sqrt{\pi}}
\frac{1}{x+\sqrt{x^2+2}}
\le
e^{x^2}\operatorname{erfc}(x)
\le
\frac{2}{\sqrt{\pi}}
\frac{1}{x+\sqrt{x^2+\frac4\pi}}
<1.
\end{equation}
\end{lemma}

\subsection{LDPs for the eGinSE and eGinOE}
In this section, we recall the joint eigenvalue density of the eGinOE from \cites{Ede97,LS91} and prove the large deviation principles for the empirical measures of the eGinSE and eGinOE. The proofs of Propositions~\ref{pr:GSldp} and~\ref{pr:GOldp} follow the argument in \cite{WZbeta}*{Theorem~1.1}. 
Let $\tau\in(-1,1)$ and let $V_\tau$ be given by \eqref{eq:Vtau}.
Under the standard $2\times2$ complex matrix representation, the eGinSE has $2n$ complex eigenvalues, which occur in conjugate pairs. Let
$\C_+:=\{z\in\C:\Im  z>0\}$ and let
$z_1,\dots,z_n\in\C_+$ be the $n$ eigenvalues in the upper half-plane. Their joint density is
\begin{equation}\label{pdfsymp}
\PP_{n,\tau}^{ S}(\dd\bz)
=
\frac1{Z_{n,\tau}^{ S}}
\prod_{1\leq i<j\leq n}|z_i-z_j|^2|z_i-\bar z_j|^2
\prod_{i=1}^n|z_i-\bar z_i|^2
e^{-4n\sum_{i=1}^nV_\tau(z_i)}\,\dd^{2n}\bz,
\qquad \bz\in\C_+^n,
\end{equation}
where $Z_{n,\tau}^{ S}$ is the normalization constant. For a closed subset $D\subset \cz$, recall that $\mathcal M_1(D)$ denotes the space of Borel probability measures on $D$ endowed with the topology of weak convergence. For $\mu\in\mathcal M_1(D)$ and $\varepsilon>0$, let
\begin{equation}
B(\mu,\varepsilon)=\{\nu\in\mathcal M_1(D): d(\mu,\nu)<\varepsilon\},
\end{equation}
where $d$ denotes the bounded Lipschitz metric.

\begin{proposition}[LDP for the eGinSE]\label{pr:GSldp}
Let $D$ be one of the following two sets
\begin{enumerate}[label=\textup{(\alph*)}]
\item $D$ is a closed convex subset  of $\C$ with nonempty interior so that $D=\bar D$;
\item $D=\{z\in\C:\zeta_1\leq |z|\leq\zeta_2\}$, where
$0\leq\zeta_1<\zeta_2\leq\infty$.
%\item $D=\{z\in\C:\zeta_1\leq\operatorname{Re}z\leq\zeta_2\}$, where $-\infty\leq\zeta_1<\zeta_2\leq\infty$.
\end{enumerate}
Set $D_+=D\cap\C_+$ and let $\overline{\PP}_n$ be the restriction of the unnormalized measure $Z_{n,\tau}^{ S}\PP_{n,\tau}^{ S}$ in \eqref{pdfsymp} to $D_+^n$. 
Define $Z_n=\overline{\PP}_n(D_+^n)$ and $\PP_n=Z_n^{-1}\overline{\PP}_n$. For $\bz=(z_1,\ldots,z_n)\in D_+^n$, define $L_n=\frac1{2n}\sum_{i=1}^n(\delta_{z_i}+\delta_{\bar z_i})$ and set $\beta=4$.
Then the following assertions hold.
\begin{enumerate}[label=\textup{(\roman*)}]
\item For every $\mu\in\mx_1^\sigma(D)=\{ \mu\in \mathcal M_1(D): \mu = \bar \mu\}$,
\begin{align}
\lim_{\varepsilon\downarrow0}
\limsup_{n\to\infty}
\frac1{\beta n^2}
\log\overline{\PP}_n
\bigl(L_n\in B(\mu,\varepsilon)\bigr)
&\leq-\cE_{V_\tau}(\mu),
\label{pr:GSup}\\
\lim_{\varepsilon\downarrow0}
\liminf_{n\to\infty}
\frac1{\beta n^2}
\log\overline{\PP}_n
\bigl(L_n\in B(\mu,\varepsilon)\bigr)
&\geq-\cE_{V_\tau}(\mu).
\label{pr:GSlo}
\end{align}

\item The sequence $(L_n)_{n\geq1}$ is exponentially tight on $\mx_1(D)$ under $\PP_{n}$ with speed $\beta n^2$.

\item The partition function satisfies
\begin{equation}\label{eq:Zn-limit}
\lim_{n\to\infty}\frac1{\beta n^2}\log Z_n
=
-C_{V_\tau,D}.
\end{equation}
\end{enumerate}
\end{proposition}

Let
\begin{equation}\label{eq:deferfc}
\operatorname{erfc}(x)=\frac{2}{\sqrt{\pi}}\int_x^\infty e^{-t^2}\dd t.
\end{equation}

\begin{lemma}[eGinOE,\cites{Ede97,LS91}] \label{le:RGEEd}
The eigenvalues of the real elliptic Ginibre ensemble consist of $k$ real eigenvalues and $\ell$ complex conjugate pairs, with $k+2\ell=n$. For each $\ell\in\{0,1,\dots,\lfloor n/2\rfloor\}$, set $k=n-2\ell$ and parameterize the eigenvalues as
$$
\sigma_1,\dots,\sigma_k\in\R,
\quad
z_j=x_j+\ii y_j,\quad\bar z_j=x_j-\ii y_j,
\quad
y_j>0,\quad j=1,\dots,\ell,
$$
using the standard ordering convention, for instance $\sigma_1<\cdots<\sigma_k$ and $x_1<\cdots<x_\ell$. Define
$$
\boldsymbol\lambda=
(\lambda_1,\dots,\lambda_n)
=
(\sigma_1,\dots,\sigma_k, z_1,\bar z_1,\dots,z_\ell,\bar z_\ell)
\in\C^n.
$$
On the ordered sector with exactly $\ell$ conjugate pairs, the joint density of
$(\sigma_1,\dots,\sigma_k,z_1,\dots,z_\ell)$ with respect to Lebesgue measure
$\dd \sigma_1\cdots \dd \sigma_k\prod_{j=1}^\ell \dd^2z_j$
on $\R^k\times\C_+^\ell$ is
$$
P_{n,\tau}^{(\ell)}(\boldsymbol\lambda)
=
C_{n,\tau}
\prod_{1\le i<j\le n}|\lambda_i-\lambda_j|
\exp\left(-n\sum_{i=1}^n V_\tau(\lambda_i)\right)
2^\ell
\prod_{j=1}^\ell
\exp\left(\frac{2n}{1-\tau^2}y_j^2\right)
\operatorname{erfc}\left(\sqrt{\frac{2n}{1-\tau^2}}y_j\right),
$$
where $\erfc$ is defined in \eqref{eq:deferfc} and 
$$ 
C_{n,\tau}
=
\frac{2^{-n(n+1)/4}n^{n(n+1)/4}}{(1+\tau)^{n/2}\prod_{i=1}^n \Gamma(i/2)}.
$$
\end{lemma}

\begin{proposition}[LDP for the eGinOE]
\label{pr:GOldp}
Let $D$ be one of the domains in Proposition \ref{pr:GSldp}. For each $0\leq\ell\leq\lfloor n/2\rfloor$, set $k=n-2\ell$ and let
\begin{equation*}
\overline{\PP}_{n,D}^{(\ell)}
=
C_{n,\tau}^{-1}P_{n,\tau}^{(\ell)}(\boldsymbol\lambda)
\mathbf 1_{\{\lambda_1,\ldots,\lambda_n\in D\}}
\dd\sigma_1\cdots\dd\sigma_k
\prod_{j=1}^{\ell}\dd^2z_j
\end{equation*}
on ordered configurations, where $P_{n,\tau}^{(\ell)}$ and $C_{n,\tau}$ are given in Lemma \ref{le:RGEEd}. Set
$$
\overline{\PP}_{n,D}^{ R}
=
\sum_{\ell=0}^{\lfloor n/2\rfloor}\overline{\PP}_{n,D}^{(\ell)},
\qquad
Z_{n,D}^{ R}
=
\int \overline{\PP}_{n,D}^{ R}(\dd\boldsymbol\lambda),
\qquad
\PP_{n,D}^{ R}
=
\frac1{Z_{n,D}^{ R}}\overline{\PP}_{n,D}^{ R}.
$$
For
$L_n:=\frac1n\sum_{i=1}^n \delta_{\lambda_i}\in\mx_1^\sigma(D)$, the following hold.
\begin{enumerate}[label=\textup{(\roman*)}]
\item For every $\mu\in\mx_1^\sigma(D)$,
\begin{align}
\lim_{\varepsilon\downarrow0}
\limsup_{n\to\infty}
\frac1{n^2}
\log\overline{\PP}_{n,D}^{ R}
\bigl(L_n\in B(\mu,\varepsilon)\bigr)
&\leq
-\cE_{V_\tau}(\mu),
\label{eq:GOup}\\
\lim_{\varepsilon\downarrow0}
\liminf_{n\to\infty}
\frac1{n^2}
\log\overline{\PP}_{n,D}^{ R}
\bigl(L_n\in B(\mu,\varepsilon)\bigr)
&\geq
-\cE_{V_\tau}(\mu).
\label{eq:GOlo}
\end{align}

\item Under $\PP_{n,D}^{ R}$, the sequence $(L_n)_{n\geq1}$ is exponentially tight on $\mx_1(D)$ with
speed $n^2$.

\item The partition function satisfies
\begin{equation}\label{eq:GOZlim}
\lim_{n\to\infty}\frac1{n^2}\log Z_{n,D}^{ R}
=
-C_{V_\tau,D}.
\end{equation}
\end{enumerate}
\end{proposition}

\begin{remark}\label{rem:ldpege}
For $D=\C$, the empirical measure LDP for the GinOE was established
in \cite{BAZ98}. Propositions~\ref{pr:GSldp} and~\ref{pr:GOldp} give
full LDPs on $\mx_1^\sigma(D)$ for the eGinSE and eGinOE conditioned
to lie in $D$, with respective speeds $4n^2$ and $n^2$ and common good
rate function
$$
I_{V_\tau,D}(\mu)=\mathcal E_{V_\tau}(\mu)-C_{V_\tau,D},
\qquad \mu\in\mx_1^\sigma(D).
$$
On $\mathcal M_1(D)\setminus\mx_1^\sigma(D)$ the two LDP rate functions
are $+\infty$.
\end{remark}

\begin{proof}[Proof of Proposition \ref{pr:GSldp}]
(i) Since $V_\tau(z)\geq |z|^2/[2(1+|\tau|)]$, there exist $a>0$ and $b<\infty$ such that
\begin{equation}\label{eq:logcoe}
V_\tau(z)-\log(1+|z|)
\geq
a\log(1+|z|)-b,
\qquad z\in\C.
\end{equation}
Define
\begin{equation}\label{eq:def-f}
f(z,w)
=
\frac12V_\tau(z)+\frac12V_\tau(w)
-\frac12\log|z-w|,
\qquad
f(z,z)=+\infty.
\end{equation}
Then $\cE_{V_\tau}(\mu) =\iint_{D^2}f(z,w) \mu(\dd z)\mu(\dd w).$
Combining $|z-w|\leq(1+|z|)(1+|w|)$ with \eqref{eq:logcoe}, we obtain
\begin{equation}\label{eq:fcoerc}
f(z,w)
\geq
\frac a2\bigl(\log(1+|z|)+\log(1+|w|)\bigr)-b.
\end{equation}

For $\bz=(z_1,\ldots,z_n)$, let $\xi_i=z_i$ and $\xi_{n+i}=\bar z_i$, $1\leq i\leq n$.
Then $L_n=(2n)^{-1}\sum_{a=1}^{2n}\delta_{\xi_a}$ and a direct calculation gives
\begin{align*}
\sum_{1\leq a\neq b\leq2n}f(\xi_a,\xi_b)
=
(4n-2)\sum_{i=1}^nV_\tau(z_i)
-2\sum_{1\leq i<j\leq n}( \log|z_i-z_j| +\log|z_i-\bar z_j|)
-\sum_{i=1}^n\log|z_i-\bar z_i|.
\end{align*}
It follows that the unnormalized density has the exact factorization
\begin{equation}\label{eq:GSfact}
\overline{\PP}_n(\dd\bz)
=
\exp\left\{-\sum_{1\leq a\neq b\leq2n}f(\xi_a,\xi_b)\right\}
\prod_{i=1}^n
\left(|z_i-\bar z_i|e^{-2V_\tau(z_i)}\,\dd^2z_i\right).
\end{equation}
Each factor in the product in \eqref{eq:GSfact} has finite mass.
Indeed, with $z=x+\ii y$ we have
\begin{align}
c_{\tau,D}
&:=\int_{D_+}|z-\bar z|e^{-2V_\tau(z)}\,\dd^2z
\leq2\iint_{\R^2}|y|e^{-x^2/(1+\tau)-y^2/(1-\tau)}\dd x\dd y
%=2\sqrt{\pi(1+\tau)}(1-\tau)
<\infty.
\label{eq:c-tau}
\end{align}

To include the diagonal terms in the sum, we truncate $f$ at $M>0$.
Put
\begin{equation}\label{eq:trkern}
f_M=f\wedge M,
\qquad
J_M(\nu)
=
\iint_{D^2}f_M(z,w) \nu(\dd z)\nu(\dd w).
\end{equation}
The truncated kernel $f_M$ is lower semicontinuous and bounded below.
It follows that $J_M$ is lower semicontinuous under weak convergence.
For every configuration with finite density,
\begin{equation*}
\sum_{1\leq a\neq b\leq2n}f(\xi_a,\xi_b)
\geq
\sum_{1\leq a\neq b\leq2n}f_M(\xi_a,\xi_b)
=
(2n)^2J_M(L_n)-2nM.
\end{equation*}
Therefore, by \eqref{eq:GSfact} and \eqref{eq:c-tau},
\begin{equation*}
\overline{\PP}_n\bigl(L_n\in B(\mu,\varepsilon)\bigr)
\leq
e^{2nM}c_{\tau,D}^{n}
\exp\left\{
-4n^2
\inf_{\nu\in B(\mu,\varepsilon)}J_M(\nu)
\right\}.
\end{equation*}
Dividing by $\beta n^2$ and using the lower semicontinuity of $J_M$, we obtain
$$
\lim_{\varepsilon\downarrow0}
\limsup_{n\to\infty}
\frac1{\beta n^2}
\log\overline{\PP}_n
\bigl(L_n\in B(\mu,\varepsilon)\bigr)
\leq
-\lim_{\varepsilon\downarrow0}
\inf_{\nu\in B(\mu,\varepsilon)}J_M(\nu)
\leq -J_M(\mu).
$$
Letting $M\to\infty$ and using monotone convergence,
$J_M(\mu)\uparrow\cE_{V_\tau}(\mu)$, which proves
\eqref{pr:GSup}.

The lower bound is trivial if $\cE_{V_\tau}(\mu)=+\infty$, so assume that $\cE_{V_\tau}(\mu)<\infty$. Fix $\varepsilon,\delta>0$. By \cite{WZbeta}*{Lemma~2.3}, choose $\nu\in\mx_1^\sigma(D)$ with $\nu(\dd z)=g(z)\,\dd^2z$, $g\in L^\infty(D)$ and compact support in $D^\circ$ such that
\begin{equation}\label{eq:nuclmu}
d(\nu,\mu)<\frac\varepsilon2,
\qquad
\cE_{V_\tau}(\nu)
\leq
\cE_{V_\tau}(\mu)+\delta.
\end{equation}
Since $\nu$ has a two-dimensional density, $\nu(\R)=0$. Define the probability measure $q(\dd z)=2\mathbf1_{\C_+}(z)\nu(\dd z).$ 
Let $X_1,X_2,\ldots$ be i.i.d. with law $q$ and let
$\widehat q_n =n^{-1}\sum_{i=1}^n\delta_{X_i}$. Varadarajan's theorem \cite{Dudley02}*{Theorem 11.4.1} gives $\widehat q_n\Rightarrow q$ almost surely. Hence
\begin{equation}\label{eq:LnXlim}
L_n^X
:=\frac12\bigl(\widehat q_n+\overline{\widehat q_n}\bigr)
\Rightarrow
\frac12(q+\bar q)
=
\nu
\qquad\text{a.s.}
\end{equation}

For $\bz\in D_+^n$, define
\begin{align*}
H_n(\bz)
=&
\frac1n\sum_{i=1}^nV_\tau(z_i)
-
\frac1{2n^2}
\left(
\sum_{1\leq i<j\leq n}\log|z_i-z_j|
+\sum_{1\leq i<j\leq n}\log|z_i-\bar z_j|
+\sum_{i=1}^n\log|z_i-\bar z_i|
\right).
\end{align*}
Thus $\overline{\PP}_n(\dd\bz) =e^{-4n^2H_n(\bz)}\,\dd^{2n}\bz$.
Write $q(\dd z)=\widetilde g(z)\,\dd^2z$ and $K_q=\supp q$. %Set $\psi_1(z,w)=\log|z-w|$ and $\psi_2(z,w)=\log|z-\bar w|$. 
Since $\widetilde g$ is bounded and $K_q$ is
compact, local integrability of the logarithmic kernel gives
\begin{align}
\mathbb E|\log|X_1-X_2| |&\leq
\|\widetilde g\|_\infty^2
\iint_{K_q^2}|\log|z-w||\,\dd^2z\,\dd^2w
<\infty, \notag
\\
\mathbb E|\log|X_1-\bar X_2||
&\leq
\|\widetilde g\|_\infty^2
\iint_{K_q\times\overline{K_q}}|\log|z-u||\,\dd^2z\,\dd^2u
<\infty, 	\label{eq:selflg}
\\
\mathbb E|\log|X_1-\bar X_1||
&\leq
\|\widetilde g\|_\infty
\int_{K_q}|\log|z-\bar z||\,\dd^2z
<\infty. \notag
\end{align}
Let $A_q=\mathbb E \log|X_1-X_2|$ and $B_q=\mathbb E\log|X_1-\bar X_2|$. Since
$\nu=\frac12(q+\bar q)$, we have $\Sigma(\nu)=\frac12(A_q+B_q)$.
By \eqref{eq:selflg}, the strong law for
$U$-statistics \cite{Lee1990}*{P. 122, Theorem 3} yields 
\begin{align}
\frac1{n^2}\sum_{1\leq i<j\leq n}\log|X_i-X_j|
\to
\frac12A_q,
\qquad
\frac1{n^2}\sum_{1\leq i<j\leq n}\log|X_i-\bar X_j|
\to
\frac12B_q
\qquad\text{a.s.}
\label{eq:Ustat}
\end{align}
Using \eqref{eq:selflg} and the boundedness of $V_\tau$ on $K_q$, we deduce from the strong law of large numbers that
\begin{align}\label{eq:n2xixj}
\frac1{n^2}\sum_{i=1}^n\log|X_i-\bar X_i|
 \to 0, 
 \quad
 \frac1n\sum_{i=1}^nV_\tau(X_i)\to\int_DV_\tau\dd q=\int_DV_\tau\dd\nu
 \quad\text{a.s.}	
\end{align}
Here the last equality follows from $V_\tau(\bar z)=V_\tau(z)$. Combining this with
\eqref{eq:LnXlim} and 
\eqref{eq:Ustat}, we obtain
\begin{equation}\label{eq:Hnlim}
H_n(X_1,\ldots,X_n)
\to
\int_DV_\tau\dd\nu-\frac12\Sigma(\nu)
=
\cE_{V_\tau}(\nu)
\qquad\text{a.s.}
\end{equation}

Define
$
A_n
=
\left\{
d(L_n^X,\nu)<\frac\varepsilon2,
H_n(X_1,\ldots,X_n)
\leq
\cE_{V_\tau}(\nu)+\delta
\right\}.
$ Here by abuse of notation $A_n$ is a deterministic subset of $\cz^n$. 
By \eqref{eq:LnXlim} and \eqref{eq:Hnlim},
\begin{equation}\label{eq:Anprob}
q^{\otimes n}(A_n) \to 1.
\end{equation}
Moreover, on $A_n$, \eqref{eq:nuclmu} gives $d(L_n^X,\mu)<\varepsilon$. Let
$M_0=1\vee\|\widetilde g\|_\infty$. Since $q^{\otimes n}(\dd\bz)\leq M_0^n\,\dd^{2n}\bz$, we have
\begin{align*}
\overline{\PP}_n
\bigl(L_n\in B(\mu,\varepsilon)\bigr)
\geq
M_0^{-n}
\int_{A_n}e^{-4n^2H_n(\bz)}q^{\otimes n}(\dd\bz)
\geq
M_0^{-n}
e^{-4n^2(\cE_{V_\tau}(\nu)+\delta)}
q^{\otimes n}(A_n).
\end{align*}
Using  \eqref{eq:Anprob} and \eqref{eq:nuclmu}, we conclude that
$$
\liminf_{n\to\infty}
\frac1{\beta n^2}
\log\overline{\PP}_n
\bigl(L_n\in B(\mu,\varepsilon)\bigr)
\geq
-\cE_{V_\tau}(\mu)-2\delta.
$$
Letting first $\delta\downarrow0$ and then $\varepsilon\downarrow0$ proves \eqref{pr:GSlo}.

(ii) If $D$ is compact, then $\mx_1(D)$ is compact and the conclusion is immediate. Suppose that $D$ is unbounded.
For $M>0$, define
\begin{equation}\label{eq:KMdef}
\mathcal K_M
=
\left\{
\nu\in\mx_1(D):
\int_D\log(1+|z|) \nu(\dd z)\leq M
\right\}.
\end{equation}
Summing \eqref{eq:fcoerc} over all ordered pairs $a\neq b$ gives
\begin{equation*}
\sum_{1\leq a\neq b\leq2n}f(\xi_a,\xi_b)
\geq
2n(2n-1)
\left(
a\int_D\log(1+|z|)L_n(\dd z)-b
\right).
\end{equation*}
It follows that $\sum_{1\leq a\neq b\leq2n}f(\xi_a,\xi_b)\geq2n(2n-1)(aM-b)$ on
$\{L_n\notin\mathcal K_M\}$. Then \eqref{eq:GSfact} and \eqref{eq:c-tau} give
\begin{equation*}
\overline{\PP}_n(L_n\notin\mathcal K_M)
\leq
c_{\tau,D}^{n}
\exp\{-2n(2n-1)(aM-b)\}.
\end{equation*}
Thus
\begin{equation}\label{eq:GStail}
\limsup_{n\to\infty}
\frac1{4n^2}
\log\overline{\PP}_n(L_n\notin\mathcal K_M)
\leq-aM+b.
\end{equation}

Choose a symmetric probability measure $\nu_0$ with bounded density and compact support in the interior of $D$. By the
already proved local lower bound,
\begin{equation}\label{eq:GSZlow}
\liminf_{n\to\infty}\frac1{4n^2}\log Z_n
\geq
-\cE_{V_\tau}(\nu_0)>-\infty.
\end{equation}
Since $\PP_n=Z_n^{-1}\overline{\PP}_n$, equations \eqref{eq:GStail} and
\eqref{eq:GSZlow} yield
\begin{equation*}
\limsup_{n\to\infty}
\frac1{4n^2}
\log\PP_n(L_n\notin\mathcal K_M)
\leq
-aM+b+\cE_{V_\tau}(\nu_0).
\end{equation*}
Letting $M\to\infty$ proves exponential tightness with speed $4n^2$.

(iii) As in the proof of \cite{WZbeta}*{Proposition~2.7}, the local bounds
\eqref{pr:GSup}, \eqref{pr:GSlo} and the exponential tightness proved in (ii) imply that
\begin{equation}\label{eq:Zn-sym}
\lim_{n\to\infty}\frac1{\beta n^2}\log Z_n
=-\inf_{\mu\in\mx_1^\sigma(D)}\cE_{V_\tau}(\mu).
\end{equation}
Since both $D$ and $V_\tau$ are invariant under complex conjugation, for every $\mu\in\mx_1(D)$ the measure
$
\mu^\sigma:=\frac12(\mu+\bar\mu)
$
belongs to $\mx_1^\sigma(D)$ and satisfies
$
\int_DV_\tau\dd\mu^\sigma
=
\int_DV_\tau\dd\mu.
$
Moreover, the concavity of $\Sigma$ gives
\begin{equation*}
\Sigma(\mu^\sigma)
\geq
\frac12\Sigma(\mu)+\frac12\Sigma(\bar\mu)
=
\Sigma(\mu),
\end{equation*}
hence
$$
C_{V_\tau,D}
\leq\inf_{\nu\in\mx_1^\sigma(D)}\cE_{V_\tau}(\nu)
\leq\cE_{V_\tau}(\mu^\sigma)
\leq\cE_{V_\tau}(\mu).
$$
Taking the infimum over $\mu\in\mx_1(D)$, we get $\inf_{\nu\in\mx_1^\sigma(D)}\cE_{V_\tau}(\nu)=C_{V_\tau,D}$, which proves \eqref{eq:Zn-limit}.
\end{proof}

\begin{proof}[Proof of Proposition~\ref{pr:GOldp}]
(i) For $y\geq0$, let
$$
a_\tau=\sqrt{\frac{2}{1-\tau^2}},\qquad
w_{n,\tau}(y)=2e^{a_\tau^2ny^2}\operatorname{erfc}(a_\tau\sqrt n\,y).
$$
Since $w_{n,\tau}(0)=2$, \eqref{eq:erfcbd} with $x=a_\tau\sqrt n\,y$ gives
\begin{equation}\label{eq:GOwup}
0<\frac{4}{\sqrt\pi\bigl(a_\tau\sqrt n\,y+\sqrt{a_\tau^2ny^2+2}\bigr)}
\leq w_{n,\tau}(y)\leq2,\qquad y\geq0.
\end{equation}
Hence, for $Y\geq0$ and $0\leq y\leq Y$,
\begin{equation}\label{eq:GOwlo}
w_{n,\tau}(y)
\geq
\frac{4}{\sqrt\pi\bigl(a_\tau Y+\sqrt{a_\tau^2Y^2+2}\bigr)}n^{-1/2}
=:
c_{Y,\tau}n^{-1/2},
\qquad
n\geq1.
\end{equation}
Thus, uniformly for $\ell\leq n/2$ and $0\leq y_j\leq Y$,
$-O(n\log n)\leq\log\prod_{j=1}^\ell w_{n,\tau}(y_j)\leq O(n)$. It follows that these factors are negligible on the $n^2$ scale.

For the kernel $f$ in \eqref{eq:def-f}, 
\begin{equation*}
\sum_{1\leq a\neq b \leq n}f(\lambda_a,\lambda_b)
=
(n-1)\sum_{a=1}^nV_\tau(\lambda_a)
-
\sum_{1\leq a<b\leq n}\log|\lambda_a-\lambda_b|.
\end{equation*}
From Lemma \ref{le:RGEEd} and the definition of
$\overline{\PP}_{n,D}^{(\ell)}$ we have
\begin{align}
\overline{\PP}_{n,D}^{(\ell)}
={}&
\exp\left\{-\sum_{1\leq a\neq b\leq n}f(\lambda_a,\lambda_b)\right\}
\prod_{i=1}^k e^{-V_\tau(\sigma_i)}\dd\sigma_i
\prod_{j=1}^\ell
\left(
e^{-2V_\tau(z_j)}w_{n,\tau}(y_j)\,\dd^2z_j
\right).
\label{eq:GOfact}
\end{align}
Here and below the right-hand side is restricted to ordered configurations whose eigenvalues lie in $D$.

The quadratic growth of $V_\tau$ gives
\begin{equation*}
c_{r}:=\int_{D\cap\R}e^{-V_\tau(x)}\dd x<\infty,
\qquad
c_{c}:=2\int_{D\cap\{\Im  z>0\}}e^{-2V_\tau(z)}\,\dd^2z<\infty.
\end{equation*}
Let $C=1\vee c_{r}\vee\sqrt{c_{c}}$. Dropping the ordering constraints and using
\eqref{eq:GOwup}, for $k=n-2\ell$ we obtain
\begin{align}
&\sum_{\ell=0}^{\lfloor n/2\rfloor}
\int\limits_{\substack{(D\cap\R)^k\\ \times\,(D\cap\{\Im  z>0\})^\ell}}
\prod_{i=1}^k e^{-V_\tau(\sigma_i)}\dd\sigma_i
\prod_{j=1}^\ell
e^{-2V_\tau(z_j)}w_{n,\tau}(y_j)\,\dd^2z_j
\leq
\sum_{\ell=0}^{\lfloor n/2\rfloor}c_{r}^{ k}c_{ c}^{ \ell}
\leq
(n+1)C^n.
\label{eq:GOsect}
\end{align}

Let $J_M$ be as in \eqref{eq:trkern}. Since $L_n=\frac1n\sum_{a=1}^n\delta_{\lambda_a}$,
\begin{equation}\label{eq:GOtsum}
\sum_{1\leq a\neq b\leq n}f(\lambda_a,\lambda_b)
\geq
n^2J_M(L_n)-nM.
\end{equation}
Combining \eqref{eq:GOfact}, \eqref{eq:GOsect}, and
\eqref{eq:GOtsum}, we obtain
\begin{align*}
\sum_{\ell=0}^{\lfloor n/2\rfloor}
\overline{\PP}_{n,D}^{(\ell)}
\bigl(L_n\in B(\mu,\varepsilon)\bigr)
\leq
(n+1)C^n e^{nM}
\exp\left\{
-n^2\inf_{\nu\in B(\mu,\varepsilon)}J_M(\nu)
\right\}.
\end{align*}
After division by $n^2$, the prefactor on the right-hand side is negligible. The lower
semicontinuity argument used in the proof of the local upper bound in Proposition
\ref{pr:GSldp} gives
$$
\lim_{\varepsilon\downarrow0}
\limsup_{n\to\infty}\frac1{n^2}
\log\left(
\sum_{\ell=0}^{\lfloor n/2\rfloor}
\overline{\PP}_{n,D}^{(\ell)}
\bigl(L_n\in B(\mu,\varepsilon)\bigr)
\right)
\leq-J_M(\mu).
$$
Letting $M\to\infty$ proves \eqref{eq:GOup}.

For the local lower bound, assume that
$\cE_{V_\tau}(\mu)<\infty$ and fix $\varepsilon,\delta>0$.
As in the proof of \eqref{pr:GSlo}, we use \cite{WZbeta}*{Lemma~2.3}
to choose $\nu$ satisfying
\eqref{eq:nuclmu}.
Since $\nu(\R)=0$ and $\nu=\bar\nu$, the measure $q(\dd z)
:=
2\mathbf1_{\C_+}(z)\nu(\dd z)$
is a probability measure with bounded density and compact support in
$\overline{\C}_+$ and $\nu=\frac12(q+\bar q)$. Choose $Y<\infty$ such that
$\supp q
\subset
\{z\in\C:0\leq\Im  z\leq Y\}.
$ 
Define the probability measure $r(\dd x)=h(x)\dd x$ for a bounded density $h$ with compact support
in $D^\circ\cap\R$.

Let $S,X_1,X_2,\ldots$ be independent with $X_j\sim q$ and $S\sim r$.
 Set $\ell_n=\lfloor n/2\rfloor$ and
$k_n=n-2\ell_n\in\{0,1\}$. Since $2\ell_n/n\to1$ and $k_n/n\to0$, applying \eqref{eq:LnXlim} to the $\ell_n$ conjugate pairs, we find
$$
L_n^X:=\frac1n\sum_{j=1}^{\ell_n}(\delta_{X_j}+\delta_{\bar X_j})
+\frac{k_n}{n}\delta_S
\ \Rightarrow\ \frac12(q+\bar q)=\nu\qquad\text{a.s.}
$$
Suppose first that $n=2\ell_n$. The paired configuration
satisfies 
\begin{align*}
\sum_{1\leq a<b\leq n}\log|\lambda_a-\lambda_b|
&=
2\sum_{1\leq i<j\leq\ell_n}\log|X_i-X_j|
+2\sum_{1\leq i<j\leq\ell_n}\log|X_i-\bar X_j|
+\sum_{i=1}^{\ell_n}\log|X_i-\bar X_i|,\\
\sum_{a=1}^nV_\tau(\lambda_a)
&=
2\sum_{i=1}^{\ell_n}V_\tau(X_i).
\end{align*}
Consequently, as in \eqref{eq:Ustat} and \eqref{eq:n2xixj}, we deduce
\begin{equation}\label{eq:GOHint}
\frac1{n^2}\sum_{1\leq a<b\leq n}\log|\lambda_a-\lambda_b|
\to\frac12\Sigma(\nu),
\qquad
\frac1n\sum_{a=1}^nV_\tau(\lambda_a)
\to\int_DV_\tau\dd\nu
\qquad\text{a.s.}
\end{equation}

When $n=2\ell_n+1$, the paired part has the same limits because $2\ell_n/n\to1$. It remains to control
the additional real point $S$. 
Since $V_\tau$ is bounded on the compact supports of $q$ and $r$, \begin{equation*}
\frac1n\sum_{a=1}^nV_\tau(\lambda_a)
=
\frac2n\sum_{j=1}^{\ell_n}V_\tau(X_j)
+
\frac{1}{n}V_\tau(S)
\to
\int V_\tau\dd q
=
\int V_\tau\dd\nu
\qquad\text{a.s.}
\end{equation*}
Moreover,
$\iint
\bigl(|\log|s-z||+|\log|s-\bar z||\bigr)
 r(\dd s)q(\dd z)<\infty.$
Thus, conditioning on $S$ and applying the strong law of large numbers,
\begin{equation*}
\frac1{n^2}\sum_{j=1}^{\ell_n}
\bigl(\log|S-X_j|+\log|S-\bar X_j|\bigr)
\to0
\qquad\text{a.s.}
\end{equation*}
It follows that \eqref{eq:GOHint} holds for both even and odd $n$.
Then
\begin{equation*}
H_n(\boldsymbol\lambda)
:=
\frac1n\sum_{a=1}^nV_\tau(\lambda_a)
-
\frac1{n^2}\sum_{1\leq a<b\leq n}\log|\lambda_a-\lambda_b|\to\cE_{V_\tau}(\nu) \quad \text{a.s.}
\end{equation*}
Let
$
A_n
=
\left\{
d(L_n^X,\nu)<\frac\varepsilon2,
H_n\leq\cE_{V_\tau}(\nu)+\delta
\right\}
$ be a deterministic set as before.
Write $q(\dd z)=\widetilde g(z)\,\dd^2z$. In the integrals below, the factor $h(s)\dd s$ is omitted when $n$ is even.  Let $M_0>1$ so that $\|\widetilde g\|_\8\le M_0$ and $\|h\|_\8\le M_0$. Denote by $\mathcal O_n$  the chosen ordering of the conjugate pairs.  
By \eqref{eq:nuclmu},
$ A_n\cap\mathcal O_n\subset\{L_n\in B(\mu,\varepsilon)\}$. Restricting to the case
$\ell=\ell_n$ and applying \eqref{eq:GOwlo}, we obtain
\begin{align*}
&\sum_{\ell=0}^{\lfloor n/2\rfloor}
\overline{\PP}_{n,D}^{(\ell)}
\bigl(L_n\in B(\mu,\varepsilon)\bigr)
\geq
\overline{\PP}_{n,D}^{(\ell_n)}
( A_n\cap\mathcal O_n)
\\
\geq{} & 
M_0^{-(\ell_n+k_n)}
(c_{Y,\tau}n^{-1/2})^{\ell_n}
e^{-n^2(\cE_{V_\tau}(\nu)+\delta)}
\int_{ A_n\cap\mathcal O_n}
\prod_{j=1}^{\ell_n}\widetilde g(z_j)\,\dd^2z_j\,h(s)\dd s
\\
={}&
M_0^{-(\ell_n+k_n)}
(c_{Y,\tau}n^{-1/2})^{\ell_n}
e^{-n^2(\cE_{V_\tau}(\nu)+\delta)}
\frac1{\ell_n!}
\int_{ A_n}
\prod_{j=1}^{\ell_n}\widetilde g(z_j)\,\dd^2z_j\,h(s)\dd s.
\end{align*}
Since the last integral tends to $1$, while $n^{-2}\log(\ell_n!)\to0$ and
$n^{-2}\ell_n\log n\to0$, \eqref{eq:nuclmu} gives
$$
\liminf_{n\to\infty}\frac1{n^2}
\log\left(
\sum_{\ell=0}^{\lfloor n/2\rfloor}\overline{\PP}_{n,D}^{(\ell)}
\bigl(L_n\in B(\mu,\varepsilon)\bigr)
\right)
\geq
-\cE_{V_\tau}(\mu)-2\delta.
$$
Letting $\delta\downarrow0$ and then $\varepsilon\downarrow0$ proves \eqref{eq:GOlo}.

(ii) If $D$ is compact, the claim is immediate. Suppose that $D$ is unbounded and let $\mathcal K_M$ be defined by
\eqref{eq:KMdef}. From \eqref{eq:fcoerc},
\begin{equation*}
\sum_{1\leq a\neq b\leq n}f(\lambda_a,\lambda_b)
\geq
n(n-1)
\left(
a\int_D\log(1+|z|)L_n(\dd z)-b
\right).
\end{equation*}
Using \eqref{eq:GOfact} and \eqref{eq:GOsect}, we obtain
\begin{align*}
\sum_{\ell=0}^{\lfloor n/2\rfloor}
\overline{\PP}_{n,D}^{(\ell)}(L_n\notin\mathcal K_M)
\leq
(n+1)C^n
\exp\{-n(n-1)(aM-b)\}.
\end{align*}
Thus
\begin{equation}\label{eq:GOtail}
\limsup_{n\to\infty}\frac1{n^2}
\log\bigg(
\sum_{\ell=0}^{\lfloor n/2\rfloor}
\overline{\PP}_{n,D}^{(\ell)}(L_n\notin\mathcal K_M)
\bigg)
\leq-aM+b.
\end{equation}
The local lower bound at any fixed smooth symmetric probability measure $\nu_0$ with compact support in
$D^\circ$ yields
\begin{equation}\label{eq:GOZlow}
\liminf_{n\to\infty}\frac1{n^2}\log Z_{n,D}^{ R}
\geq-\cE_{V_\tau}(\nu_0)>-\infty.
\end{equation}
After normalization, \eqref{eq:GOtail} and \eqref{eq:GOZlow} imply
$$
\limsup_{n\to\infty}\frac1{n^2}
\log\PP_{n,D}^{ R}(L_n\notin\mathcal K_M)
\leq
-aM+b+\cE_{V_\tau}(\nu_0).
$$
Letting $M\to\infty$ proves exponential tightness.

(iii) Using the local bounds \eqref{eq:GOup}, \eqref{eq:GOlo} and the exponential tightness
proved in (ii), the same argument as for Proposition \ref{pr:GSldp}(iii) yields \eqref{eq:GOZlim}.
\end{proof}

\bibliography{references}

\end{document}